\documentclass[11pt,a4paper,reqno]{amsart}
\usepackage[T1]{fontenc}
\usepackage{lmodern}
\ifdefined\pdfglyphtounicode
  \pdfglyphtounicode{Eth}{0110}
\fi
\usepackage{microtype}
\usepackage[margin=28mm,top=27mm,headheight=14pt]{geometry}
\usepackage{amsmath,amssymb,amsthm,mathtools}
\usepackage{booktabs,array,multicol}
\usepackage{enumitem}
\usepackage[dvipsnames]{xcolor}
\definecolor{citeblue}{RGB}{0,62,168}
\definecolor{linkred}{RGB}{168,24,36}
\definecolor{urlgreen}{RGB}{0,104,74}
\usepackage{tikz}
\usetikzlibrary{arrows.meta,calc,positioning}
\usepackage[colorlinks=true,linkcolor=linkred,citecolor=citeblue,urlcolor=urlgreen,pdfusetitle]{hyperref}

\makeatletter
\renewcommand\subsection{\@startsection{subsection}{2}{0pt}%
  {1.5ex plus .3ex}{.6ex}{\normalfont\bfseries}}
\makeatother
\setlist[enumerate]{itemsep=2pt, topsep=3pt}
\setlist[itemize]{itemsep=2pt, topsep=3pt}
\allowdisplaybreaks[1]
\newtheorem{maintheorem}{Theorem}

\newtheorem{theorem}{Theorem}[section]
\newtheorem{proposition}[theorem]{Proposition}
\newtheorem{lemma}[theorem]{Lemma}
\newtheorem{corollary}[theorem]{Corollary}
\theoremstyle{definition}

\theoremstyle{remark}
\newtheorem{remark}[theorem]{Remark}

\newtheorem{maincorollary}[maintheorem]{Corollary}
\newcommand{\hd}[1]{\par\medskip\noindent\textbf{#1.}\enspace\ignorespaces}

\newcommand{\cor}{\operatorname{cor}}

\newcommand{\tsym}{\operatorname{TSym}}

\newcommand{\Q}{\mathbb Q}\newcommand{\Z}{\mathbb Z}\newcommand{\R}{\mathbb R}
\newcommand{\OO}{\mathcal O}\newcommand{\FF}{\mathbb F}
\newcommand{\Nc}{\mathcal N}\newcommand{\res}{\operatorname{res}}
\newcommand{\Gal}{\operatorname{Gal}}\newcommand{\tors}{\mathrm{tors}}

\newcommand{\Ec}{\mathcal E}
\newcommand{\Cc}{\mathbb C}
\newcommand{\ca}{\overline{\Q}}
\newcommand{\PB}{\mathcal P}
\newcommand{\hp}{h_{\mathbb P^1}}
\newcommand{\he}{h_{\mathcal E}}
\newcommand{\bt}{\bar\tau}
\newcommand{\ord}{\operatorname{ord}}
\newcommand{\Div}{\operatorname{div}}

\newcommand{\Nm}{\operatorname{N}}

\newcommand{\Kind}{K_3^{\rm ind}}

\begin{document}
\title[Two dilogarithm identities and a Bloch basis]{Two dilogarithm identities and a normal integral Bloch basis at discriminant \texorpdfstring{$-35$}{-35}}
\author{Vedran Men\dj u\v si\'c}
\author{Santiago Pineda Montoya}
\hypersetup{pdftitle={Two dilogarithm identities and a normal integral Bloch basis at discriminant -35},pdfauthor={Vedran Menđušić and Santiago Pineda Montoya}}
\date{26 December 2026}

\begin{abstract}
We prove Conjecture F of the first author (Conjecture 8.7 in
arXiv:2611.26076), which expresses the derivative at $-1$ of a
relative $L$-function at discriminant $-35$ in terms of the
Bloch--Wigner dilogarithm. Two triples of isogenies of degrees
$3,3,5$ give a sum of 96 dilogarithms. Translation averaging
evaluates this sum as a ray class series, and exact five-term
relations reduce it to three symbols. The resulting cycle and the
original sextic cycle differ by an element of exact order five in
the integral Bloch group.

We also determine the Bloch group modulo torsion for the sextic
field. The two projections of a difference of Sato classes generate
its cubic and sextic eigenlattices. Comparing the real and
$p$-adic realizations of one rational class proves integrality of
the coordinate of every cycle on either line. This gives a second
proof of the sextic identity, independent of the two five-term
certificates, and recovers the cubic evaluation. An explicit
eighteen-term cycle and its conjugate form a normal integral basis.
\end{abstract}
\maketitle\enlargethispage{5pt}
\tableofcontents\clearpage

\section{Introduction and main results}\label{sec:intro}
The Mahler measure in \cite[Thm.~7.3]{M} separates into modular terms and two derivatives at $-1$. The first author evaluated the cubic derivative in \cite[Thm.~8.1]{M} and proposed an explicit formula for the remaining sextic contribution in \cite[Conj.~8.7]{M}. A regulator identity leaves open an integral question. Do these particular symbols generate the two rank-one lattices? Can one recover the full lattice from them?

The sextic formula has a direct proof. We average a logarithmic
integral on two pairs of complex tori, then compare the resulting
symbols by exact five-term relations. The proof ends in
Section~\ref{sec:real}. It requires neither a bound on an index
nor a comparison of cohomology theories.

The integral question requires more information. We use both
projections of one difference of Sato classes \cite[Thm.~1.1]{S}.
A local argument at every prime controls all integral cycles on
each line. An explicit cycle then determines how the two
eigenlattices fit together.

\subsection{Notation}
Take $a^3+2a=2$, $\operatorname{Im}(a)>0$, $r=\sqrt5>0$, $t=i\sqrt7$. Put $k=\Q(\sqrt{-35})$. Write
\[
 \rho=rt,\quad \tau=(1+\rho)/2,\quad \bt=1-\tau,\quad \tau\bt=9,
 \qquad C=\Q(a),\quad E=C(r),\quad N=E(t).
\]
Here $H=k(r)$ is the Hilbert class field and $N=k_{(2)}$. Indeed the reduced forms $(1,1,9),(3,1,3)$ give $h_k=2$, and the genus extension $H/k$ is unramified. The cubic splitting field $Ck$ has group $S_3$ over $\Q$ and is cyclic of order three over $k$. The polynomial has discriminant $-140$. Inertia at 5 and 7 is tame cyclic of order two, since each prime
divides the squarefree part of the discriminant and is prime to six.
At two the cubic is Eisenstein, and $k/\Q$ is unramified.
Inertia in the splitting field is thus contained in $A_3$ and
has order divisible by three, hence is tame of order three.
Over $k$ only two can ramify. The ray group has order $2(4-1)=6$ since 2 is inert and both units reduce to 1. This proves the assertions by degree.

Set $a'=-a/2+\rho/(3a^2+2)=\bar a$, $a_0=-a-a'$. Use
\[
 g(a,r,t)=(a',-r,-t),\quad U=g^2,\quad \sigma=g^3,\quad
 \kappa=Uc_\infty,\quad S=1+U+U^2,
\]
where $c_\infty$ is complex conjugation. Thus $g$ generates $G=\Gal(N/k)$, $\kappa$ negates $t$ alone, $N^\kappa=E$, $\kappa U\kappa=U^2$ and $\sigma$ is central. Put $\xi_j=\xi_{g^j}$ in the notation of Sato, with inverse Frobenius reciprocity. By \cite[Thm.~1.1]{S} and conjugation, $g\xi_j=\xi_{j-1}$, $c_\infty\xi_j=-\xi_{-j}$. Hence
\[
 \Gamma=(1-U)\xi_0=\xi_0-\xi_4,\quad
 A_3=(1+\sigma)\Gamma,\quad A_6^N=(1-\sigma)\Gamma.
\]

For the conjugation assertion, evaluate $g^i c_\infty\xi_j$ using $g^i c_\infty=c_\infty g^{-i}$. Its regulator is $-\pi\zeta'_{(2)}(-1,g^{j+i})$. Conjugate ideals invert their ray classes because each odd rational integer is one modulo two. Hence this is also the regulator of $-g^i\xi_{-j}$. These six evaluations suffice by Borel and Suslin \cite{Su}. In particular $\kappa\xi_0=-\xi_4$ and $\kappa\xi_4=-\xi_0$.
We have $\kappa\Gamma=\Gamma$ and $S\Gamma=0$. Rational restriction identifies $A_6^N$ with $A_6$ over $E$. Superscripts are omitted in formulas over $N$.

Write $D$ for the Bloch--Wigner dilogarithm at the displayed embedding.
For $u=(1+r)/2$, $B=r/(1+a)$, $x=(B-1)/a$, set
\[
 P(r)=6[1/B]-2[-1/(2u)]-9[-1/(Bx)]+6[1/x^2]+3[-a/(2Bu)].
\]
Put $X=P(r)-P(-r)$. Recompute $u,B,x$ on changing $r$ to $-r$. We use $\Xi_E=X/3$ as our normalization. For the shorter expression put
\[
 v=ux,\qquad \mathcal T(z)=2[z^5]-20[z^2]+10[z],\qquad T_v=\mathcal T(v).
\]
Here $T_v$ denotes a chain. The subscripted group $\mathcal T_L$ below
is the target of the integral boundary. The five coefficients of \cite{M} become $(6,-2,-9,6,3)$ upon multiplication by three.
We identify classes with their restrictions rationally by transfer. The symbols $A_m$ over $E$ are the rational descents of $(1+\epsilon_m\sigma)\Gamma$, where $(\epsilon_3,\epsilon_6)=(1,-1)$. Put
\[
 L_3=\zeta_C/\zeta_\Q,\quad
 L_6=\zeta_E\zeta_\Q/(\zeta_C\zeta_{\Q(r)}).
\]
\[
 X_3=2\Xi_C=2([-a^5]-5[a]-15[-a]),\quad X_6=X.
\]
\hd{The integral boundary}
In the pre-Bloch group $\PB(L)$ use the five-term relation below and boundary $[z]\mapsto z\otimes(1-z)$ in
\[
 \mathcal T_L=(L^\times\otimes_\Z L^\times)/
           \langle x\otimes y+y\otimes x\rangle.
\]
Writing $\delta$ for this boundary, put $B(L)=\ker\delta$. If $L$ is a number field and $\mu(L)=\{\pm1\}$, $L^\times$ is free modulo signs by the ideal sequence and the unit theorem. The torsion in $\mathcal T_L$ is killed by two, including the diagonals. Thus twice any integral chain with zero rational boundary lies in $B(L)$. Suslin's exact sequence induces the natural integral identification $\Kind(L)/\tors\simeq\Lambda_L:=B(L)/\tors$.

The symbols are indexed by $z\ne0,1$. For distinct such $x,y$ impose
$[x]-[y]+[y/x]-[yv/x]+[v]=0$ with $v=(1-x)/(1-y)$.
Write $\Lambda_E^\pm=\ker(1\mp\sigma)$ on $\Lambda_E$. We justify the rational descent used above. For a number field $F$,
localization and finiteness of the tame kernel imply that $K_2(F)$ is
torsion. Thus triple products vanish rationally and Suslin's exact
sequence \cite[Thm.~5.2]{Su} gives natural isomorphisms
$K_3(F)_\Q\simeq K_3^{\rm ind}(F)_\Q\simeq B(F)_\Q$.
For a finite Galois extension $L/F$ with group $G_0$, transport the
$K_3$ transfer along these isomorphisms. Extension and restriction of
scalars give $\cor\res=[L:F]$ and $\res\cor=\sum_{h\in G_0}h$,
the latter by $L\otimes_F L\simeq\prod_{h\in G_0}L$.
Thus $[L:F]^{-1}\cor$ inverts restriction on rational invariants.
Apply this first to $N/E$, since $\kappa$ fixes $\Gamma$ and
commutes with $\sigma$, and then to $E/C$. Borel's rank theorem
gives dimensions two and one over $\Q$ for $E$ and $C$, respectively.
Consequently both eigenlattices have rank one.

The Bloch--Wigner function $D(z)=\Im\operatorname{Li}_2(z)+\log|z|\arg(1-z)$ extends linearly to cycles. Its coordinates at all complex places together are injective on the rational Bloch group by Borel's regulator theorem, see \cite[\S\S2--3]{D}. Equalities involving the free lattice do not specify integral lifts through torsion.

\subsection{Main results}
\begin{maintheorem}[Conjecture F]\label{ma}
For the nontrivial character $\chi_{E/C}$ of $E/C$ we have
\[
 L_{E/C}'(-1,\chi_{E/C})=\frac{2}{5\pi}D(T_v)=\frac6{5\pi}D(\Xi_E),
 \qquad \pi L_6'(-1)=-D(X_6).
\]
In the rational Bloch group of $E$ this gives $A_6=-X_6=-3\Xi_E$.
\end{maintheorem}
\begin{maintheorem}[Integral generators and the cubic formula]\label{mb}
In the free Bloch lattice of $E$ we have
\[
 \Lambda_E^-=\Z X_6=\Z T_v,\qquad \Lambda_E^+=\Z X_3 .
\]
In particular the cubic class remains primitive on restriction to $E$.
The companion evaluation is
\[
 A_3=-X_3,\qquad \pi L_3'(-1)=-D(X_3),\qquad
 \zeta_C'(-1)=\frac{D(\Xi_C)}{6\pi}.
\]
\end{maintheorem}
\begin{maincorollary}[A normal integral basis]\label{mc}
For the eighteen-term cycle $Y$ of Section~\ref{sec:short} on units away from two and five one has
\[
 Y=(X_3-X_6)/2,\qquad \sigma Y=(X_3+X_6)/2,\qquad
 \Gamma=-\sigma Y,\qquad \Lambda_E=\Z Y\oplus\Z\sigma Y.
\]
The transfer to $\Lambda_C$ is surjective, and for every integer $j$ one has
\[
 \widehat H^j(\langle\sigma\rangle,\Lambda_E)=0,\qquad
 \frac{\zeta_E''(-1)}2=\frac{D(X_3)D(X_6)}{30\pi^2}.
\]
\end{maincorollary}
Theorems~\ref{ma} and~\ref{mb} are proved in Sections~\ref{sec:real}
and~\ref{sec:conclude}, respectively. Proposition~\ref{prop:torsionfive}
shows that $X_6-T_v$ has order five in $B(E)$. The new assertion
on the cubic line is the integral one. We recover the evaluation
of \cite[Thm.~8.1]{M} without taking it as an input. The proof of
Corollary~\ref{mc} is in Section~\ref{sec:basis}. We assume no
formula relating the Beilinson covolume to a tame kernel.

\hd{Scope of the comparison}
We use the integral map from modified symbols to indecomposable
$K_3$ in one direction. Surjectivity of that map and the uniform
comparison proposed in the companion paper on Suslin's homomorphism
are unnecessary for Theorems~\ref{ma}, \ref{mb} and
Corollary~\ref{mc}. Section~\ref{sec:independent} gives independent
finite checks of the predicted signs. Those checks alone do not
establish the required integral inclusion.

\section{Proof strategy and dependencies}\label{sec:plan}
\hd{The value}
Write $\mathcal C_0,\mathcal C_1$ for the two chains constructed in
Section~\ref{sec:two-triples}. The sign in the difference is fixed by
the two marked half-periods. The route to Theorem~\ref{ma} is
\[
 \underbrace{-4\pi L'_6(-1)=D(\mathcal C_1-\mathcal C_0)}_{\text{translation average}}
 \ \underbrace{=4D(T_v)}_{\text{3,506 relations}}
 \ \underbrace{=4D(X_6)}_{\text{1,158 relations}} .
\]
The first certificate uses the conjugate $\bar v$. The second
works over $E$ before imposing any alternating symmetries.
For the value formula alone one needs the Artin and functional
equations in Lemma~\ref{lem:arb}. The Sato coordinate in the same
lemma identifies the rational class at the end.

\hd{The lattice}
For $m=3,6$ let $\chi$ run through the characters of $G$ of order $m$. The exact-conductor condition $\chi(U)\ne1$ is common to both pairs. Faithfulness occurs only for $m=6$.
For $B_0\in\Lambda_E^{\epsilon_m}$ define its rational coordinate by
\begin{equation}\label{eq:coord}
 B_0=-n_m(B_0)A_m .
\end{equation}
Section~\ref{sec:real} proves $A_m\ne0$. We prove integrality of this coordinate on the entire lattice before locating any generator. The three small primes require no determinant theorem. At the other primes the main proof compares the image of $A_m$
with a primitive class. Alternatively Sections~\ref{sec:sevenCGZ}
and~\ref{sec:997} treat all remaining primes below 1000 by finite
calculations. Only primes $p\ge1009$ then need the argument of
Sections~\ref{sec:character}--\ref{sec:large}. The diagram separates these two arguments.
For an arithmetic proof of the sextic value that avoids the
two certificates, Section~\ref{sec:secondproof} uses the marked
model of Sections~\ref{sec:geofield}--\ref{sec:marked}, the triple
of Appendix~\ref{sec:altgeo}, the tests of Section~\ref{sec:finite}
and the realization calculation of Sections~\ref{sec:character}--\ref{sec:large}.
The following diagram describes the arithmetic argument.

\begin{center}
\begin{tikzpicture}[x=1cm,y=1cm,>=Stealth,font=\footnotesize,
 b/.style={draw,rounded corners=2pt,align=center,text width=3.98cm,inner sep=4pt,minimum height=1.02cm},
 ext/.style={b,dashed,draw=citeblue}, final/.style={b,thick,fill=black!6}]
\node[ext] (s) at (-4.72,0) {Direct integral (App.~\ref{sec:altgeo})\\or Sato \cite{S}, \cite{B}};
\node[ext] (k) at (0,0) {Eisenstein classes\\{}\cite{KLZ1}, \cite{KLZ2}};
\node[ext] (i) at (4.72,0) {Finite unit index\\\cite{RubGras}, \cite{OVGras}};
\node[b] (g) at (-4.72,-1.65) {Integral lift\\Section~\ref{sec:geometry} or App.~\ref{sec:altgeo}};
\node[b] (m) at (0,-1.65) {Real and finite images\\Section~\ref{sec:klz}};
\node[b] (r) at (4.72,-1.65) {Tame kernel and units\\Appendix~\ref{sec:tame}, Section~\ref{sec:character}};
\node[b] (l) at (-4.72,-3.3) {Tests at $2,3,5$\\Section~\ref{sec:finite}};
\node[b] (j) at (0,-3.3) {Primitive moment\\Section~\ref{sec:seven}, Appendix~\ref{sec:transfer}};
\node[b] (h) at (4.72,-3.3) {Chern integrality \cite{D}\\Section~\ref{sec:large}};
\node[b] (a) at (-4.72,-4.95) {Size bound\\Section~\ref{sec:real}};
\node[b] (z) at (0,-4.95) {Integral recognition\\Sections~\ref{sec:large}--\ref{sec:conclude}};
\node[b] (w) at (4.72,-4.95) {Mixed cycle\\Section~\ref{sec:short}};
\node[final] (f) at (-4.72,-6.6) {Sextic line\\Theorems~\ref{ma} and~\ref{mb}};
\node[final] (c) at (0,-6.6) {Cubic line\\Theorem~\ref{mb}};
\node[final] (y) at (4.72,-6.6) {Corollary~\ref{mc}\\Normal basis};
\foreach \i/\j in {s/g,g/l,k/m,i/r,r/j,m/j,j/z,h/z,l/z,a/z,z/f,z/c,c/y,w/y}
 \draw[->] (\i)--(\j);
\draw[->] (f.south) -- ++(0,-.35) -| (y.south);
\end{tikzpicture}
\end{center}
Dashed boxes mark principal external inputs. The short cycles of Section~\ref{sec:short} enter the tests on the left. Both projections use the same size bound. Appendix~\ref{sec:altgeo} gives an alternative regulator calculation. Appendices~\ref{sec:cusps} and~\ref{sec:fibre} provide a second comparison using full level four.

\section{Conjecture F by five-term relations}\label{sec:real}
\subsection{The two real coordinates}
For each $\chi$ of order $m\in\{3,6\}$ let
$e_\chi=6^{-1}\sum_{h\in G}\chi(h)^{-1}h$.
Extend real regulator coordinates linearly in the character coefficients.
\begin{lemma}\label{lem:arb}
One has
\begin{align*}
 D(e_\chi A_m)&=\frac{1-\chi(U)}3\pi L_m'(-1),\\
 D(A_m)&=\pi L_m'(-1)=-\frac{140^{3/2}}{8\pi^2}L_m(2),\qquad |D(A_m)|>5 .
\end{align*}
\end{lemma}
\begin{proof}
Taking imaginary parts in \cite[Thm.~1.1 and the formula following it]{S} gives
$D(\xi_j)=\pi\zeta'_{(2)}(-1,g^j)$ with Sato's $L_2=-D$. In the Fourier sum on $\xi_0$ the label for $g^j$ is $g^{-j}$. The projector on $A_m$ multiplies this sum by $2(1-\chi(U))$. The other four characters vanish under the product of the two operators. The conjugate characters have equal Hecke series, since conjugation inverts odd ideal classes, and $(1-\chi(U))+(1-\chi(U)^{-1})=3$.
The permutation representation for $C$ splits into the trivial and standard representations of $S_3$. The standard representation is induced from either order-three character over $k$. Tensoring the permutation representation by $1\oplus\chi_5$, with $\chi_5$ the quadratic character of conductor five, gives the representation for $E$. The twist of the standard constituent is induced from either order-six character, since $\chi_5|_{G_k}$ cuts out $H$. The conductor in $k$ of each inducing character is $(2)$. Thus there is no missing Euler factor at two and the Artin quotients are exactly $L_m$.

The conductor of each induced representation is
$|d_k|\Nm_{k/\Q}(2)=35\cdot4$ by the conductor formula for induction.
Equivalently the conductor--discriminant formula for the permutation
representations gives $|d_C|=140$ and
$|d_E|=5\cdot140^2=98000$. The signatures of $C,E,\Q(r)$
are $(1,1),(2,2),(2,0)$. Cancelling the factors in the completed
Dedekind quotients gives, for either $m$,
\[
 \mathcal L_m(s)=140^{s/2}2(2\pi)^{-s}\Gamma(s)L_m(s)
              =\mathcal L_m(1-s).
\]
Finiteness at $2$ forces $L_m(-1)=0$ because $\Gamma$ has a simple
pole at $-1$. Its residue there is $-1$, giving
\[
 -\frac{4\pi}{\sqrt{140}}L'_m(-1)=\frac{70}{\pi^2}L_m(2).
\]
In particular $D(A_m)$ has negative sign once $L_m(2)>0$. Each Euler polynomial has at most two inverse roots, all of modulus at most one. The quotients are positive at $s=2$, so
\[
 L_m(2)\ge\prod_{\ell\ {\rm prime}}(1+\ell^{-2})^{-2}
 \ge\prod_{j=2}^{\infty}(1-j^{-2})^2=\tfrac14.
\]
This gives the strict lower bound since $140^{3/2}>160\pi^2$.
\end{proof}
For a direct check on the Fourier convention take any $B_0$ on the indicated line. If $D(B_0)=d$, the coordinates at $g^j$ in increasing order are
\[
 (d,-\epsilon_m d,0,\epsilon_m d,-d,0).
\]
Indeed $g$ conjugates $a$ and negates $r$, whereas $g^2a$ is real. The projected value is $d(1-\epsilon_m\chi(g)^{-1})/3=d(1-\chi(U))/3$. This argument applies also to the direct construction in Appendix~\ref{sec:altgeo}.

\subsection{Two triples of isogenies}\label{sec:two-triples}
Put $V=\sqrt{35}/2$, $\eta=\tau/3$ and $I=(3,\tau)$.
The following table gives oriented bases of a target lattice $\Lambda_b$
and a source lattice $\Lambda'_b$, together with two marked points of
the target.
\[
\begin{array}{c|cc|cc}
 b&\Lambda_b&\Lambda'_b&P_b&Q_b\\\hline
 0&(1,\tau)&(3,\tau-1)&1/2&\tau/2\\
 1&(1,\eta)&(1,\tau)&(1+\eta)/2&1/2
\end{array}
\]
In each row $\Lambda'_b=\Lambda_b\cap\eta^{-1}\Lambda_b$.
Multiplication by $(\lambda_1,\lambda_2,\lambda_3)=(1,\eta,1-\eta)$
gives three isogenies from $A'=\Cc/\Lambda'_b$ to $A=\Cc/\Lambda_b$.
In the indicated bases their matrices are
\[
\begin{array}{c|ccc}
0&\begin{pmatrix}3&-1\\0&1\end{pmatrix}&
\begin{pmatrix}0&-3\\1&0\end{pmatrix}&\begin{pmatrix}3&2\\-1&1\end{pmatrix}\\[5pt]
1&\begin{pmatrix}1&0\\0&3\end{pmatrix}&
\begin{pmatrix}0&-3\\1&1\end{pmatrix}&\begin{pmatrix}1&3\\-1&2\end{pmatrix}
\end{array}
\]
by $\tau^2=\tau-9$. Their degrees are $3,3,5$.
Each induces an isomorphism on two-torsion. Since
$\lambda_1=\lambda_2+\lambda_3$, the images of any nonzero
source half-period exhaust the three nonzero target half-periods.

Suppress $b$ and set $P=P_b$, $Q=Q_b$, $R=P+Q$.
On the target let
\[
 f_0(z)=\frac{\wp_{\Lambda_b}(z)-\wp_{\Lambda_b}(P)}
                  {\wp_{\Lambda_b}(z)-\wp_{\Lambda_b}(Q)},
 \qquad f(z)=f_0(z)/\sqrt{f_0(R)} .
\]
Then $f$ is even with divisor $2(P)-2(Q)$ and $f(z+R)f(z)=1$,
by the divisor and the value of the product at the origin.

On $A'/\{\pm1\}$ list in lexicographic order the points in the union of the supports of
the three divisors of $f(\lambda_i z)$. In source basis coordinates
choose the smaller of each pair $\pm z$ in $[0,1)^2$. Write $m_j$ for the column
of orders at a point $j$. Over $P$, a half-period contributes $1$
and a pair of opposite non-half-periods contributes $2$, by the
local degrees of the quotient. Reverse signs over $Q$.
For the source coordinate divide the original source variable
by $3$ in row zero and leave it unchanged in row one. The resulting
source lattices have bases $(1,T_b)$, with
\[
 T_0=(\tau-1)/3,\quad T_1=\tau,\qquad
 H_0=1/2,\quad H_1=(1+T_1)/2 .
\]
In this normalized variable take
$W(z)=1/(\wp_{T_b}(z)-\wp_{T_b}(H_b))$.
Omitting the pole, set
\[
 \mathcal C_b=\sum_{i<j<l}\det(m_i,m_j,m_l)
 \left[\frac{W_l-W_i}{W_j-W_i}\right].
\]
Affine changes of $W$ leave the arguments unchanged.
Each list contains eleven points before omitting the pole
and gives 48 nonzero terms.

\subsection{Translation averaging and the ray class series}
\begin{lemma}\label{lem:two-averages}
For $m=3,6$ one has
\[
 D(\mathcal C_0+\epsilon_m\mathcal C_1)=4\pi L'_m(-1).
\]
\end{lemma}
\begin{proof}
Put $L=\log|f|$. In the original source variable, with
complex orientation, write
\[
 J=\int_{A'} L(z)\,dL(\eta z)\wedge dL((1-\eta)z).
\]
At a common singularity the leading singular differentials
are multiples of $d\log|z-z_0|$, whose wedge vanishes.
The remaining terms are locally integrable. Integration by parts
on a punctured surface has boundary error
$O(h(1+|\log h|^2))$ at radius $h$. The trilinear integral
therefore alternates and vanishes on constant slots.
On the quotient line, for $x=r_0e^{i\theta}$, it gives
\begin{align*}
 &\int_{\Cc}\log|t-x|\,d\log|t|\wedge d\log|t-1|\\
 &\quad=-\pi\sum_{n\ge1}\frac{\sin(n\theta)}n
    \min(r_0,1/r_0)^n(1/n+|\log r_0|)=-\pi D(x).
\end{align*}
Indeed, on the circle $|t|=s$ put $h_c(s)=\min(s/c,c/s)$.
The angular Fourier terms of the first factor are
$-h_{r_0}(s)^n\cos(n(\arg t-\theta))/n$, apart from a constant.
The angular derivative of the last logarithm has terms
$h_1(s)^n\sin(n\arg t)$. Integrate in angle away from $s=r_0,1$,
then split the radial integral of
$(h_{r_0}(s)h_1(s))^n\,ds/s$ at $r_0,1$.
The integrated series converges absolutely. Inversion gives
the last equality for $r_0>1$. Expanding the three divisors,
cycling the slots and pulling back under the double cover gives
\begin{equation}\label{eq:smallJ}
 J=-2\pi D(\mathcal C_b).
\end{equation}

\hd{Averaging}
We use the logarithmic form of the Chow dilogarithm
\cite[\S1]{B}. The argument up to the Fourier calculation works
for any complex tori $A',A$ and isogenies $1,\eta,1-\eta$
inducing isomorphisms on two-torsion, with the marked function $f$
as above. Here $1$ denotes the map induced by the inclusion of
lattices. We will use this observation again in Appendix~\ref{sec:altgeo}. For $H\in A'[2]$ set
\[
 (z_1,z_2,z_3)=(s+t+H,s+\eta H,t+(1-\eta)H),
 \quad g_i=f(z_i).
\]
Here $H$ in the first entry means its image under $\lambda_1$.
Write $L_i=\log|g_i|$, $\theta_i=\Im(dg_i/g_i)$ and set
\[
 \Omega_H=\tfrac13\sum_{\rm cyc}
 L_i(dL_j\wedge dL_l-3\theta_j\wedge\theta_l),\qquad
 \mathcal B=\tfrac14\sum_H\Omega_H .
\]
Off the divisors, $d\Omega_H$ is the real part of the wedge of three
holomorphic logarithmic differentials on a surface, hence zero.
Since $d\theta_i=2\pi[\Div(g_i)]$, the distributional derivative is
\[
 d\Omega_H=2\pi\sum_{\rm cyc}
 [\Div(g_i)]\wedge(L_j\theta_l-L_l\theta_j).
\]
There are no triple intersections because $z_1=z_2+z_3$
and $\{P,Q\}+\{P,Q\}=\{0,R\}$. At double crossings the
two divisors are transverse. The singular factors are logarithms
or simple poles in separate local coordinates. Successive integration
in the two variables gives the distributional rule above with
locally integrable traces and no extra point term.

On $z_i=P$ pair $H$ with $H+H'$ where $\lambda_iH'=R$.
The divisor sign changes. The other two shifts are $P,Q$ in some
order. By evenness and $f(z+R)=1/f(z)$, the other two values
$(g_j,g_l)$ become $(g_l,1/g_j)$ or $(1/g_l,g_j)$.
Both transformations preserve $L_j\theta_l-L_l\theta_j$
tangentially. This pairs each zero contribution with a pole
contribution and proves $d\mathcal B=0$.

For $j_w(z)=(\eta z,(1-\eta)z)+w$ let
$\mathcal I(w)=\int_{A'}j_w^*\mathcal B$, omitting the singular points.
On a complex curve $\theta_j\wedge\theta_l=dL_j\wedge dL_l$.
Alternation and translation by $H$ on $A'$ therefore give
$\mathcal I(0)=-2J$, and similarly for every translate using the translated
triple. The function $\mathcal I$ is continuous. Locally the logarithms
are smooth terms plus multiples of $\log|z-z_0(w)|$ with smoothly
moving centres, since the isogenies are unramified. They are
continuous in $L^3$ and their differentials in $L^{3/2}$.
One slot stays regular locally. If both differentiated slots
are singular, a cutoff $\phi$ and integration by parts replace
$\int\phi L_1\,dL_2\wedge dL_3$ by
$-\int L_2\,d(\phi L_1)\wedge dL_3$.
The same small-circle estimate holds at a collision.
H\"older's inequality now gives continuity in every case.

Convolving $\mathcal B$ with a smooth probability density gives
a smooth closed form whose integral on $j_w$ is independent
of $w$ by homotopy. By Fubini, justified by local integrability
on the surface and the bounded derivative of $j_w$, this integral
is the corresponding convolution of $\mathcal I$. Its constant value is
the Haar mean of $\mathcal I$. Passing to an approximate identity gives
$\mathcal I(0)=\int \mathcal I(w)\,dw$ by continuity. This gives the claimed
translation average without requiring the individual currents
$\Omega_H$ to be closed.

\hd{Frequencies}
Scale both lattices and all marked lifts in a given row by
the same factor, $1$ in row zero and $\sqrt3$ in row one.
The target now has area $V$ and the source has area $3V$.
Let $\Lambda$ be the scaled target lattice. For $k\in\Lambda^*=i\Lambda/V$
write $e_k(z)=\exp(2\pi i\Re(\bar k z))$ and
$d_k=e_k(P)-e_k(Q)$. The Laplacian
$\Delta L=4\pi(\delta_P-\delta_Q)$ in flat area gives
$\widehat L(k)=-d_k/(\pi V|k|^2)$ for $k\ne0$
with probability Haar measure.
The translation mean retains only $(k,-k,-k)$.
Pullback by a multiplier conjugates that multiplier on covectors.
Thus, with $\det(a,b)=\Im(\bar a b)$, the determinant in the last
two slots, before the factor $(2\pi i)^2$, is
\[
 \det(-\bar\eta k,-\overline{1-\eta}\,k)
 =\Im(\eta\overline{1-\eta})|k|^2=\tfrac V3|k|^2 .
\]
The source area cancels the factor $1/3$ and $d_k^3=4d_k$, giving
\[
 J=-4\pi^2V^2\sum_{k\ne0}|k|^2\widehat L(k)^3
   =\frac{16}{\pi V}\sum_{k\ne0}d_k|k|^{-4}.
\]
For justification, smooth $L$ by the heat kernel after translation
averaging. Both $L$ and its first derivatives converge in $L^{3/2}$.
By Young's and H\"older's inequalities the mean of
$|F_1(s+t)F_2(s)F_3(t)|$ is at most the product of the
three $L^{3/2}$ norms. The smoothed means therefore converge,
and the remaining series are dominated by a constant times
$\sum_{k\ne0}|k|^{-4}$.

\hd{Ray classes}
Let $\mathfrak g=[I]$ in the ray class group modulo $2$,
and put $Z_j=\zeta_{(2)}(2,\mathfrak g^j)$.
The ideal $I$ is nonprincipal since $m^2+mn+9n^2$ cannot be three.
Since $I^2=(\tau)$ and $\tau$ has order
three modulo two, $\mathfrak g$ generates the group.
Conjugation gives $Z_{-j}=Z_j$.
The determinant pairing modulo two shows that $d_{i\lambda/V}$
is $2$ on the class of twice a lift of $P$, $-2$ on that of $Q$,
and zero elsewhere. For $\Lambda=\mathfrak a/\sqrt{\Nm\mathfrak a}$
with $\mathfrak a=\OO_k$ or $I$, write
$\lambda=\alpha/\sqrt{\Nm\mathfrak a}$.
The ideal $(\alpha)\mathfrak a^{-1}$ has norm $|\lambda|^2$.
Each nonzero residue class of $\alpha$ modulo $2\mathfrak a$
maps onto its ray class of integral ideals exactly twice, by the
two possible generators $\pm\alpha$. Indeed equality of ray
classes gives a generator ratio congruent to one at two, and
the units reduce to one there.
In row zero the residues for $P,Q$ are $1,\tau$, giving
exponents $0,2$. In row one the lifts in $I$ are $3+\tau,3$.
Since $I$ is prime to two, reduction identifies $I/2I$ with
$\OO_k/2$. The residues $\tau^2,1$ give exponents $4-1=3$
and $0-1=5$ modulo six. More explicitly, for $(i,j)=(0,2)$
and $(3,5)$ respectively, the two signs of the lift and the
two units of phase difference give
\[
  \sum_{k\ne0}d_k|k|^{-4}=4V^4(Z_i-Z_j).
\]
Here $|k|=|\lambda|/V$. Hence \eqref{eq:smallJ} yields
\[
 D(\mathcal C_0)=-\frac{32V^3}{\pi^2}(Z_0-Z_2),\qquad
 D(\mathcal C_1)=-\frac{32V^3}{\pi^2}(Z_3-Z_1).
\]
The character of order $m$ takes $\mathfrak g^3$ to $\epsilon_m$.
In either reciprocity convention
$L_m(2)=Z_0-Z_2+\epsilon_m(Z_3-Z_1)$.
Since $8V^3=35^{3/2}$, the functional equation in
Lemma~\ref{lem:arb} gives the assertion.
\end{proof}

\subsection{Certifying the coordinates of the two chains}\label{sec:coordinates}
Write $e=\exp(2\pi i/5)$. All the coordinates used below, after
normalization, belong to
\[
 M_5=N(e)=\Q(a,t,e),\qquad r=1+2e+2e^4 .
\]
The field $\Q(t,e)$ is abelian of degree eight. The irreducible
cubic has no root there, so the products $a^it^je^k$ with
$0\le i<3$, $0\le j<2$, $0\le k<4$ form a basis. We order them
by $8i+4j+k$. The field $M_5$ contains fifth roots of unity.
The auxiliary field $M$ of Section~\ref{sec:geometry} will be used
only in the arithmetic argument.

For each isogeny of degree $d$, all the inverse images of $P,Q$
lie on the grid of denominator $2d$, by the adjugate matrix.
The program \texttt{geometry.py} enumerates this grid, combines
opposites, and checks the poles and all the signed determinants
against \texttt{cycle.json}. Thus the list of arguments depends
only on the two triples and the chosen coordinates.

\hd{The Legendre parameter}
Normalize $W$ by the affine map carrying the two remaining nonzero
half-periods, in list order, to $0,1$. Denote the normalized
coordinate by $X$ and the value at the old origin by $\ell$.
The double cover is branched at $0,1,\ell,\infty$. With the
anchor as origin it has a Legendre model. Its invariant and the
duplication map in this coordinate are
\[
 j(\ell)=256\frac{(1-\ell+\ell^2)^3}{\ell^2(1-\ell)^2},
 \qquad d_\ell(X)=\frac{(X^2-\ell)^2}{4X(X-1)(X-\ell)} .
\]
The source lattices, up to scaling, are $(3,\tau-1)=\bar I$ and
$\OO_k$. They account for both ideal classes. Hence the sum and
product of their invariants are integers by the Hilbert class
polynomial theorem \cite[Thm.~22.5]{CMclass}. The interval
calculation below places them within $2^{-270}$ of $-117964800$
and $-134217728000$. Their exact polynomial is therefore
\[
 H(J)=J^2+117964800J-134217728000.
\]

\hd{Identifying a root}
The two proposed values of $\ell$ are recorded in \texttt{verify.py}.
The remaining coordinates are in \texttt{raw.json}. The 13-entry
records use $a^it^jr^k$ with $j,k<2$ and the 25-entry records use
the basis of $M_5$ above. In both cases the denominator is the
negative of the final entry. We compute in the field by reducing
$a^3=2-2a$, $t^2=-7$ and $\Phi_5(e)=0$. To fix the embedding, isolate
the positive root $a_0$ of the cubic by bisection and use
$a=(-a_0+i\sqrt{8+3a_0^2})/2$. The expression for $a'$ in
Section~\ref{sec:intro} is a root with negative imaginary part.

The parameter satisfies $H(j(\ell))=0$. At the other eight
non-half-period points of each list the double has order three
or five, as read off from the grid. Translation of the origin by
a half-period does not change the order of this double. Since
$2\equiv-1\bmod3$ and $4\equiv-1\bmod5$, the equations on the
quotient are, respectively,
\[
 d_\ell^{\circ2}(X)=d_\ell(X),\qquad
 d_\ell^{\circ3}(X)=d_\ell(X).
\]
For each equation let $F$ be the polynomial obtained by clearing
denominators. The analytic value $x$ is a root by the preceding
arguments. The proposed algebraic value $y$ is a root by exact
substitution, with all the required denominators nonzero.
The checker encloses the polynomial divided difference $F[x,y]$
and excludes zero. Hence $(x-y)F[x,y]=F(x)-F(y)=0$ implies $x=y$.
It identifies $\ell$ first, so that the same parameter occurs on
both sides of each duplication test.

\hd{Interval bounds}
For $T=T_b$, $q=\exp(2\pi iT)$, $w=\exp(2\pi iz)$ and
$K(w)=w/(1-w)^2$, we use, up to an additive constant,
\[
 \frac{\wp_T(z)}{-4\pi^2}
 =K(w)+\sum_{n\ge1}\big(K(q^nw)+K(q^n/w)\big)+\mathrm{const}.
\]
This follows by summing the defining lattice series along
horizontal rows using $\sum_{m\in\Z}(z+m)^{-2}=\pi^2\csc^2(\pi z)$.
Both the constant and the common scale disappear on normalizing $W$.
Here $|q|<2^{-8}$ and $0\le\Im z/\Im T<1$. For $n>66$ the two
arguments have modulus at most $2^{-8(n-1)}$ and
$|K(h)|\le4|h|$ in this range. Summing gives a tail bounded in
the complex $\ell^1$ norm by $32\cdot2^{-528}$. The program
\texttt{balls.py} uses integer centres and radii with denominator
$2^{512}$. It bounds $\pi$ by Machin's formula and alternating
series, and evaluates exponentials by dividing the exponent by
$64$, using the Taylor polynomial through degree $130$ with
remainder at most $3/131!$, then squaring six times. The scaled
argument has norm at most one in every call.

\subsection{The two five-term certificates}\label{sec:certs}
Write
\[
 R(x,y)=[x]-[y]+[y/x]-[y(1-x)/(x(1-y))]+[(1-x)/(1-y)] .
\]
In the first calculation only, impose the alternating symmetries
$[1-z]=[1/z]=-[z]$ on the free rational symbol space. The
Bloch--Wigner function respects these symmetries and annihilates
$R(x,y)$ by the five-term identity \cite[\S2]{ZagierFive}.

\begin{lemma}\label{lem:3506}
In the alternating symbol space over $M_5$ the finite certificate
gives the equality
\begin{equation}\label{eq:640}
 640\big(\mathcal C_1-\mathcal C_0+4\mathcal T(\bar v)\big)
       =\sum_{i=1}^{3506} n_iR(x_i,y_i).
\end{equation}
\end{lemma}
\begin{proof}
The data file \texttt{flat.json} in the directory \texttt{five}
is part of the proof. It contains the multiplier, 99 labels for
the left side, 4,979 field elements and 3,506 rows. Each element
has 24 numerators in the displayed basis and an unchanged final
denominator. Each row gives two zero-based indices, its signed
multiplicity and five labels.

For clarity we give the checking rule. For $[x/y]$ reject
$x y(x-y)=0$. Write its label as $6q+b$, $0\le b<6$. Select pair
$b$, starting at zero, in
\[
 (x,y),\ (y-x,y),\ (y,y-x),\ (x,x-y),\ (x-y,x),\ (y,x)
\]
and multiply its coefficient by $(-1)^b$. These six ratios
are exactly the alternating orbit. Store the first resulting
pair $(m,l)$ for $q$. Compare each subsequent pair $(U,W)$
by the field equality $mW=Ul$. Distinct labels need not give
distinct field values.

Starting from zero, add the terms of the left side in the order
$\mathcal C_1,-\mathcal C_0,4\mathcal T(\bar v)$ with the common
factor $640$. Obtain $\bar v$ by replacing $a$ by $a'$ and fixing
$r$. Subtract each row with signs $+,-,+,-,+$ and its multiplicity.
The program \texttt{independent.py} forms the arguments again
from the certified coordinates. All $99+5\cdot3506=17629$
insertions pass the field tests, and each of the 4,225 resulting
integer coefficients is zero.
\end{proof}

\begin{lemma}\label{lem:smallcycle}
The chains $X_6$ and $T_v$ are integral Bloch cycles and
$5(X_6-T_v)=0$ in $B(E)$. The formal half of $T_v$ has nonzero
integral boundary.
\end{lemma}
\begin{proof}
Direct substitution of $u,x$ gives $v\sigma(v)=1$ and
$v+v^{-1}=1+a+a^2$. Reduction by the cubic equation gives
\[
 v^6+v^5-2v^4-5v^3-2v^2+v+1=0,
 \qquad v(1-v^5)(1-v)=(1-v^2)^4 .
\]
The second identity follows by multiplying the polynomial by
$-(v-1)^2$. Consequently
\[
 \delta([v^5]-10[v^2]+5[v])
 =5v\otimes\frac{(1-v^5)(1-v)}{(1-v^2)^4}=-5v\otimes v .
\]
Doubling kills this diagonal. To see that the diagonal itself
survives, take the place over $19$ with $(a,r)=(5,9)$ in the
residue field. Both roots are simple and $v$ reduces to $10$,
with $10^9=-1$ modulo $19$. Map $E^\times$ to $\FF_2$ by the
square class of the unit part for a fixed uniformizer. Tensoring
this homomorphism with itself kills the symmetric sums, and
sends the displayed boundary to one.

For the comparison work over $E$ in the basis $a^ir^j$,
$0\le i<3$, $0\le j<2$. In the free abelian symbol group the
second certificate gives
\begin{equation}\label{eq:1158}
 5(X_6-T_v)=\sum_{i=1}^{1158} m_iR(s_i,t_i).
\end{equation}
The program \texttt{verify\_E.py} forms $P(r)-P(-r)$ and $T_v$
and reads \texttt{data/X6\_three.json}. It verifies the
encoded residual $5T_v$, checks admissibility of every pair and
subtracts the rows from $5X_6-5T_v$. The coefficient at every
individual field element is zero, with no alternating symmetry
imposed. This proves \eqref{eq:1158}. Since $\delta(T_v)=0$,
we get $5\delta(X_6)=0$. All torsion in $\mathcal T_E$ is killed
by two, so $\delta(X_6)=0$. Thus the relation holds in $B(E)$,
and $X_6=T_v$ in $\Lambda_E$.
\end{proof}

\begin{proof}[Proof of Theorem~\ref{ma}]
Apply $D$ to \eqref{eq:640} and \eqref{eq:1158}. Since complex
conjugation changes the sign of $D$, Lemma~\ref{lem:two-averages}
gives
\[
 -4\pi L'_6(-1)=D(\mathcal C_1-\mathcal C_0)
 =-4D(\mathcal T(\bar v))=4D(T_v)=4D(X_6).
\]
The factors $640$ and $5$ have only been cancelled in $\R$.
By the Artin factorization,
\[
 L_{E/C}(s,\chi_{E/C})=L(s,\chi_5)L_6(s),\qquad
 L(-1,\chi_5)=-\frac52\sum_{h=1}^4\chi_5(h)B_2(h/5)=-\frac25,
\]
where $B_2(z)=z^2-z+1/6$. As $L_6(-1)=0$, this gives
$L'_{E/C}(-1,\chi_{E/C})=2D(X_6)/(5\pi)=6D(\Xi_E)/(5\pi)$.

For the assertion about the rational class, $X_6$ is anti-invariant
by construction and is a cycle by Lemma~\ref{lem:smallcycle}.
Both $X_6$ and $A_6$ therefore lie in the same one-dimensional
rational space. The linear map $D$ is nonzero on it by
Lemma~\ref{lem:arb}. As $D(A_6)=-D(X_6)$, injectivity on this
line gives $A_6=-X_6$. This last inference concerns classes over
$E$ and makes no identification of integral lifts over $M_5$.
\end{proof}

\subsection{A bound for the arithmetic proof}
\begin{lemma}[Recognition on a line]\label{recog}
Let $A$ be nonzero on a rational Bloch line, $|D(A)|\ge H_0>0$. Suppose that $B_0=-nA$ with $n\in\Z$ and that $B_0$ is represented by $\sum c_j[z_j]$ of weight $\mathrm{wt}(B_0)=\sum |c_j|$. If $n\equiv\delta\bmod b_0$ with $\delta=\pm1$, $b_0\ge3$, then
\[
 3\mathrm{wt}(B_0)<(b_0-1)H_0\quad\Longrightarrow\quad n=\delta .
\]
\end{lemma}
\begin{proof}
By inversion take $s=|z|\le1$. The argument of $1-z$ has absolute value at most $\arcsin s\le\pi s/2$. Thus $|D(z)|\le\pi^2/6+\pi/(2e)<3$ by the series and $s|\log s|\le 1/e$. This bounds $|n|$ strictly below $b_0-1$, whereas every other integer in the residue class has magnitude at least $b_0-1$.
\end{proof}

\section{A geometric integral lift}\label{sec:geometry}
The aim is to construct two integral Bloch cycles over a single auxiliary
field whose rational images are $4A_3$ and $4A_6$ respectively. We use
the level-four expression of \cite[Prop.~4.7]{S}. In this section $X$ denotes
the quotient coordinate of an elliptic curve. The comparison chains
are denoted by $X_3,X_6$.
Choose a short model of the principal CM curve $\Ec/H$ uniformized by $\Cc/\OO_k$, with the marked model specified in \S\ref{sec:marked}, quotient coordinate $X$ and origin $O$. Mark $D_0=1/2$ and $D_2=UD_0$. The three nonzero points of $T=\Ec[2]$ are conjugate over $H$ by the Weber function theorem \cite[Thm.~2.8]{BC}, since $[N:H]=3$. Call the remaining point $D_1$. Write $e_i=X(D_i)$ and
\[
 F_i=\frac{X-e_i}{\prod_{j\ne i}(X-e_j)},\qquad
 \ker\chi_i=\{O,D_i\},\quad \chi_i:T\to\{\pm1\}.
\]
On the curve $\Div F_i=2\sum_{W\in T}\chi_i(W)[W]$. Use additive notation for functions modulo constants. Translation by $W$ multiplies $F_i$ by $\chi_i(W)$ in this notation. Divisors give, for $a_i=X-e_i$ and the division function $d=d_4$,
\[
 a_i=-\tfrac12\sum_{j\ne i}F_j,\qquad
 y=-\tfrac12\sum_j F_j,\qquad d=4y+y\circ[2].
\]
The last divisor is $\sum_{P\in\Ec[4]}[P]-16[O]$.

Use the alternating lift $h_D=-H_{\ca(D)}$ of \cite[Def.~1.6 and Thm.~1.8]{B} with \cite[(4.15), (4.22)]{S}. It kills a constant slot, scales by the degree on pullback, and sends $(f,1-f,v)$ to $\sum_P\ord_P(v)[f(P)]$ in $\PB(\ca)_\Q$. The signs follow from $\delta_3([f]\otimes v)=f\wedge(1-f)\wedge v$
and $\partial^{(3)}([f]\otimes v)=-[f(P)]\ord_P(v)$ at unit places.
Degenerate symbols are zero. We work over the algebraically closed
field $\ca$ throughout the reciprocity calculation. For $V=bQ+L$ put
\[
 J_i(b,L)=\he(F_i(Q),F_i(Q-V),F_i(V)),\qquad
 \Delta_b(L)=J_2(b,L)-J_0(b,L).
\]
For $b=\pm\rho$, sum the triples over $V\mapsto V+W$ for $W\in T$, and average $Q\mapsto Q+s$ over $s\in T$. Since $b$ acts as 1 on $T$, the character factor is
\[
 \tfrac14\sum_{s,W\in T}\chi(s)\eta(W)\nu(s+W)=4\,{\bf1}_{\chi=\eta=\nu}.
\]
Only the parameter translation is averaged, since its degree is one.
The four shifts within a coset are summed. The product of the three
coefficients is $(-1/2)(-2)^2=-2$. The invariant part $y\circ[2]$
cannot survive an $a_i$ slot. In forward order $(a_i,d,d)$ the
contribution at one slope is $-8\sum_{j\ne i}J_j(b,L)$.

For clarity put $V_S(Q)=\rho Q+T_0+S$, with $T_0$ a point of order five, hence outside $\Ec[4]$. In our sign convention the part of \cite[(4.27)--(4.28)]{S} depending on $i$ is
\begin{align*}
 H_f(u,v)&=\he(f(u),d(u-v),d(v))-\he(f(u),d(u+v),d(v)),\\
 b_{D_i}&=C_*-\frac{1}{4\cdot4^6}\sum_{S\in\Ec[4]}
 \big(H_{a_i}(\mathrm{id},V_S)-H_{a_i}(V_S,\mathrm{id})\big),
\end{align*}
where $C_*$ is independent of the marking. The coefficient contains the graph difference already taken in \cite[proof of Prop.~4.7]{S}. With $n=4$ the factors there give
\[
 \frac1{8n^4}\frac1{2n^4}\,n^2\cdot 2\cdot(-2)
       =-\frac1{4n^6}.
\]
The sign of the additional exchange inside the displayed expression
is fixed after projecting. Indeed put $p_\xi f=\frac14\sum_s\xi(s)f(Q+s)$. The divisors above give $p_{\chi_j}a_i=-{\bf1}_{j\ne i}F_j/2$ and $p_{\chi_j}d=-2F_j$, with $p_1a_i=0$. In the interchanged summand the three translation arguments are $s+W,W,s$ instead of $s,W,s+W$. The same character test leaves the same three functions in reversed order, since $F_j$ is even. This proves the minus sign for the swap at this stage. In particular there is no pointwise antisymmetry assumption about $H_f$ for arbitrary $f$.
The second triple replaces $(\rho,L)$ by $(-\rho,-L)$. The interchanged term reverses the outer slots and has opposite coefficient, so both contributions add. The pure $d$ term cancels between markings. With $L_j$ a common torsion shift outside $\Ec[4]$ plus the four coset representatives of $\Ec[4]/T$, we get
\begin{equation}\label{eq:geoslope}
 b_{D_0}-b_{D_2}=\frac1{1024}\sum_{j=0}^3
 \big(\Delta_\rho(L_j)-\Delta_{-\rho}(-L_j)\big).
\end{equation}
Indeed the two sums over marks other than $0$ and $2$ have
difference $J_2-J_0$, and $(2\cdot8)/(4\cdot4^6)=1/1024$.

\subsection{Residues and the factor 1/32}
For $b\ne0,1$ the difference $\Delta_b(L)$ is independent of the torsion shift $L$. Here are details of the reciprocity argument. On $\Ec_Q\times\Ec_R$ put
\[
 B_i=F_i(Q)\wedge F_i(Q-R)\wedge F_i(R).
\]
Apply \cite[Cor.~1.13]{B} to $(B_2-B_0)\wedge f$. The sum is over all divisorial valuations of the surface
function field. Properness gives each one a centre on the product.

\textbf{Point centres.} A unit in the local ring of a closed point has constant residue at any divisorial valuation centred there. A term with such a slot disappears under the lifted residue. Thus only $Q,Q-R,R\in T$ need consideration. Extract the respective pullbacks of three fixed local parameters. Their exterior product has coefficient $8\chi_i(Q)\chi_i(Q-R)\chi_i(R)=8$ for either $i$. These terms cancel before taking the residue, including at infinitely near centres.

\textbf{Curve centres.} On a vertical or horizontal support
curve in one of the first three slots, the two remaining slots
restrict to proportional functions modulo constants by translation
and evenness. On $Q-R=W\in T$ the same assertion follows from
$F_i(R+W)=\chi_i(W)F_i(R)$ in additive notation. If $f$ also
has nonzero valuation one first divides it by a power of a
uniformizer. The two unchanged slots still have proportional
reductions, so the lifted residue vanishes.

Elsewhere the fourth slot contributes with a common minus sign.
For $L$ of order $m>1$, choose $\Div u_L=m[L]-m[O]$
using $\operatorname{Pic}^0(\Ec)=\Ec$. The map $(Q,R)\mapsto R-bQ$
is a smooth projection in new coordinates. Thus $f=u_L(R-bQ)$ has
two graph fibres with multiplicities $m,-m$. Reciprocity gives
$m(\Delta_b(L)-\Delta_b(0))=0$. Rationally this proves that
$\Delta_b(L)=\Delta_b(0)=:\Delta_b$, without any corresponding
assertion for the separate $J_i$.

For a point $P$ of order five, use successively
\[
 X(R-\tau Q-2P)-X(\bt Q+P),\qquad X(R-2P)-X(\rho Q+P).
\]
The diagonal and antidiagonal of the first give $R=Q+3P$ and $R=\rho Q+P$. Its moving pole is $R=\tau Q+2P$. Those of the second give $R=\rho Q+3P$ and $R=-\rho Q+P$, with pole $R=2P$. The remaining poles satisfy $\bt Q=-P$ or $\rho Q=-P$, excluding $Q\in T$. The first has zero slopes $1,\rho$ and a double pole of slope $\tau$. The second has zero slopes $\rho,-\rho$ and a double horizontal pole. These multiplicities come from the diagonal, antidiagonal and poles of the difference of two $X$ functions under finite \'etale pullbacks. On vertical, horizontal and slope-one components one slot is constant, away from the support at $T$ by the shifts. Thus $\Delta_\rho=2\Delta_\tau$ and $\Delta_{-\rho}=-\Delta_\rho$.

Let $T_\theta$ be the map on the quotient induced by $\theta\in\OO_k$ and define $\omega_i=F_i\wedge F_i(T_\tau)\wedge F_i(T_{\bt})$ on the line. Exchanging the last two slots gives $\Delta_\tau=2\hp(\omega_0-\omega_2)$, where the factor two is the degree of $X$. Before combining slopes, the coefficient of each signed slope after summing the cosets is $1/256$. The coefficient is $4\cdot 2\cdot 2\cdot 2/1024=1/32$, from the four cosets, the two opposite slopes, the slope doubling and the quotient degree. By \eqref{eq:geoslope},
\begin{equation}\label{eq:geoomega}
 \boxed{\res\Gamma=\tfrac1{32}\hp(\omega_0-\omega_2).}
\end{equation}
For this identification with $\Gamma$, \cite[(2.4) and (2.32)]{S} gives
the scalar $\sqrt{35}/(2\sqrt{35})\cdot 4/2=1$ since both units
are one modulo two. The principal pointed curve $(\Cc/2\OO_k,1)$ scales to $(\Cc/\OO_k,1/2)$. A lift of $U$ fixes $H$, hence also the model and the
CM endomorphisms, which in characteristic zero are determined by
their differentials in $k$. In \cite[(5.3)]{S} first choose the common shift, then its inverse image under a lift of $U$ before conjugating the second representative. Choice independence is \cite[Thm.~1.1]{S}. To make the common averaging explicit, take a finite extension $L/k$ normal over $k$ containing all the data and enlarge it by the conjugates of the witnesses. On symbols over $L$ write $P_N=|\Gal(L/N)|^{-1}\sum_{h\in\Gal(L/N)}h$. If $\widetilde U$ is the lift, $P_N\widetilde U=\widetilde U P_N$ since $N/k$ is normal. Use independence of the auxiliary choices twice on the principal pointed curve. Thus
\begin{align*}
 \res_{L/N}\Gamma&=P_N\big(b_{D_0}(T_0)-\widetilde U b_{D_0}(\widetilde U^{-1}T_0)\big)\\
 &=P_N\big(b_{D_0}(T_0)-b_{D_2}(T_0)\big).
\end{align*}
Here the notation records the shift, and the functions can be rescaled by constants as in \cite[\S4.4]{S}. The unaveraged difference is invariant over $N$ by
the root formula below, since every Galois element over $N$
permutes the complete divisor lists with their multiplicities.
Thus normalized averaging introduces no degree factor. One may take a common finite normal field for all choices and relation witnesses, since all equalities use only finitely many symbols.

\subsection{The integral expansion by translations}
Write $E_P=X-X(P)$ for $P\ne O$ and $E_O=0$ in additive notation on the line. In terms of linear factors $l_z=X-z$ the Steinberg rule gives
\begin{equation}\label{eq:georoot}
  \hp(l_a,l_b,l_c)=[(c-a)/(b-a)]
\end{equation}
for distinct finite roots. Take $f=(X-a)/(b-a)$, $1-f=(b-X)/(b-a)$
and $v=X-c$. At infinity the symbol is degenerate. Repeated slots
give zero by alternation. This also proves the invariance just used
in \eqref{eq:geoomega}.

Translation by $W\in T$ induces a M\"obius map $M_W$ with $M_W^*E_P=E_{P+W}-E_W$, by its zero and pole. Define
\[
 f_i=\sum_{W\in T}\chi_i(W)E_W=F_i,\qquad
 \Pi_j=\sum_{W\in T}\chi_j(W)M_W^*.
\]
Let $P$ be the sum of $E_Z$ over the four nonzero pairs $\{\pm Z\}$ in $\ker\tau$, and $Q$ the corresponding sum for $\bt$. For fixed $i$ define $j,l$ by $\chi_j=\chi_i\circ\tau$, $\chi_l=\chi_i\circ\bt$. Multiplication by $\tau$ on $T$ has order three, with inverse $\bt$. Thus the triples $(i,j,l)$ are cyclic permutations of one another. Put $B_j=\Pi_j P$, $C_l=\Pi_l Q$. We have
\begin{equation}\label{eq:geopull}
  F_i(T_\tau)=9 f_j+2B_j,\qquad F_i(T_{\bt})=9 f_l+2C_l. 
\end{equation}
Indeed the ramification index in the quotient over a two-torsion image is one on $T$ and two off $T$, since $\tau$ is \'etale. The divisor therefore gives $f_j+2\sum_{Z/\pm,W}\chi_j(W)E_{Z+W}$. Each of the four pairs contributes the correction $-f_j$ in $\Pi_j E_Z$, explaining the coefficient $1+2\cdot4=9$. The other formula is identical.

Each $\Pi_j P$ is a $\chi_j$-eigenvector under translations by reindexing. In a triple of distinct characters with product one, moving each $M_W^*$ simultaneously through $\hp$ gives a factor four on removing one $\Pi$. For instance $\hp(f_i,\Pi_j P,C_l)=4\hp(f_i,P,C_l)$ because $M_W^*C_l=\chi_l(W)C_l$. Apply this to each mixed term of \eqref{eq:geopull}. The two terms with one projector have coefficients $18\cdot4=72$ and the term with two has coefficient $4\cdot4=16$ after removing just the first projector. Since $f_l-f_i$ and $f_j-f_i$ are even as integral divisors, we can take both halves below on the integer
coefficient lists. Alternation removes the repeated $f_i$ term,
so that $72\cdot2=9\cdot16$ and
\begin{align*}
 \hp(\omega_i)&=81\hp(f_i,f_j,f_l)+16Z_i,\\
 Z_i&=9\hp(f_i,P,(f_l-f_i)/2)+9\hp(f_i,(f_j-f_i)/2,Q)\\
    &\hspace{9mm}+\hp(f_i,P,C_l).
\end{align*}
The leading term cancels between $i=0,2$. By \eqref{eq:geoomega} we have $2\res\Gamma=Z_0-Z_2=:Z$. By \eqref{eq:georoot} the displayed expression for $Z$ is an integral symbol chain. The identities of lifts here are rational.

\subsection{Field of definition}\label{sec:geofield}
Let $M=N k_{(\tau)} k_{(\bt)}$, the compositum with the two indicated ray fields. The coordinate $X$ is a Weber function on the short model, up to a change over $H$. By \cite[Thm.~2.8]{BC} the kernel coordinates lie in the respective ray fields. Their translates use $M_W$ over $N$. Thus the chain $Z$ is over $M$. The ideals $(\tau),(\bt)$ are the squares of the two primes over 3, since they have norm nine and
sum to the unit ideal. Each ray field has degree $6/2=3$ over $H$. Hence $M/k$ is abelian and $d=[M:N]\mid9$.
For the computations one can take equality. Both cubic extensions
over $H$ have inertia of order three at their respective primes
above three, by the ray sequence, and are unramified at the
other prime. The extension $N/H$ is ramified at two, where both
are unramified. These three cyclic cubic extensions therefore
give degree $27$ over $H$. A primitive point of the cyclic
kernel of either degree-nine endomorphism generates its CM
torsion module. Its Weber coordinate generates the corresponding
ray field over $H$, as all other Weber coordinates are rational
functions of it. The three shifted pole values on each side come
from the three pairs of primitive points. In particular the
degree-$108$ model in the computations has no extraneous factor.

We have $\mu(M)=\{\pm1\}$. The maximal abelian subfield of $N/\Q$ is $H=\Q(r,t)$ with quadratic discriminants $5,-7,-35$. Thus $N$ contains neither $i$ nor $\sqrt{-3}$ nor $\sqrt2$, and the odd extension $M/N$ cannot add them. For a prime $p\ge5$ the ramification index over $\Q$ at $p$ is at most two, since $M/k$ ramifies only
at two and three, excluding $\zeta_p$.

\hd{The three-primary torsion}
In fact $B(M)[3^\infty]$ is cyclic of order nine. To see the lower
bound, let a prime-to-three fractional ideal of $k$ have trivial
Artin symbol in both ray fields of moduli $(\tau)$ and $(\bt)$.
It has a generator congruent to one at the first modulus and another
at the second. They differ by a sign. Since $3$ splits in $k$, the
two local factors of the norm of the first generator are therefore
signs modulo nine. By cyclotomic reciprocity the ideal acts trivially
on $\Q(\zeta_9)^+$. Hence this real field is in $M$.
Conversely $M\subseteq k_{(18)}$, so the local conductor exponents at
three are at most two. The real cyclotomic field of level 27 cannot
be contained in $M$. At either place $k_v=\Q_3$ the unit $1+9$
acts nontrivially modulo signs at level 27.
By the torsion description in \cite{Su}, the order-$3^n$ subgroup of
$\Q/\Z(2)$ is fixed exactly when the cyclotomic action modulo $3^n$
takes values in $\{\pm1\}$. The Suslin kernel has order four here.
This proves the assertion. We shall only need the exponent bound.

The equality $Z=2\res\Gamma$ holds already in $\PB(M)_\Q$. Indeed, if a class becomes zero over $\ca$, its rational boundary was zero by injectivity on exterior squares. The class then lies in $B(M)_\Q$, where restriction is injective by transfer over a finite extension containing the relation witnesses. Thus $Z$ is rationally closed. Since $\mu(M)=\{\pm1\}$, torsion in the signed tensor quotient
is killed by two. Thus
\[
  2Z\in B(M),\qquad [2Z]_{\Q}=4\res_{M/N}\Gamma \quad\text{in }B(M)_\Q.
\]

The kernel of $\Gal(M/k)\to G$ is of odd order and the source
is abelian. There is therefore a unique involution $s$ over $\sigma$.
Put $\epsilon_3=1,\epsilon_6=-1$. For both $m=3,6$ we have
\begin{equation}\label{eq:geoY}
 Y_m=2(Z+\epsilon_m sZ)\in B(M),\qquad
 [Y_m]_{\Q}=4\res_{M/E}A_m.
\end{equation}
This uses neither integral descent of $Z$ to $E$ nor primitivity
of either comparison class.
\subsection{The marked curve}\label{sec:marked}
We now specify the model used for the finite tests. Put $\Ec:y^2=F(X)=X^3-3bX-2b$, where
\[
 b=\frac{-1126400+1589760r}{2428447},\qquad
 q_0(z)=\frac{176+1872r+(3348-372r)z+(132+1404r)z^2}{4123}.
\]
The three roots of $F$ are $(e_0,e_1,e_2)=(q_0(a_0),q_0(a),q_0(a'))$. The action of $U$ takes $e_0$ to $e_2$. Set
\begin{align*}
 u_0&=\frac{-140-204r}{589}+\frac{(-2820+1276r)t}{4123},\\
 c_0&=\frac{2303-885r-4425t+2303rt}{2356},\\
 R(X)&=\frac1{c_0}\left(X+\frac{6(u_0^2-b)}{X-u_0}
                           +\frac{4F(u_0)}{(X-u_0)^2}\right).
\end{align*}
In the power basis $a^i r^j t^l$, $0\le i<3$, $0\le j,l<2$, the verifier checks
\[
 F(X)(R'(X))^2=c_0\,(\sigma F)(R(X)),\quad
 c_0\sigma(c_0)=\tau^2,\quad F(u_0)\ne0.
\]
After clearing denominators the polynomial degree is at most 11, and 15 distinct rational abscissae are used. Thus $T_\tau=(\sigma R)\circ R$ has degree nine. Indeed $F(u_0)\ne 0$ precludes cancellation at the double pole,
and $R$ has a simple pole at infinity. Applying the differential
identity twice yields $F(T_\tau)=F(X)(T_\tau')^2/\tau^2$.
Its lift $(T_\tau,yT_\tau'/\tau)$ fixes the origin and has differential $\tau$. The conjugate $T_{\bt}=\kappa T_\tau$ has differential $\bt$.

The order is maximal as $\Z[\tau]=\OO_k$. Here $j=-58982400-26378240r$ and the conjugate has opposite sign. These two curves have CM by the same order and the class number is two. The principal $j(\tau)$ is negative by the product for the modular discriminant and $|e^{2\pi i\tau}|<10^{-8}$ with negative real parameter. In particular $E_4(\tau)>0$ from $\sigma_3(n)\le n^4$. Thus our model is principal. The point $1/2$ maps to $D_0$, the only nonzero real two-torsion point, since conjugating the identification changes it by at most a unit $\pm1$.
Indeed conjugation of the lattice sends $\tau$ to $1-\tau$, so
$1/2$ is its unique nonzero conjugation-fixed half-period.
Since $a_0$ is the real root and $g$ cycles $a,a',a_0$, we obtain
$X(D_0)=q_0(a_0)$ and $X(UD_0)=q_0(a')$.

There is a useful check on this choice. Replacing $U$ by $U^2$
in $(1+\epsilon_m\sigma)(1-U)\xi_0$ gives
$A'_m=(1+U)A_m=-U^2 A_m=-c_\infty A_m$. Thus
$D(A'_m)=D(A_m)$ at the displayed embedding. Yet
\[
 (\kappa-1)A'_m=(U^2-U)A_m,\qquad
 (U^2-U)^2=-3\quad\text{on }\ker(1+U+U^2).
\]
Since $A_m\ne0$ by the functional equation, the alternative
marking fails descent to $E$.

The discriminant and denominators are units at the places over $359$ and $15551$. On good reduction the kernels in use have orders prime to the residue characteristic. Equivalently, on the quotient a finite pole has multiplicity two away from the branch points, while infinity has multiplicity one. The four distinct poles found below therefore account for all eight finite degrees. Distinct specialization of the 35 coordinates keeps every difference of distinct roots in \eqref{eq:georoot} a unit.
At the chosen place the finite poles of each $T_\theta$ give the four nonzero kernel pairs. Translation by $D_i$ acts by $z\mapsto e_i+(3e_i^2-3b)/(z-e_i)$. This gives all entries of \eqref{eq:georoot} above. The verifier checks the two permutations on the $e_i$, both sets of poles, their translates and the signed local evaluations.

\section{Signed boundaries and the mixed cycle}\label{sec:short}
Let $V=(x,u,1-x,B,1+ux,r,-1)$ in the notation of Section~\ref{sec:intro} and write $V^e=\prod_i V_i^{e_i}$. If $V^e+V^f=1$, the contribution to the signed boundary of $c[V^e]$ is given by the matrix $c e f^t$. For a sum it suffices that the skew differences among the first six columns and rows vanish, that the skew differences involving the last index be even and that all diagonal entries be even. This follows by gathering the terms in $\mathcal T_E$ and using $(-1)^2=1$. No multiplicative independence is required.

\begin{lemma}\label{lem:cycles}
The cycles $X_3,X_6$ are integral, and the following eighteen rows define an integral element $Y=\sum c[V^e]\in B(E)$. The arguments of $Y$ and their complements are units away from two and five. The sums of absolute coefficients in $X_3,X_6,Y$ are respectively $42,52,28$.
\end{lemma}
\begin{center}\small
\begin{tabular}{@{}r@{\qquad}rrrrrrr@{\qquad}rrrrrrr@{}}\toprule
$c$&\multicolumn{7}{c}{$e$}&\multicolumn{7}{c}{$f$}\\\midrule
2 & 0 & 2 & 1 & 0 & -2 & 0 & 0 & 3 & 5 & 0 & 0 & -1 & 0 & 0\\
2 & 2 & 3 & -2 & 0 & 0 & 0 & 0 & 4 & 3 & -2 & 0 & 0 & 0 & 1\\
-2 & 1 & 1 & -1 & 0 & 0 & 0 & 0 & 3 & 3 & -1 & 0 & -1 & 0 & 0\\
-2 & -3 & -2 & 3 & -1 & -2 & 0 & 0 & 3 & 4 & 0 & -1 & -2 & 0 & 0\\
-1 & -3 & -2 & 0 & 1 & 2 & 0 & 0 & -4 & -2 & 0 & 0 & 0 & 0 & 1\\
2 & 0 & 0 & -1 & 0 & 1 & 0 & 0 & 1 & 2 & -1 & 0 & 0 & 0 & 1\\
1 & 1 & 0 & -1 & 1 & 1 & 0 & 1 & 1 & 1 & -1 & 0 & 2 & 0 & 0\\
-1 & -2 & -2 & 0 & 0 & 2 & 0 & 1 & -1 & 0 & 0 & 1 & 2 & 0 & 0\\
-1 & -3 & -2 & 0 & 0 & 2 & 0 & 1 & -3 & -1 & 0 & 0 & 1 & 0 & 0\\
-2 & 3 & 4 & 0 & 1 & -2 & 0 & 0 & -1 & 1 & 2 & 0 & -2 & 0 & 0\\
1 & 0 & 1 & 1 & -1 & -1 & 0 & 0 & 1 & 2 & 0 & -1 & -1 & 0 & 0\\
-3 & 2 & 2 & -2 & 1 & 1 & 0 & 0 & 3 & 2 & -2 & 0 & 1 & 0 & 1\\
2 & -2 & -2 & 1 & -2 & -2 & 0 & 0 & -1 & -3 & 0 & -2 & 0 & 0 & 0\\
-2 & -3 & -3 & 0 & 0 & 2 & 0 & 0 & -2 & 0 & 0 & 0 & 1 & 0 & 1\\
-1 & -1 & 1 & 0 & -2 & 0 & 0 & 0 & -2 & -3 & 0 & -2 & 1 & 0 & 1\\
1 & 1 & 2 & -1 & 0 & 2 & 0 & 0 & 0 & -1 & -1 & 0 & 2 & 0 & 1\\
-1 & 1 & 0 & 0 & 0 & 2 & 0 & 0 & 2 & 0 & 0 & 0 & 1 & 0 & 0\\
1 & 0 & 1 & 0 & -1 & 0 & 0 & 0 & 1 & 1 & 0 & -1 & -1 & 0 & 1\\
\bottomrule
\end{tabular}
\end{center}
\begin{proof}
The identity $1+a^5=(1-a)(1+a)^3$ follows from $a^3=2-2a$. The unsigned terms from $[-a^5]$ cancel the two others in $\Xi_C$, and multiplication by two kills all sign terms. The signed boundary vanishes already over $C$.

For $X_6$ use the same test with the following short encoding. The rows give $(e,f)$ for $P(r)$ and then $P(-r)$ in the order of the five coefficients, omitting the always zero exponent of $r$.
\begin{center}\small
\begin{tabular}{@{}r@{\qquad}rrrrrr@{\qquad}rrrrrr@{}}\toprule
$c$&\multicolumn{6}{c}{$e$}&\multicolumn{6}{c}{$f$}\\\midrule
6 & 0 & 0 & 0 & -1 & 0 & 0 & 0 & -1 & 1 & -1 & -1 & 0\\
-2 & 4 & 3 & -3 & 0 & 1 & 1 & 4 & 6 & -3 & 0 & 1 & 0\\
-9 & -1 & 0 & 0 & -1 & 0 & 1 & -3 & -2 & 2 & -1 & 0 & 0\\
6 & -2 & 0 & 0 & 0 & 0 & 0 & -4 & -3 & 2 & 0 & 0 & 1\\
3 & 3 & 2 & -2 & -1 & 0 & 1 & 3 & 4 & -2 & -1 & 2 & 0\\
-6 & 0 & 0 & 0 & -1 & 0 & 1 & -2 & -1 & 1 & -1 & -1 & 0\\
2 & 4 & 5 & -3 & 0 & 1 & 0 & 4 & 2 & -3 & 0 & 1 & 0\\
9 & 1 & 0 & 0 & -1 & 0 & 1 & -3 & -4 & 2 & -1 & 0 & 0\\
-6 & 2 & 0 & 0 & 0 & 0 & 0 & -2 & -3 & 2 & 0 & 0 & 0\\
-3 & 3 & 4 & -2 & -1 & 0 & 1 & 1 & 0 & -2 & -1 & 2 & 0\\
\bottomrule
\end{tabular}
\end{center}
For both arrays multiply in $\Q[a,r]$ by reducing $a^3$ to $2-2a$ and $r^2$ to five. For negative exponents use the inverse multiplication matrices in the basis $a^i r^j$ for $0\le i<3$, $0\le j<2$. This gives $V^e+V^f=1$ row by row and identifies the ten short arguments. Adding the matrices gives the stated zero skew differences and zero residues modulo two. The six conjugates of each generator in $V$ have monic product polynomial in $\Z[X]$ with constant term of absolute value in $\{1,4,5,125\}$. This proves the support assertion. The checks use only rational arithmetic and are reproduced by \texttt{joint.py} and \texttt{field.py}.
\end{proof}
Put $Y^{(m)}=(1+\epsilon_m\sigma)Y$. Its weight is at most $56$. We reserve $Y_m$ for the translated lift in \eqref{eq:geoY}.

\section{Specializations at two, three and five}\label{sec:finite}
For $q=359,15551$ write $q=A^2+35B^2$ with $(A,B)=(18,1),(54,19)$ respectively.
The generator $A+B\rho$ is 1 modulo 2 and is a sign separately modulo $(\tau)$ and $(\bt)$ because $A\pm B\equiv\pm1\pmod9$ with independent signs. The same holds for the conjugate, so both primes split in $M$. The indicated simple roots define places of $N$. Any prolongation works because only complete kernel sets occur.
\subsection{Validity of the local tests}
For $q=359$ and, separately, $15551$, use a table $f:\mathbb F_q\to\Z/n$ extended by $f(\infty)=0$. The verifier checks $f(0)=f(1)=0$, $f(x)=-f(1-x)=-f(1/x)$ off $0,1$ and
\[
 f(x)-f(y)+f(u)-f(uv)+f(v)=0,\quad
 u=y/x,\quad v=(1-x)/(1-y)
\]
for all $(q-2)(q-3)$ ordered pairs with distinct entries outside $0,1$. The same signs define our five-term relation. Each place $(a,r,t)$ below lifts by simple roots. Composing reduction with $f$ defines a homomorphism on the integral pre-Bloch group, including at the bad arguments, as we now explain.

\hd{Degenerate reductions}
The function on four distinct points given by $f$ of the cross-ratio is alternating by the two symmetries. Its five-point boundary is the five-term relation. Normalize the first three points to $\infty,0,1$ over the original field. There are at least three residue classes. With all five distinct after reduction the table applies. With one pair, quadruples containing that pair give zero and the remaining two cancel. With two pairs every term vanishes. Indeed a quadruple with exactly one coincident pair, or two pairs, reduces to a cross-ratio of $0,1,\infty$ by the determinant formula in primitive coordinates.

With a triple and two singletons only the quadruples containing the triple can contribute. Place the singletons last. Move the triple into the maximal ideal by a good change of coordinates. Varying the last entry between the two singletons multiplies the cross-ratio by a unit congruent to 1, by the formula for a ratio of two differences. Indeed, write the triple as $a,b,c\in\mathfrak m$ and use the cross-ratio
\[
 \frac{a-c}{b-c}\,\frac{b-s}{a-s}.
\]
For a finite singleton $s$ one has $v(s)\le0$, so the second factor
is $(1-b/s)/(1-a/s)\in1+\mathfrak m$. At infinity it is one.
Thus even when the first factor reduces to zero or infinity, both
singletons give the same reduction. The opposite boundary signs
give cancellation.

Write $f$ for the composition with reduction. The local scripts enumerate all finite poles of the two degree-nine maps. They require four distinct finite poles for each and 35 distinct coordinates after translations and the three markings. They evaluate the expression for $Z_i$ before multiplication by 16, including the two exact halves. Replacing $r,t$ by their negatives gives $sZ$.
\subsection{The torsion issue}
Use the tables of moduli $2592=32\cdot81$ at $15551$ and $60$ at $359$ in \texttt{tables.json}. For fixed $q,r,t$ denote the homomorphism by $f_a$. At $15551$ take $(r,t)=(5716,3135)$ and at $359$ take $(r,t)=(148,102)$.

\begin{lemma}\label{lem:tors}
The three tests below factor through $\Lambda_M$. Moreover the images of integral cycles in the first row are even.
\[
\begin{array}{rcl}
 f_{7443}-f_{14682}&\pmod {32}& (15551),\\
 f_{7443}&\pmod {9}& (15551),\\
 f_{60}-f_{306}&\pmod {5}& (359).
\end{array}
\]
\end{lemma}
\begin{proof}
The places in each difference agree on $H$. Since $\Gal(M/H)$
is a three-group, they are related by an element of three-power order.
The residue fields are prime fields, so the resulting identification
of the residue fields is unique and the same table applies to both.
For torsion we use Suslin's sequence \cite{Su}, or equivalently the
column for Suslin's Bloch group in \cite[Prop.~3.27]{D}, before taking
the further quotient by the constant class.
In particular, the finite kernel in Suslin's sequence ensures
surjectivity on torsion: a lift of a class killed by $n$ has its
$n$-fold multiple in that finite kernel.
The $2$- and $5$-primary parts are cyclic. Their automorphism groups
have order prime to three, so the difference kills this torsion.
Since $\mu(M)=\{\pm1\}$ and $\Q(\zeta_{27})^+\not\subseteq M$
by Section~\ref{sec:geofield}, the same column bounds the exponent
at three by nine. The lift of $f_{7443}$ modulo $81$ sends this
torsion into $9\Z/81$, so reduction modulo nine kills it.
Using only the exponent bound, a lift modulo $27$ would force
divisibility by three alone. We do not need a sharper bound on
the image of torsion after quotienting by the constant class.
Torsion of order prime to the respective modulus always maps to zero.
Projecting by $1-s$ at three would lose the cubic information.

For parity fix a uniformizer at a chosen place above $15551$. Map $z\in M^\times$ to the nonsquare bit $b(z)$ of its leading unit. With the uniformizer fixed, taking the leading unit is multiplicative,
so $b$ is a homomorphism to the additive group of $\FF_2$.
Since $15551\equiv3\pmod4$, one has $b(-1)=1$.
The table satisfies $f([z])\equiv b(z)b(1-z)\pmod2$ by exhaustive verification on regular residues. If either argument has positive valuation the other reduces to one. At a pole the two leading residues differ by the nonsquare $-1$, and their bits are opposite. This proves the formula everywhere. The right side factors through the signed tensor boundary by $b\otimes b$ over $\FF_2$. Hence each evaluation is even on integral cycles.
\end{proof}

\begin{proposition}\label{prop:small}
The coordinate $n_m$ takes values in $\Z_{(2)}\cap\Z_{(3)}\cap\Z_{(5)}$ on $\Lambda_E^{\epsilon_m}$. With congruences interpreted in the respective local rings,
\[
 \big(n_3(X_3), n_6(X_6), n_3(Y^{(3)}), n_6(Y^{(6)})\big)
 \equiv(1,1,1,-1)\pmod{180}.
\]
\end{proposition}
\begin{proof}
Here are the three evaluations in the order just proved.
\begin{center}
\begin{tabular}{@{}rrrrrrr@{}}\toprule
modulus & $Y_3$ & $X_3$ & $Y^{(3)}$ & $Y_6$ & $X_6$ & $Y^{(6)}$\\\midrule
32&24&2&2&24&18&14\\
9&8&7&7&5&1&8\\
5&2&2&2&4&4&1\\\bottomrule
\end{tabular}
\end{center}
For example, the first place at $15551$ gives $(296,1222,1222,1256,334,2258)$ modulo $2592$. For the second evaluation one obtains $(1904,2116,2116,2384,700,1892)$. The script computes the two halves of the divisor lists over the integers. A second method enumerates every point above each of the four branch values, with multiplicity one on the marks and two off them. The raw numerator equals $16Z$ in these tests. Dividing a residue by $16$ would lose the very information needed at two. The values of $Y^{(m)}$ come from evaluating the eighteen rows separately at $r$ and $-r$.

Write $n_m(B_0)=b/d$ in lowest terms. In $\Lambda_M$ one has
\[
 4d\res B_0=-bY_m
\]
by rational equality followed by removal of torsion. If $3$ or $5$
divides $d$, reduction at that prime contradicts the unit image of
$Y_m$ and coprimality. For the first row put $x=f(\res B_0)$,
where $f$ denotes the difference of the two evaluations.
By Lemma~\ref{lem:tors}, $x$ is even. If $2\mid d$, then
$4dx\equiv0\pmod{16}$ but $-24b\equiv8\pmod{16}$ since $b$ is odd.
This excludes the last possible small prime in the denominator.

We can now invert $d$ in each row. For $X_3,X_6,Y^{(3)}$ the first
row gives $8\equiv-24n\pmod{32}$, where $n$ denotes the corresponding
coordinate. Cancelling $8$ gives $1\equiv-3n\pmod4$, hence
$n\equiv1\pmod4$. For $Y^{(6)}$ the left side before cancellation
is $4\cdot14\equiv-8\pmod{32}$, giving $n\equiv-1\pmod4$.
In the last two rows $f(Y_m)$ is a unit, so
$n\equiv-4f(\res B_0)/f(Y_m)$ gives the same respective signs
modulo nine and five. The Chinese remainder theorem proves the assertion.
\end{proof}

\subsection{What remains before dividing out torsion}

\begin{proposition}[The integral correction]\label{prop:torsionfive}
The difference $X_6-T_v$ has order exactly five in $B(E)$.
More precisely, $X_6-T_v=-3[-u]$ in this group.
\end{proposition}
\begin{proof}
The upper bound follows from \eqref{eq:1158}. The shorter file
\texttt{X6\_four.json} gives the stated expression using 1,126
rows of the same unsymmetrized relation. Indeed $1+u=(-u)^2$,
so $[-u]$ is a cycle. The remaining 32 rows in \texttt{G15.json}
verify $15[-u]=0$. These computations use the six coordinates
and the coefficient test of Lemma~\ref{lem:smallcycle}.

There is also a short check of the last relation. Write $z=-u$,
so $1-z=z^2$. Substituting $(z,z^2)$ into the five-term relation
gives $3[z]-2[z^2]=0$. Hence $5[z]=2c_E$ with
$c_E=[z]+[1-z]$. The constant-class relation $6c_E=0$
in the integral group \cite[\S3.3.4, following (3.22)]{D}
now gives $15[z]=0$.

For the lower bound take the place given by $a=60$, $r=148$
modulo $359$. The two roots are simple. Use the table of modulus
$60$ from \texttt{section13/data/tables.json}. The program
\texttt{section13/src/verify\_E.py} checks both symmetries and all
$357\cdot356=127092$ ordinary ordered pairs. By the degenerate
reduction argument of this section, the table gives a homomorphism on the
integral pre-Bloch group. Its values on $X_6,T_v,[-u]$ are
$4,28,48$ modulo $60$, respectively. Thus the difference maps
to $36$, of order five. This proves the lower bound even before
restriction to the Bloch group.
\end{proof}
The individual specialization detects torsion here. In the tests
for a free lattice coordinate we instead arrange for torsion
to disappear.

\section{The determinant for characters of conductor two}\label{sec:character}\label{sec:char}

Fix $p\ge7$ and a character $\chi$ of $G=\Gal(N/k)$ with
$\chi(U)\ne1$, where $U=g^2$ generates inertia at two. The two
possible orders of $\chi$ are three and six. In both cases
$\chi\ne\chi^{-1}$. Let $O$ be the ring of integers of a finite
unramified extension of $\Q_p$ containing the character values, and put
$F=O/pO$. Use $\epsilon$ for the cyclotomic character and $\omega$ for
the Teichm\"uller lift of its reduction. Write $S$ locally for the places
over $2,p,\infty$ and $\mathcal A=\OO_k$, $\alpha=\sqrt{-35}$,
$w=(1+\alpha)/2$. Set
\[
 D_\chi=O(\chi^{-1})(2),\qquad
 V_\chi=e_\chi H^1(\OO_{N,S},O(2)).
\]
Here the actual action on $D_\chi$ is $\chi^{-1}\epsilon^2$.
We first identify the integral target. For every $p\ge7$ we then
prove that the Kummer class of a specified system of elliptic units
survives reduction on this line.
For generation in Section~\ref{sec:seven} we only use the finite
calculation through Section~\ref{sec:finite-gras}.
Appendix~\ref{sec:transfer} gives another account of the transfer.
The subsequent tower arguments give additional comparisons.

\subsection{The integral target}

Since $6$ is a unit and $N/k$ is unramified outside $S$, restriction
and averaging give
\[
 H^i(\OO_{k,S},D_\chi)
   \simeq e_\chi H^i(\OO_{N,S},O(2)).
\]
The same assertion holds modulo $p$ and restriction commutes with
reduction. Indeed, invariance after twisting by $\chi^{-1}$ selects
the $\chi$-space for the original action. Inertia at two kills
$H^0$ for both coefficient modules over $k$, since $\epsilon$ is
unramified there and the nontrivial cube roots stay nontrivial
in $F$. The long exact sequence for multiplication by $p$ gives
torsion-freeness of $V_\chi$.

The odd-primary Quillen--Lichtenbaum theorem in weight two
\cite[Thm.~3.2]{Ni} identifies the groups on the right for $i=1,2$ with
the projections of $K_{4-i}(\OO_{N,S})\otimes O$. By
\cite[(3.1)]{Ni}, the group in degree one uses $K_3(N)$.
The six embeddings over a fixed complex embedding of $k$
index the complex places of $N$ and form a regular $G$-set.
Borel's equivariant real regulator thus gives the regular
character on $K_3(N)\otimes\Q$, which determines the multiplicities
also after extension to $\operatorname{Frac}(O)$. In particular
$V_\chi$ is a free $O$-module of rank one.

We record separately the vanishing in degree two. The quotient
of $K_2(\OO_{N,S})$ by $K_2(\OO_N)$ injects into the sum of the
multiplicative groups of the newly inverted residue fields by
localization \cite[following (3.2)]{Ni}. Above $p$ their orders are
prime to $p$. Above two, the common inertia group acts trivially
on the whole sum since $G$ is abelian. Its $\chi$-projection vanishes.

For $y\in e_\chi(K_2(\OO_N)\otimes O)$, integral transfer to $E$
is zero by Appendix~\ref{sec:tame}, since $\#K_2(\OO_E)=4$.
This transfer commutes with passage to the fraction fields by
finite projectivity. The maps on integral $K_2$ into the field
groups are injective by localization and the vanishing of $K_2$
of finite fields, and $O$ is flat over $\Z$. The field transfer
formula therefore gives $(1+\kappa)y=0$. The relation
$\kappa g\kappa=g^{-1}$ implies
$e_\chi\kappa e_\chi=\kappa e_{\chi^{-1}}e_\chi=0$.
Projecting the last transfer identity gives $y=0$. This argument
works without $\kappa$ preserving the $\chi$-line.
In fact only the vanishing of the $p$-primary subgroup over
$E$ is used. In the proof restricted to $p\ge1009$ it would suffice
to bound the prime divisors of the tame kernel by $997$.

The odd-primary cohomological dimension bound applies to each
finite coefficient quotient. Its cohomology is finite, so the
inverse systems satisfy the Mittag--Leffler condition. The derived
inverse limit contributes no extra degree in continuous cohomology.
The coefficient sequence therefore gives
\[
 H^i(\OO_{k,S},\overline D_\chi)=
 \begin{cases}
 V_\chi/pV_\chi & i=1,\\
 0 & i\ne1,
 \end{cases}
 \qquad \overline D_\chi=D_\chi/pD_\chi .
\]
The degree-one identification uses surjectivity of reduction
from vanishing in degree two. At seven the direct test of
Section~\ref{sec:seven} uses the free rank-one statement and a
nonzero image in field cohomology modulo seven. It is independent
of both the degree-two vanishing and the resulting surjectivity.

\subsection{A finite elliptic-unit calculation}\label{sec:finite-gras}

Put $\mathfrak d=(2)\prod_{\mathfrak p\mid p}\mathfrak p$,
$L_*=k_{\mathfrak d}$, $\Delta=\Gal(L_*/k)$,
$L_n=k_{(2p^n)}$, and $L=L_1$. Use $c=5$ for $p=7$ and $c=7$ otherwise.
By the ray sequence
\[
 \Gal(L_n/N)\simeq(\mathcal A/p^n\mathcal A)^\times/\{\pm1\},
 \qquad
 |\Delta|=3\prod_{\mathfrak p\mid p}(\Nm\mathfrak p-1).
\]
Both global units are one modulo two. In particular $p\nmid |\Delta|$.
For $p\ge11$ we have $L=L_*$. At seven, $(7)=\mathfrak p^2$,
$[L:k]=126$ and $[L_*:k]=18$. We retain the norm from $L$ to $L_*$
at this prime.

The action on $\mu_p$ factors through $\Delta$ by reciprocity.
Indeed the norm of a principal ray generator modulo $\mathfrak d$
is one modulo $p$, also at seven where the residue norm of a local
unit is the square of its residue. Put $\theta=\chi\omega^{-1}$.
This character has conductor exactly $\mathfrak d$. On inertia at two
it equals $\chi$. At each prime over $p$ the cyclotomic character
modulo $p$ on inertia has image of order $p-1$ in the unramified
case and $3$ in the ramified case, by the local norm description.
Thus $\theta$ is nontrivial at each of these inertia groups, also
after reduction. This applies separately to all four choices of
$\chi$, even though $\chi^3=\omega^3$ at seven for the two characters
of order six.

\begin{proposition}\label{prop:finite-gras}
On the principal CM lattice let
$z_n={}_c\vartheta(1/(2p^n))$ and $z_*=\Nm_{L/L_*}z_1$.
For every $p\ge7$ one has
\[
 e_\theta(\operatorname{Cl}(L_*)\otimes O)=0,\qquad
 e_\theta(\OO_{L_*}^\times\otimes O)=O e_\theta z_*
    \simeq O.
\]
We write units additively after tensoring.
\end{proposition}
\begin{proof}
Since $\overline D_\chi$ has action
$\bar\theta^{-1}\bar\epsilon$, restriction and averaging give
\[
 e_{\bar\theta}H^2(\OO_{L_*,S},F(1))
      \simeq H^2(\OO_{k,S},\overline D_\chi)=0.
\]
Kummer gives an injection of the projected $S$-class group modulo
$p$ into this group after extending scalars to $F$. The kernel of
the map from ordinary to $S$-classes is generated by primes over
$2p$. Each prime is fixed by its inertia group, so every such
generator has zero projection. Nakayama gives the first assertion.
Indeed for each such inertia subgroup $I$, the idempotent for
$I$-invariants fixes the corresponding prime, and its product with
$e_\theta$ is zero. This applies also to the kernel before
reduction, since $|I|$ is prime to $p$.
Likewise the projection of the roots of unity is zero, since their
$p$-part is unramified at two. Dirichlet's theorem gives rank one
on the nontrivial $\theta$-component, as the complex places form
a regular $\Delta$-set. The projected unit module is therefore free
of rank one.

Apply Rubin's finite Gras theorem \cite[Thm.~3.3]{RubGras}, in the
form recalled in \cite[Introduction and Rem.~4.3]{OVGras}.
Here $L_*$ contains the Hilbert class field $H$, and
$p\nmid |\mu(H)|[L_*:k]$ since $[H:\Q]=4$ and $p\ge7$.
The theorem equates the orders of the projected quotient of
units by elliptic units and the projected class group for each
nontrivial irreducible $\Z_p$-character. To apply it, take the orbit
of $\theta$ over $\Q_p$. Its idempotent gives a finite unramified
coefficient ring, and projection onto $\theta$ over $O$ is faithfully
flat scalar extension along the corresponding embedding of this ring.
Thus vanishing of our class component implies vanishing for this
orbit, and hence the elliptic units span our whole unit line.
The roots of unity excluded by Rubin's standing hypothesis
are those of $H$, not those of $L_*$. In fact $\mu(H)=\{\pm1\}$,
as is seen from the three quadratic subfields and the fact that
$H/\Q$ is biquadratic. The $p$-power roots in $L_*$ are removed
by projection since inertia at two acts trivially on them
but nontrivially through $\theta$. A twelfth-root ambiguity
is separately harmless since $12\in O^\times$.
We use the description of Rubin's group in \cite[Rem.~4.3]{OVGras}.
Only an inclusion of its generators in the module considered below
is required. In particular we will use CM pairs in the sense of
\cite[\S15.3]{Ka} only at moduli divisible by $\mathfrak d$.
This qualification matters since $-1$ and $1$ agree modulo $(2)$.
For a ray field $H_{\mathfrak m}$, restriction identifies
$\Gal(H_{\mathfrak m}L_*/L_*)$ with
$\Gal(H_{\mathfrak m}/(H_{\mathfrak m}\cap L_*))$, so the norm
from the compositum on an element of $H_{\mathfrak m}$ is precisely
the norm to the intersection.

We identify the particular generator, as an index for the full
elliptic-unit group alone would not suffice. Write
$H_{\mathfrak m}=k_{\mathfrak m}$ and
\[
 R_{\mathfrak m}(\mathfrak b)=
 \Psi(1;\mathfrak m,\mathfrak b^{-1}\mathfrak m)
 \quad ((\mathfrak b,6\mathfrak m)=1)
\]
for Robert's function at the marked point. By \cite[\S4, especially
Rem.~4.3]{OVGras} the generators, apart from roots of unity, are
the $(\sigma-1)$-multiples of the norms of $R_{\mathfrak m}(\mathfrak b)$
from $H_{\mathfrak m}$ to $H_{\mathfrak m}\cap L_*$, for proper nonzero
integral $\mathfrak m$ and $\sigma\in\Delta$. We work here in
$L_*^\times\otimes_{\Z}O$, so the projection of each norm is
defined even before establishing any unit assertion.
If $\mathfrak d\nmid\mathfrak m$, choose a prime of $\mathfrak d$
missing from $\mathfrak m$. Its inertia in $\Delta$ acts trivially
on $H_{\mathfrak m}\cap L_*$ and nontrivially under $\theta$.
This kills the projection, without using a CM pair at that modulus.
Otherwise $H_{\mathfrak m}\supseteq L_*$ and the distribution
formula of \cite[\S4, before Cor.~4.2]{OVGras} reduces its norm to
a group-ring multiple of $R_{\mathfrak d}(\mathfrak b)$. Indeed,
remove a prime $\mathfrak q$ at a time keeping the modulus divisible
by $\mathfrak d$. The factor is one if $\mathfrak q$ still divides the
smaller modulus and $1-\operatorname{Fr}_{\mathfrak q}^{-1}$
otherwise. The kernels on global units in that formula are trivial
at every step since $-1$ is distinguished from $1$ at any prime
above $p$. One can perform the reduction in $L_*^\times\otimes O$.
The unit group embeds there by flatness. For the moduli retained
in this reduction the values are units by the theta comparison below
and \cite[\S15.5]{Ka}, since two distinct prime ideals divide each modulus.

For precision on the normalization, Robert's function and the
direct ideal theta of Kato are twelfth roots of the same de Shalit
function on $\Cc/\mathfrak m$, by \cite[\S2.1]{BHRobert} and
\cite[proof of Prop.~3.3]{JLK}. Their quotient is a constant root
of unity of order dividing twelve. Both marked values are in
$H_{\mathfrak m}$ for the moduli retained here, so their ratio is
torsion in that field and vanishes on tensoring with $O$.
Using the inverse convention throughout changes both additive
sides by a sign. At $\mathfrak m=(2p)$ and
$\mathfrak b=(c)$ homothety identifies the direct value with $z_1$,
as detailed in Appendix~\ref{sec:transfer}. The distribution formula
just used gives $R_{\mathfrak d}((c))=z_*$ after tensoring. At seven
the step from $(2)\mathfrak p^2$ to $(2)\mathfrak p$ has factor one.

To make the ramified step explicit, apply \cite[(15.4.4)]{Ka}
first at modulus $(2p)$, with auxiliary ideals $(c)$ and
$\mathfrak b$. Both are prime to $6(2p)$ and the map on global
units modulo $(2p)$ is injective. For every such $\mathfrak b$
the norm of $R_{(2p)}(\mathfrak b)$ is
$R_{\mathfrak d}(\mathfrak b)$ by the same repeated-prime formula.
Apply the equivariant norm to the equality, with no division by
$[L:L_*]$, and only then project in $O[\Delta]$. With arithmetic
Artin symbols this gives
\[
 (c^2-\theta(\sigma_{(c)}))e_\theta R_{\mathfrak d}(\mathfrak b)
    =(\Nm\mathfrak b-\theta(\sigma_{\mathfrak b})) e_\theta z_*.
\]
One can also apply the same identity directly at $\mathfrak d$.
It separates the global units at a prime above $p$, has the same
prime divisors as $(2p)$, and the preceding norm comparison
identifies the direct value there for $(c)$ with $z_*$ in the
tensor product. This checks the same formula at the tame level.
The ideal $(c)$ acts trivially on $N$ and by $c^2$ on $\mu_p$.
The left multiplier reduces to $c^2-c^{-2}$, a unit since
$5^4-1=624$ is prime to seven and $7^4-1=2400$ has no prime
factor above five. Every projected generator is therefore an
$O$-multiple of $e_\theta z_*$, proving the assertion.
Conversely $z_*$ is a unit by \cite[\S15.5]{Ka} and the norm.
Thus the two inclusions prove equality inside the free unit line.
Only $\Delta$ has been averaged. The argument does not require an
integral idempotent on the wild first layer.
There is a useful safeguard in an alternative derivation of the
auxiliary-ideal identity from Robert's Stark-unit relation in
\cite[\S4]{OVGras}. Cross-multiply the identities for $(c)$ and
$\mathfrak b$ and cancel the common number of roots of unity in
the torsion-free projected unit module \emph{before} reduction.
This integer is divisible by $p$ since $\mu_p\subset L_*$.
Cancellation in the residual module would be invalid.
In the restricted proof one always has $L=L_*$. The only
application of the elliptic-unit index theorem is to the
nontrivial $\Q_p$-orbit of $\theta$ in this finite extension.
In particular, no specialization of a characteristic ideal at
a point of codimension greater than one is being made.
\end{proof}

Fix $\zeta=e_p(1/p,w/p)$ and let $e_-$ be a basis vector of
the line of character $\bar\chi^{-1}$. Define
\[
 \bar x=\cor_{L/k}
     \big((\partial_p z_1\cup\zeta)\otimes e_-\big)
     \in H^1(\OO_{k,S},\overline D_\chi).
\]
The section $\zeta\otimes e_-$ is already defined over $L_*$.
By the projection formula the inner corestriction down to $L_*$
replaces $z_1$ by $z_*$. Hence
\[
 \res_{L_*/k}\bar x=|\Delta|\,
       (e_{\bar\theta}\partial_p z_*\cup\zeta)\otimes e_-\ne0.
\]
Indeed the extra factor transforms by $\bar\theta^{-1}$, and
$e_{\bar\theta}\partial_p z_*$ is nonzero by the proposition
and Kummer injectivity on units modulo $p$. Ordinary units inject
modulo $p$ into field units, by valuations. This also proves
nonvanishing in field cohomology. Restriction to $N$ is injective
by degree six. This finite calculation is sufficient for
Appendix~\ref{sec:transfer}.

\subsection{The two-variable branch at its closed point}

We also record the integral consequence in the full tower.
Let $\mathcal G=\Gal(\bigcup_n L_n/k)$. The kernel over $L_*$
is the product of the principal local unit groups at $p$, by the ray
sequence. The logarithm and exponential identify each of these
groups with its maximal ideal, since its ramification index is at most
two and $2<p-1$. Since $|\Delta|$ is prime to $p$, primary
decomposition identifies
\[
 \mathcal G=\Delta\times\Gamma_p,\qquad \Gamma_p\simeq\Z_p^2.
\]
At seven it is $\Gal(L_*/k)$ that identifies with the torsion
subgroup, while $\Gal(L/k)$ has a quotient of order seven.
Let $\Lambda=O[[\Gamma_p]]$ and choose generators $\gamma_1,\gamma_2$
giving variables $T_i=[\gamma_i]-1$. Write
$\mathfrak m=(p,T_1,T_2)$. With arithmetic Artin operators on units,
the branch map and the action on the coefficient module are
\[
 q_\theta([\delta\gamma])=\theta(\delta)[\gamma],\qquad
 h\cdot 1=\epsilon(h)q_\theta([h])^{-1},
 \quad \delta\in\Delta,\ \gamma\in\Gamma_p,\ h\in G_k.
\]
We use the image of $h$ in $\mathcal G$ in the second formula.
Indeed in the regular basis indexed inversely to the Galois cosets,
$h$ translates the label by $h^{-1}$ before the Tate twist. Ordinary
left multiplication of the group ring then acts on Kummer classes
by the original Artin operator, as checked in Appendix~\ref{sec:transfer}.
This is the relabelling of \cite[\S4.2, following (14)]{JLK} and
\cite[(36)--(37)]{BF}. In particular the finite coefficient in the
notation $\Lambda(\theta)$ of \cite{BF} has actual action $\theta^{-1}$.

Consider the complex
\[
 \mathcal C_\theta=R\Gamma(\OO_{k,S},\Lambda(\theta)(1)).
\]
It is perfect by \cite[Lemma~4.3]{JLK} for the full ray complex,
extension of scalars to $O$, and the direct summand cut out by
$|\Delta|^{-1}\sum_{\delta\in\Delta}\theta(\delta)^{-1}[\delta]$.
The augmentation of the two variables, followed by reduction
modulo $p$, gives the derived coefficient comparison
\[
 \mathcal C_\theta\otimes^{\mathbf L}_\Lambda F
   \simeq R\Gamma(\OO_{k,S},\overline D_\chi),
 \qquad
 \bar\theta^{-1}\bar\epsilon=\bar\chi^{-1}\bar\epsilon^2 .
\]
Here is the base change argument for our full set $S$, following
the proof of \cite[Lemma~4.4]{JLK}. On continuous Galois cochains
successively quotient the coefficient module by $T_1,T_2,p$.
At each stage multiplication is injective and the quotient admits
a continuous set section by constant power series or finite residue
representatives. Hence the short exact sequences stay exact on
cochains and their cones give the Koszul reduction. Only the
residual actions are identified in this comparison.

A bounded finite free model over the local ring $\Lambda$ can be
made minimal. Whenever a differential contains a unit, row and
column operations split off a contractible pair, and the process
terminates. The residual differentials then vanish. By the
dimensions just computed, the remaining model has exactly one free
term of rank one in degree one. It follows that
\[
 \det\nolimits^{-1}_\Lambda\mathcal C_\theta=H^1(\mathcal C_\theta),
 \qquad
 H^1(\mathcal C_\theta)/\mathfrak m
      \xrightarrow{\ \sim\ } H^1(\OO_{k,S},\overline D_\chi).
\]
The first equality is the canonical identification in the generic
degree-one line. The second arrow is induced by the coefficient
map, since derived base change has only one free cohomology group.
Generic rank alone would be insufficient, as the differential
$(0,T):O[[T]]^2\to O[[T]]$ in degrees one and two shows.

\subsection{Tracking the integral generator}

Appendix~\ref{sec:transfer} checks norm compatibility of the direct
theta values $z_n$. Write $x_\theta\in H^1(\mathcal C_\theta)$ for
their Kummer image under the branch map. As checked there by
Shapiro and the trace, its residual image is exactly $\bar x$.
At every finite number-field level the invariants with coefficients
$\Z_p(1)$ vanish, since a number field contains only finitely many
roots of unity. Thus no $\varprojlim{}^1 H^0$ term affects degree one.
By Proposition~\ref{prop:finite-gras} and the residual comparison
just proved, Nakayama gives
\[
 \Lambda x_\theta
   =\det\nolimits^{-1}_\Lambda\mathcal C_\theta=H^1(\mathcal C_\theta).
\]
This argument proves generation in the two-variable tower from a
calculation in the tame ray field.

For comparison, when $p\ge11$ we give a second proof using the finite-character
theorem of Burungale and Flach. Put $\mathfrak a=(c)$ and
$a_c=c^2-q_\theta([\sigma_{\mathfrak a}])$. This is a unit of
$\Lambda$, since its reduction is $c^2-c^{-2}$ as computed above.
Inverting only the Artin operator would give zero at the closed point.
To identify the map in \cite[(36)--(37)]{BF}, use inverse coset
labels on the source and on the free part of the target. Before
the common Tate twist take the equivariant projection $P$ with
$P([1])=1$ in the chosen bases. For $h=\delta\gamma$, equivariance
gives
\[
 P([h^{-1}])=\theta(\delta)^{-1}[\gamma^{-1}],\qquad
 P([h])=\theta(\delta)[\gamma].
\]
The second formula is the branch map on the group ring. This
distinguishes scalar multiplication on classes from the Galois
action on the coefficient module.
The standard units in \cite[\S3.2]{BF} are the inverses of the
direct theta values. This changes the generator by a global sign.
We use 
\cite[\S3.2, Lemma~6 and Thm.~4.1]{BF}, based on \cite[Thm.~5.2 and Cor.~5.3]{JLK}, with numbering in the cited preprints.
The modulus $\mathfrak f=(2p)$ separates the two global units,
$\mathfrak f_\theta\mid\mathfrak f$ and $(\mathfrak a,6\mathfrak f)=1$.
The only prime in $\mathfrak f$ away from $p$ is already in
$\mathfrak f_\theta$, so the imprimitive Euler multiplier equals one.
We only need this second verification for $p\ge11$, which covers the split and inert cases. At seven we have already proved the tower assertion by the finite argument. The separate
equivariant theorem \cite[Thm.~5.7]{JLK} assumes their Conjecture~5.5,
verified for split primes prime to six in their Theorem~5.6.
We use only the finite-character equality of embedded lines
\[
 \Lambda a_c^{-1} x_\theta
    =\det\nolimits_\Lambda^{-1}\mathcal C_\theta
    = H^1(\mathcal C_\theta).
\]
Since $a_c$ is a unit, this gives the same generator and its
nonzero reduction without using the finite Gras calculation.

\subsection{A further verification at split primes}

At split primes one can avoid the finite-character determinant
theorem in the preceding paragraph. We include this argument
because high levels in a two-variable tower need not force every
new character to ramify at both primes above $p$.

Use Rubin's equality in \cite[Thm.~15.2(2)]{Ka} with $\mathfrak f=(2p)$.
The Hilbert class field $H=\Q(\sqrt5,\sqrt{-7})$ has degree four,
so contains no primitive $p$-th root for $p\ge11$. Also
$p\nmid|\Delta|$ and $p$ splits by assumption. Thus, at every
height-one prime, the length of the quotient of the inverse limit
of $p$-units by the elliptic-unit submodule of \cite[\S15.5]{Ka}
equals the length of the class module. By \cite[(15.6.1)--(15.6.2)]{Ka}
one can use Iwasawa cohomology in degrees one and two after
localization at height one. Under a finite unramified scalar
extension, localization at a prime above the given prime preserves
length, since each residue field factor in a composition series
becomes the residue field at the chosen prime. Projection selects
a direct factor.

Inverting two gives the same projected cohomology. Indeed, at
each finite ray level the localization terms are residue-field
cohomology with twist zero by purity. Inertia at two acts trivially
there, whereas $\theta$ is nontrivial on this inertia. Its order is
three, by the ray sequence with the other modulus $p^n$ fixed,
and it lies in $\Delta$. Thus the localization terms disappear
after projection, also in the limit. Via Shapiro \cite[(13)]{JLK} the
degree-two term is therefore zero by the free model above.
The projected elliptic-unit submodule is generated by $x_\theta$,
since for every allowed auxiliary ideal $\mathfrak b$ the relation
\cite[(15.4.4)]{Ka} expresses $a_c$ times its projected class as
$(\Nm\mathfrak b-q_\theta([\sigma_{\mathfrak b}]))x_\theta$
with consistent signs. The quotient of the free degree-one line by
$\Lambda x_\theta$ thus vanishes at every height-one prime. In a
noetherian local domain a nonzero nonunit lies in a height-one prime
by the principal ideal theorem. A zero generator would likewise
leave a nonzero localized quotient. Hence $x_\theta$ generates the
line also by this argument.

\section{An integral moment and its specialization at seven}\label{sec:seven}
First define the integral object independently of the rational Eisenstein class. Put $c=5$ for $p=7$ and $c=7$ for $p\ge11$. Let $t_0=D_0$, $t_2=Ut_0$ on the model of Section~\ref{sec:marked}. For $T=t_0,t_2$ let $\pi_a$ denote the finite \'etale scheme of solutions of $[p^a]Q=T$ over $N$, with tautological point $Q$. In additive notation for the Weil pairing take
\[
 J_{T,a}=\operatorname{Tr}_{\pi_a/N}
 \left(\partial_{p^a}({}_c\vartheta(Q))\cup
 \tfrac12 e_{p^a}([4]Q,\rho[4]Q)\right)
 \quad\in H^1(N,\Z/p^a(2)).
\]
Here \({}_c\vartheta\) is Kato's function in the direct divisor
convention of \cite[Thm.~3.3.1]{K}. Since $T$ has exact order two,
$Q$ has even order dividing $2p^a$. Thus $[4]Q$ is $p^a$-torsion
and $Q$ is neither zero nor in $\Ec[c]$, since $c$ is odd.
The Kummer map is denoted by $\partial_{p^a}$.
For $P,R$ of level $p^{a+1}$ we have, in multiplicative notation,
\[
 e_{p^{a+1}}(P,R)^p=e_{p^a}([p]P,[p]R).
\]
Thus the reduced weight is pulled back along $[p]$. The projection
formula, compatibility of Kummer with norm, and norm invariance
of the direct theta function for $p\nmid c$ give the transition
for $J_{T,a}$. The finite $H^0$ groups satisfy Mittag--Leffler,
so the classes define $J_T\in H^1(N,\Z_p(2))$.
Write $M_T=J_{T,1}$ and, after extending scalars to $O$, set
\[
 J^\circ=e_\chi(J_{t_0}-J_{t_2}).
\]
It lies in $V_\chi$. At a finite place away from $p$ inertia
acts trivially on $O(2)$. The restriction of an integral cocycle
factors through tame $\Z_p(1)$, since wild inertia and the other
tame factors have zero image. With residue size $q$, arithmetic
Frobenius equivariance gives $(q^2-q)f=0$ on this homomorphism
$f$. As $q^2-q\ne0$ and $O(2)$ is torsion-free, $f=0$ even when
$p\mid q-1$. The cocycle thus vanishes on the closed normal subgroup
generated by inertia outside $S$ and descends. This argument takes
place before reduction modulo $p$.

\begin{proposition}\label{prop:moment}
For either order $m$ and every $p\ge7$, the class $J^\circ$ generates $V_\chi$.
\end{proposition}
\begin{proof}
\hd{Restriction at the reduced conductor}
Use $L,L_*,\Delta,\theta,z_*$ of Section~\ref{sec:finite-gras}.
Write $h=[L_*:N]$ and $\zeta=e_p(1/p,w/p)$. In the split and
inert cases $2h$ equals $(p-1)^2$ and $p^2-1$, respectively.
At seven $h=3$, whereas $[L:N]=21$. In particular $6h$ is always
a unit. We prove in $H^1(L_*,F(2))$ that
\[
 \res_{L_*/N}\overline{J^\circ}
 =8h(1-\bar\chi(U))\,u,\qquad
 u=(e_{\bar\theta,\Delta}\partial_p z_*)\cup\zeta\ne0.
\]
By Proposition~\ref{prop:finite-gras}, the projected unit $e_\theta z_*$
generates a free line over $O$. A unit that is a $p$th power in
$L_*^\times$ has a unit root by valuations. Kummer therefore detects
the reduction of this generator. Cupping with $\zeta$ is an
isomorphism of coefficient lines over $L_*$, proving $u\ne0$.

The fibre above $t_0$ consists of $Q=v/(2p)$ with $v\equiv1\bmod2$,
indexed by $v=x+yw\bmod p$. In the basis $1,w$, multiplication
by $\alpha$ has columns $(-1,2)$ and $(-18,1)$. The coefficient is
\[
 \tfrac12\det(2v,2\alpha v)\zeta=4(x^2+xy+9y^2)\zeta.
\]
The norm kills precisely the nonunits, also in the nonreduced
algebra at seven. The unit parameters modulo sign give
$\operatorname{Spec} L$ over $N$. Indeed the Weber coordinate of
$1/(2p)$ generates the field of all such coordinates, using the
endomorphisms defined over $H$, hence the ray field by
\cite[Thm.~2.8]{BC}. The ray degree counts all primitive pairs.
Both factors in the integrand descend to this quotient. At $v=1$
the coefficient is $4\zeta$ and the sign cover has degree two. Thus
\[
 M_{t_0}=8\cor_{L/N}(\partial_p z_1\cup\zeta)
        =8\cor_{L_*/N}(\partial_p z_*\cup\zeta).
\]
Here $\mu_p\subset L_*$, so the second equality is the projection
formula. At seven this step uses the norm before any averaging,
including all $21$ primitive pairs.
In particular $[L:k]=126$, $[L_*:k]=18$ at seven.
The norm of the marked value is obtained by distribution, whereas
taking the norm of a value already restricted from $L_*$ would
give its seventh power. These operations must be distinguished. The repeated prime contributes
multiplier one in the distribution formula of
Section~\ref{sec:finite-gras}. There is no division by seven.

Set $y=(\partial_p z_*)\cup\zeta$. Write $D_*=\Gal(L_*/N)$
and choose any lifts $\widetilde g$ of $g\in G$ to $\Delta$. Then
\[
 \begin{aligned}
 \res_{L_*/N}e_{\bar\chi,G}\cor_{L_*/N}y
 &=\tfrac16\sum_{g\in G}\bar\chi(g)^{-1}\widetilde g
                    \sum_{v\in D_*}v y\\
 &=h e_{\bar\chi,\Delta}y=h u .
 \end{aligned}
\]
The inner sum is invariant under $D_*$. The last identity uses
the cyclotomic action on $\zeta$, hence the inverse twist in
$\bar\theta=\bar\chi\bar\epsilon^{-1}$. Equivariance for
$t_2=Ut_0$ supplies the difference factor $1-\bar\chi(U)$.
Its reduction is nonzero since $\bar\chi(U)$ has order three.
Consequently $J^\circ$ cannot lie in $pV_\chi$. Rank one and
Nakayama give the generator assertion. We needed only the image
under reduction and restriction, without any surjectivity assertion
for that composite.

We give an independent proof at seven over a residue field.
This also checks the orientation of the local moments.
It suffices to detect its projected difference
at one place. Take $q=4019$, a prime congruent to $1$ modulo $7$.
Use $c=5$. Fix the place of $N$ given by
\[
 (r,t,a)=(1833,1620,20)\pmod q,\qquad a'=1016,\quad a_0=2983.
\]
These are simple roots in the model of Section~\ref{sec:marked}, hence
$N_\lambda=\Q_q$. Fix $z=273$ of order seven in $\FF_q^\times$,
and use its lift as generator for each Tate factor.
Both short models of Section~\ref{sec:marked}, for the two signs of $r$, have
good reduction here and all 49 points of $\Ec[7]$ rational on
the reduction. The certificate checks this by finding 24 simple
abscissae of the seventh division polynomial with two ordinates each.
By finite \'etaleness these lift to the completion. For a nonzero
half-period $T$ the entire fibre $7Q=T$ consists of $T+P$ for
$P\in\Ec[7]$. This identifies the local finite trace with a sum.

Write $\psi_5$ for the fifth division polynomial and
$\alpha=2\tau-1$. In the direct convention the theta function is
$C/\psi_5$ by the equality of divisors, with $C$ independent of $Q$.
The additive paired weight in the chosen basis is
\[
 w(P)=4\log_z e_7(4P,4\alpha P)\quad\text{in }\FF_7
\]
since $4T=0$ and $4=1/2$ in $\FF_7$. Its sum over the plane
$\Ec[7]$ is zero modulo seven, by summing the quadratic form in
any basis. Hence the Kummer contribution of $C$ disappears before
reduction, even if $C$ has nonzero valuation. The values
$\psi_5(x(T+P))$ are units since the reduced points have order two
or fourteen. A unit $v$ has Kummer value $\bar v^{(q-1)/7}$ on
arithmetic Frobenius. In the basis $z\otimes z$ we therefore evaluate
\[
 m(T)=-\sum_{P\in\Ec[7]}w(P)
       \log_z\left(\psi_5(x(T+P))^{(q-1)/7}\right)
       \quad\text{over }\FF_q\text{ with values in }\FF_7 .
\]
Only elements of $\mu_7$ are fed to $\log_z$. The origin has weight zero.

For reproducibility, lift $T_\tau$ to $(T_\tau,yT_\tau'/\tau)$
and compute $\alpha P=2[\tau]P-P$. On each model take the marks
in the order $q_0(a_0),q_0(a),q_0(a')$, with the corresponding sign of $r$.
The following table is verified by \texttt{joint.py} and \texttt{seven\_cross.py}.
\[
\begin{array}{c|c|c|c}
 (r,t) & j & \text{abscissae of marks} & \text{values of }m\\\hline
 (1833,1620)&1501&(511,422,3086)&(4,6,6)\\
 (-1833,-1620)&3406&(1679,957,1383)&(0,1,5)
\end{array}
\]
Conjugation by $g$ alternates these models and cycles the cubic
labels, preserving $\alpha$. Evaluate all conjugates at the same
place. The resulting coordinates of $g^iM_{t_0}$, in increasing
order of $i$ from zero to five, are
\[
 (m_i)=(4,1,6,0,6,5).
\]
For $h=\bar\chi(g)$ put $d_h=6^{-1}\sum_{i=0}^5 h^{-i}m_i$.
The values on both character pairs are
\[
\begin{array}{c|rrrr}
 h&2&4&3&5\\\hline
 \operatorname{ord}(h)&3&3&6&6\\
 d_h&2&1&3&2\\
 (1-h^2)d_h&1&6&4&1
\end{array}
\]
Here $U=g^2$, so the last row evaluates the required difference. Direct summation with entries $m_i-m_{i+2}$ gives the same row, indices taken modulo six. Reversing the pairing on both models with the coordinate basis fixed changes only the sign. Local nonzero images imply global nonvanishing. The specialization uses reduction of the integral moment before any rational division.

This completes the proof for both orders.
\end{proof}

The distinction between orders matters at seven. On the first ray layer the equality $\bar\epsilon^3=\bar\chi^3$ holds for order six because both sides cut out the quadratic extension obtained by adjoining $\sqrt{-7}$ to $k$. For order three the right side is trivial. The local argument only uses the character of the order-three inertia at two to exclude torsion.

\section{A direct comparison on the pointed curve of level eight}\label{sec:klz}
We use two realizations of a single Eisenstein class of
Kings, Loeffler and Zerbes. The comparison works for both
character pairs and does not use a special-value formula for
the cubic field or a uniqueness assertion about motivic splittings.
It also determines the multiplier relating the integral moment
to the rational class.

\subsection{The pointed CM fibre}
Let $T_0=1/2$ on the principal CM curve $\Ec$ over the Hilbert
class field, put $T_2=UT_0$, and take $\alpha=\sqrt{-35}$
with positive imaginary part. Set $n=8$. Over
$B_8=N(\Ec[8])$ choose $P_i$ with $[4]P_i=T_i$ for $i=0,2$.
They have exact order eight. Since $N$ contains the two-torsion
of this model, $\Gal(B_8/N)$ embeds into the kernel of
reduction of $\mathrm{GL}_2(\Z/8)$ modulo two.
In particular $d_8=[B_8:N]$ is a power of two.

Use the motivic class
\[
 \mathcal{B}=\operatorname{Eis}^{2}_{\rm mot,4,8}
 \ \in H^1_{\rm mot}\big(Y_1(8),\operatorname{TSym}^2
                  {\mathcal H}_{\Q}(1)\big)
\]
of \cite[Thm.~4.1.1]{KLZ1}, where $\mathcal H$ is the dual of
relative $H^1$ and $\operatorname{TSym}^2$ denotes symmetric
invariants. The level is at least five, and the parameter $4$
is nonzero modulo $8$. The theorem allows this parameter even
though it is not a unit. The same normalization is specified in
\cite[\S3.1]{KLZ2}. By \cite[Def.~3.2.2 and Thm.~3.2.3]{KLZ1} the motivic
group is the odd-odd, alternating summand of degree three,
twist three, on the universal elliptic square. The sign under
transposition accounts for the two degree-one factors in the
K\"unneth formula.

Write $G_\alpha$ for contraction by
$(v,w)\mapsto\langle v,\alpha w\rangle$ using the polarization.
It is symmetric since $\alpha^\dagger=-\alpha$.
On the motivic summand this is restriction by the graph followed
by the proper pushforward from the elliptic curve, up to orientation.
Indeed, on the two degree-one factors graph pullback is cup
product after acting on the second by $\alpha^*$, and the
subsequent trace is Poincar\'e duality. Passing to homology
replaces $\alpha$ by its adjoint, which only changes the sign.
More precisely, with $\lambda(v)=\langle v,-\rangle$ and
$\operatorname{tr}(\lambda(v)\cup\lambda(w))=\langle v,w\rangle$,
the literal graph gives $\langle v,\alpha^\dagger w\rangle$.
Thus the positive contraction above uses $-\pi_*(1,\alpha)^*$
in this convention, in both realizations. No inverse isogeny occurs.
In the basis $1,w$ the positive form has matrix
$\left(\begin{smallmatrix}2&1\\1&18\end{smallmatrix}\right)$.
Its determinant is $35$ and its half quadratic form reduces to
$(x+4y)^2$ modulo seven, consistently with the fibre calculation.
This construction acts in both realizations by \cite[\S2.2]{KLZ1}.
In detail, restriction to the fibre gives the alternating odd-odd
summand on $\Ec^2$. Its relative degree is two. Pulling back along
$(1,\alpha)$ and tracing takes relative degree two and twist three
to degree zero and twist two. The projector has already been applied
to the input. Thus the pairing is evaluated on the symmetric tensor
itself, with no further division by two.
Put
\[
 W_8=\frac{2}{n^2d_8}\operatorname{cor}_{B_8/N}
 G_\alpha\big(\mathcal{B}(\Ec,P_0)-\mathcal{B}(\Ec,P_2)\big)
 \quad\text{in }H^1_{\rm mot}(N,\Q(2)).
\]
We show independence of the lifts in both realizations.
For the motivic class itself it then follows from the injectivity
of the real regulator at all complex places.

\subsection{Absolute Hodge calculation}
At any embedding over the chosen embedding of $k$ write the
pointed elliptic curve as $(\Cc/(\Z+\Z z),1/n)$ with $y=\Im z>0$.
An oriented basis with this property exists because a primitive
vector modulo eight extends to a determinant-one basis modulo
eight, and elementary matrices lift it to $\mathrm{SL}_2(\Z)$.
Let $A,B$ be the period cycles with
$\langle A,B\rangle=2\pi i$ up to the chosen sign. Set
$d=z-\bar z$ and let $v,\bar v$ be the vectors dual to the
holomorphic differential and its conjugate. Thus
\[
 v=\frac{-\bar z A+B}{d},\qquad
 \bar v=\frac{z A-B}{d},\qquad
 \langle v,\bar v\rangle=-\frac{2\pi i}{d}.
\]
Multiplication by $\alpha$ acts on these vectors by $\alpha$ and
$\bar\alpha$, respectively. The pure squares contract to zero,
and the mixed divided product $v\otimes\bar v+\bar v\otimes v$
contracts to $(\alpha-\bar\alpha)2\pi i/d$.

\hd{Checking the real primitive}
We use the Tate-curve expansion of \cite[Prop.~4.3.3]{KLZ1}
and the filtered de Rham component of \cite[Prop.~4.4.5]{KLZ1}.
We derive the real primitive below. At weight two the $j=0$ term
of the expression for the real component in that proposition
would require $t=-2$, outside the range $t\ge0$ specified in
\cite[Def.~4.4.3]{KLZ1}. Let $V=\operatorname{TSym}^2\mathcal H_\R$
in the flat Betti basis. The smooth comparison for the twist by one
uses the quotient
\[
 V_\Cc/(2\pi i)V\simeq V,\qquad [w]\longmapsto
                       \tfrac12(w+\bar w).
\]
Indeed, in the Deligne cone for $V(1)$ a comparison cochain $s$
in degree zero satisfies $\nabla s=\omega_{\rm dR}-b_{\R}$
up to the common cone sign, where $b_{\R}$ has coefficients in
$(2\pi i)V$. Passing to the quotient removes $b_{\R}$ and gives
$\nabla\operatorname{Re}s=\operatorname{Re}\omega_{\rm dR}$.
Here conjugation fixes the real Betti basis and conjugates the
differentials as well. Since $F^0(V(1)_\Cc)=F^1 V_\Cc=0$,
there is no filtered degree-zero ambiguity. This calculation may be
made on the open curve after forgetting the growth conditions at the
cusps. We compute the image of the existing absolute Hodge class,
using uniqueness on the open curve below.

This distinction matters in reading \cite[Prop.~4.4.1]{KLZ1}.
In the untwisted flat basis used here, $(w-\bar w)/2$ belongs
to the subspace being divided out. One must transport the real
structure and the Tate factor together when changing conventions.
We use the cone calculation above and the full de Rham form below. In weight zero the comparison is
$d\log|g|=\operatorname{Re}(d\log g)$. After contraction by the
graph the target becomes $\Cc/\R(2)$, with imaginary representative.

Write $q_*=2\pi i$, $u=hz+l$, and use the ordered basis
\[
 v^{[2]},\quad v\otimes\bar v+\bar v\otimes v,\quad \bar v^{[2]} .
\]
For each $(h,l)\ne(0,0)$ form the following triple of coefficients
\[
 (a_0^*,a_1^*,a_2^*)=
 \frac{n^2(-1)^h d^3}{q_*^3}
 \left(-\frac{1}{u\bar u^3},\,
        \frac{1}{2u^2\bar u^2},\,
       -\frac{1}{u^3\bar u}\right).
\]
The sum is real in the stated convention. The series and first
derivatives converge normally on compact subsets by comparison with
$\sum'(h^2+l^2)^{-2}$. Under a change of basis
$z'=(Az+B)/(Cz+D)$ in $\Gamma_1(n)$, put $L=Cz+D$.
Reindex so that $u'=u/L$, which preserves $h\bmod 2$.
The three coefficients acquire the factors
$L^{-2},|L|^{-2},\bar L^{-2}$ respectively, exactly the transport of
the basis tensors under division by $L$. Hence the sum descends.

In the flat period basis $\partial_z v=-v/d$ and
$\partial_z\bar v=v/d$. The three coefficients of the $dz$ part
of the derivative are therefore
\[
 \begin{aligned}
 \partial_z a_0^*+(-2a_0^*+2a_1^*)/d&=0,\\
 \partial_z a_1^*+(-a_1^*+a_2^*)/d&=0,\\
 \partial_z a_2^*&=-3n^2(-1)^h d^2/(q_*^3 u^4).
 \end{aligned}
\]
Here $h(z-\bar z)=u-\bar u$.
The $d\bar z$ part is the conjugate. For an independent check of
the Fourier normalization put $q=\exp(2\pi i z)$. The partial
fraction formula for $\pi\cot(\pi z)$, differentiated three times,
gives
\[
 \frac{6}{q_*^4}\sum_{(h,l)\ne(0,0)}
       \frac{(-1)^h}{(hz+l)^4}
 =\frac1{120}+2\sum_{j\ge1}q^j
          \sum_{h\mid j,\ h>0}(-1)^h(j/h)^3.
\]
The constant is $12\zeta(4)/q_*^4$ and the terms at opposite
nonzero $h$ agree after $l\mapsto-l$. This is precisely
$F_{4,4}$ at level eight in \cite[Def.~4.3.1]{KLZ1}.
Using $v^{[0,2]}_{\rm can}=d^2\bar v^{[2]}$ in the notation
of \cite[Prop.~4.3.3 and the proof of Prop.~4.4.5]{KLZ1},
and $dq/q=q_*\,dz$, the de Rham form is
\[
 -\frac{6n^2d^2}{q_*^3}\sum_{(h,l)\ne(0,0)}
      \frac{(-1)^h}{(hz+l)^4}\,\bar v^{[2]}\,dz .
\]
Here we use the full filtered de Rham representative.
A residue at infinity alone would not exclude a cuspidal contribution.
Thus the derivative is its real projection. The primitive is unique
since a difference would be a global flat symmetric square and
$\Gamma_1(n)$ contains upper and lower unipotents with off-diagonal
entry $n$, whose fixed lines in the symmetric square intersect in zero.
This verifies the coefficient, including the factor $1/2$,
directly from the de Rham representative.
In particular, in the flat real coordinates the coefficient of
$dz$ in $\operatorname{Re}(f\,dz)$ is $f/2$. This factor precedes
the contraction and is separate from the choice of half-weight
in the integral moment.

\hd{Restriction to a point}
The one-form vanishes on restriction and the mixed coefficient
alone survives contraction. It is
\[
 \frac{n^2d^3}{2(2\pi i)^3}
   \sum_{(h,l)\ne(0,0)}\frac{(-1)^h}{|hz+l|^4}.
\]
Multiplying by the contraction and by $2/n^2$, then dividing
the imaginary representative in $\Cc/\R(2)$ by $2\pi i$, gives
the Tate coordinate for one marking
\[
 \pm\frac{\sqrt{35}}{\pi^3}\, y^2
   \sum_{(h,l)\ne(0,0)}\frac{(-1)^h}{|hz+l|^4}.
\]
The sign is common to all embeddings over $k$. The phase is
the alternating pairing modulo two with the half-period $4P_i$,
and the area-normalized sum is unchanged by homothety.
It depends only on the half-period, proving that the normalized
trace has this same coordinate.

\hd{A comparison of Deligne classes on full level eight}
We give a second way to obtain the real coordinate of a single
marking. The external inputs are the filtered de Rham form of
\cite[Prop.~4.3.3 and the de Rham part of Prop.~4.4.5]{KLZ1},
the regulator formula of \cite[Props.~5.3--5.4]{Br}, the level
convention of \cite[(2.1)]{BCr}, and the Deligne--Beilinson exact
sequence of \cite[Cor.~2.10]{EV}. We use the compatibility of
realizations with pullback in \cite[\S2.2]{KLZ1}.

Write $X_j$ for the universal elliptic square over the full level
curve $Y(j)$, $j=4,8$. Let $r\colon X_8\to X_4$ forget part of the
level structure by doubling both marked basis vectors. On $Y(8)$
choose the section $P$ given by a primitive column modulo eight
and write $t=4P$. The point $t$ is the pullback of a half-period
on $Y(4)$, also denoted by $t$. Let $f_P$ be the map from $X_8$ to
the universal square over $Y_1(8)$ obtained by retaining $P$.
Put
\[
 e=\tfrac18(1-[-1]_1^*)(1-[-1]_2^*)(1-\mathrm{swap}^*).
\]
Here $\mathcal B=\operatorname{Eis}^{2}_{\rm mot,4,8}$ is viewed on the
universal square using \cite[Def.~3.2.2 and Thm.~3.2.3]{KLZ1},
and $\operatorname{Eis}_{\rm Br}^2(t)$ is the symbol of
\cite[Def.~5.1]{Br}. In the same orientation of the two elliptic
factors we claim
\begin{equation}\label{eq:full-eight-Deligne}
 r_{\mathcal D}\!\left(\frac{2}{8^2}f_P^*\mathcal B\right)
 =
 r_{\mathcal D}\!\left(2e\, r^*\operatorname{Eis}_{\rm Br}^2(t)\right)
 \quad\text{in }eH^3_{\mathcal D}(X_8/\R,\R(3)).
\end{equation}
Only an equality of realizations is asserted here.

\begin{proof}
Work on each complex component. Choose an oriented basis with
$P=1/8$ on $\Cc/(\Z+\Z z)$, put $y=\Im z>0$, $A=2\pi i$,
$q=\exp(Az)$, and use additive fibre coordinates $\xi_1,\xi_2$.
Such a basis exists since the reduction of $\mathrm{SL}_2(\Z)$
onto $\mathrm{SL}_2(\Z/8)$ is surjective and a primitive column
extends to a basis of determinant one. In these coordinates the
half-period $t$ is $1/2$. In the convention of \cite[(2.1)]{BCr}
its transported column at level four is $(2,0)^t$, since $-1/2$
represents the same point.

Let
\[
 S(z)=\sum_{(h,l)\ne(0,0)}\frac{(-1)^h}{(hz+l)^4}.
\]
The Fourier expansion in \cite[Def.~4.3.1]{KLZ1} gives
$F_{4,4}=6S(z)/A^4$ at level eight. Indeed, the constant term is
$12\zeta(4)/A^4=1/120$. For $h>0$ the partial fraction expansion of
the cotangent, differentiated three times, gives
$\sum_l(hz+l)^{-4}=(A^4/6)\sum_{a\ge1}a^3q^{ah}$.
The terms for opposite $h$ agree. This computation uses only the
absolutely convergent series of weight four.

Under the relative K\"unneth identification the tensor
$v_{\rm can}^{[0,2]}$ corresponds to
$\omega_{{\rm can},1}\wedge\omega_{{\rm can},2}$, where
$\omega_{{\rm can},j}=d\log(\exp(A\xi_j))=A\,d\xi_j$ on the fibres.
This follows from the definition preceding
\cite[Prop.~4.3.3]{KLZ1}. In particular the pure divided square
is the tensor square, with no factorial. After wedging with $dq/q$,
terms involving a base differential in a lift of a relative
differential disappear. The filtered form for the left side of
\eqref{eq:full-eight-Deligne} is consequently
\[
 -2A^2 F_{4,4}\,\frac{dq}{q}\wedge d\xi_1\wedge d\xi_2
 =
 -\frac{12}{A^2}S(z)\,\frac{dq}{q}\wedge d\xi_1\wedge d\xi_2.
\]
We use the full de Rham form, including its nonconstant Fourier
coefficients. In \cite[Prop.~5.4]{Br} the phase for this column is
$\exp(2\pi i\,2h/4)=(-1)^h$. At weight parameter two and level four
the coefficient of the holomorphic form for twice the symbol is
$-2\cdot4!/(4A^2)=-12/A^2$. Both forms use the same $dq/q$ after
pullback. The projector $e$ fixes this form because each inversion
and the transposition act on it by $-1$. Thus the two filtered
images agree componentwise.

For completeness, equality of these images suffices on this
summand. Put $\pi\colon \Ec_8\to Y(8)$ for the universal curve.
The two odd projectors leave only relative degree two and the
transposition includes the sign from interchanging two factors of
degree one. Leray gives
\[
 eH^2(X_8(\Cc),\Cc)
   \simeq H^0\big(Y(8)(\Cc),\tsym^2 R^1\pi_*\Cc\big)=0.
\]
Indeed the upper and lower unipotents with off-diagonal entry eight
belong to $\Gamma(8)$ and have distinct fixed lines on the symmetric
square. By \cite[Cor.~2.10]{EV} the kernel of the map from Deligne
cohomology in degree three to the compatible Betti and filtered
images is a quotient of degree-two complex cohomology. Applying $e$
kills this kernel. Equality of the filtered images implies equality
of the real Betti images since both have the same complexification.
Taking the real structure gives \eqref{eq:full-eight-Deligne}.
\end{proof}

We spell out the specialization. For one Brunault marking the mixed
term of \cite[Prop.~5.4]{Br} has prefactor
$-2!\cdot4(z-\bar z)/(2A\cdot4)=-y/\pi$.
On the graph $(1,\alpha)$ its differential is, up to orientation,
$(\alpha-\bar\alpha)d\xi\wedge d\bar\xi/2$.
Writing $\xi=s_1+s_2z$ on the unit square shows that its integral is
$2\sqrt{35}\,y$ in this orientation. The pure terms vanish.
The fibre trace divides the integral by $A$, and the integral Tate
coordinate divides the resulting imaginary representative by $A$
once more. Including the factor two on the right of
\eqref{eq:full-eight-Deligne} gives the one-marking coordinate
\[
 \pm\frac{\sqrt{35}}{\pi^3}\,y^2
       \sum_{(h,l)\ne(0,0)}\frac{(-1)^h}{|hz+l|^4}.
\]
The sign is fixed simultaneously at the embeddings above the chosen
embedding of $k$. The phase pairs the lattice vector with $t$ modulo
two. Hence this expression depends only on the half-period.
For a pair of markings the two lifted columns are independent
modulo two, hence their determinant is a unit modulo eight. To
obtain a determinant-one basis, multiply the second column by the
inverse of that determinant modulo eight. This odd multiplier
preserves the second half-period and therefore its phase. Each level change congruent to the identity modulo
two fixes both half-periods by \cite[Lemma~5.2]{Br}. Thus the average
used for $J$ at level four preserves the marking difference.
Normalized trace from a common field of definition leaves this
coordinate unchanged. This calculation concerns the archimedean
comparison only. The integral moment and its nonzero reduction
require their separate arithmetic arguments.
For each ordinary ideal class take an integral ideal $\mathfrak b$
prime to two. Its three ray markings on $\mathfrak b^{-1}$ are
$s/2$ for $s\in(\OO_k/2)^\times$, by CM reciprocity \cite[Thm.~3]{CM}.
For $\lambda\in\mathfrak b^{-1}\setminus\{0\}$ put
$\mathfrak a=(\lambda)\mathfrak b$. The covolume of
$\mathfrak b^{-1}$ is $\sqrt{35}/(2\Nm\mathfrak b)$, so its square
divided by $|\lambda|^4$ is $35/(4(\Nm\mathfrak a)^2)$.
When $\mathfrak a$ is odd, the image under its arithmetic Artin
symbol is represented by $(\Cc/\mathfrak a^{-1},1/2)$.
Scaling by $\lambda$ gives
$(\Cc/\mathfrak b^{-1},\lambda/2)$.
This identifies the weight for the marking with that of the ideal,
up to simultaneous inversion for the inverse convention.
For any character $\chi$ of order $m=3$ or $6$, the sum of its
three weights over the markings vanishes. The pairing on
$\mathfrak b^{-1}/2\mathfrak b^{-1}$ is nondegenerate alternating,
so the annihilator of any nonzero vector is its span. Even $\lambda$
therefore contribute zero. For odd $\lambda$ only the marking
$s=\lambda\bmod2$ has positive phase, giving twice its character
weight. The two unit generators give another factor two.
These absolutely convergent sums give $35L_m(2)$ before
normalization by the order of the ray group. Changing reciprocity
convention conjugates the character, with the same $L$-series.
Consequently the first Tate coordinate of $e_\chi W_8$ is
\[
 \pm\frac{1-\chi(U)}{6}\frac{35\sqrt{35}}{\pi^3}L_m(2)
   =\mp\frac{1-\chi(U)}{6}L'_m(-1).
\]
Here the second marking contributes the translate by $U$
since it is $UT_0$ on the same model and the calculation is independent
of the lift. Inverting reciprocity in the ideal sum leaves $U$
as chosen. Interchanging $U$ and $U^{-1}$ in the marking itself
would instead change the scalar by a root of unity.
Section~\ref{sec:large} compares this coordinate with the one for
$e_\chi\res A_m$ in a single rational motivic line.

\subsection{Integral moments with the same normalization}
Let $p\ge7$, with $c=5$ for $p=7$ and $c=7$ otherwise. Then
$(c,6np)=1$ and $4c\equiv4\bmod8$. Apply \cite[\S4.3, Notation~4.4.3 and Thm.~4.4.4]{KLZ2} to exactly the class used above.
If \({}_c\mathrm{EI}_{4,8}\) denotes the Eisenstein--Iwasawa class,
the moment identity after restriction to $(\Ec,P_i)$ reads
\[
 \operatorname{mom}^{2}_{\langle T_i\rangle,n}
      ({}_c\mathrm{EI}_{4,8})
       =(c^2-c^{-2})\,r_{\rm et}(\mathcal{B}(\Ec,P_i)).
\]
This uses the raw moment of \cite[Notation~4.4.3,
Thm.~4.4.4]{KLZ2}. Both terms involve the same section
since $4c\equiv4\pmod8$. For comparison with \cite{K}, over
$\Q_p$ write
\[
  \iota_2:\operatorname{Sym}^2\mathcal H\longrightarrow
       \tsym^2\mathcal H,\qquad v^2\longmapsto 2v^{[2]} .
\]
By \cite[(2.2.3), Def.~2.2.7]{K} the modified moment is
$n^{-2}\iota_2^{-1}\operatorname{mom}^{2}_{\langle T_i\rangle,n}$.
Applying $n^2\iota_2$ to \cite[Thm.~4.7.1]{K} changes the
coefficient $-1/n$ to $-n$ on the transported classes, as
incorporated in \cite[\S3.1, Rem.~4.4.5]{KLZ2}. The section
$T_i=[4]P_i$ is nonzero and killed by $n=8$, although its order
is two. The sheaf pushforward therefore still uses $[8]_*$.

At finite level $p^a$, write $\pi_a$ for the projection of
$[p^a]^{-1}T_i$ to the base and $Q$ for the tautological point
of this fibre. The left side before rationalization is the trace
of the Kummer class of \({}_c\vartheta(Q)\) with the weight
$([8]Q)^{[2]}$. Indeed the sheaf is pushed forward by $[n]$
before taking the moment, and $v^{[2]}=v\otimes v$.
This description follows directly from the definitions in
\cite[\S\S4.1--4.4]{KLZ2} and works for the parameter $4$ without
identifying the fibre with a modular curve of a larger level.
Consequently the contracted weight is
\[
 e_{p^a}([8]Q,\alpha[8]Q)
  =4e_{p^a}([4]Q,\alpha[4]Q)
\]
in additive notation. The integrand depends only on $T_i$,
so the trace divided by $d_8$ returns the same class over $N$
by finite \'etale base change and restriction--corestriction.
Comparing with the integral moment $J_{T_i}$ whose weight is
$\tfrac12e_{p^a}([4]Q,\alpha[4]Q)$ gives a factor eight,
before the multiplier $2/n^2$. Hence
\[
 \begin{aligned}
 (c^2-c^{-2})\,e_\chi\operatorname{ch}_p(W_8)
      &=\pm\frac{2}{8^2}\,8\,J^\circ,\\
 J^\circ&=\pm4(c^2-c^{-2})\,e_\chi\operatorname{ch}_p(W_8).
 \end{aligned}
\]
Only the integral moment is reduced. The coefficient on the
last line is a unit at the indicated primes, since
$5^4-1=624$ is prime to seven and
$7^4-1=2400$ has no prime divisor above five.
Thus this comparison gives the required integral multiplier
for either character pair. The proof of nonvanishing of the
residual moment is a separate input.
The two normalization factors can be tested independently.
Relative to the half-weight, bilinearity contributes
$2\cdot(8/4)^2=8$. The scalar on $W_8$ contributes $2/8^2$.
Their product is $1/4$. The degree $d_8$ cancels by base change
before any reduction, and the factor $35\sqrt{35}$ does not
enter this computation.

\begin{remark}
For the rational comparison one can take any even level $n\ge6$
with $p\nmid n$, $(c,6np)=1$, label $n/2$ and points of exact order $n$
satisfying $[n/2]P_i=T_i$. Such points exist by choosing coordinates
at the $2$-part and at each odd prime power separately.
The normalized trace is taken over $\Q$ or $\Q_p$.
If $n=2^j$, $j\ge3$, its degree is a power of two and the normalization
is integral at all odd primes. The phase is unchanged. The factor $n^2$ in
the mixed Hodge term cancels the denominator in $2/n^2$. On
the finite side the relative factor becomes $2(n/4)^2$,
since $4[n]Q=n[4]Q$ and $4$ is invertible on $p$-power torsion. Thus
$(2/n^2)\,2(n/4)^2=1/4$. In particular the multiplier relating
the contracted moment to the normalized class is independent
of this choice of level.
\end{remark}

\section{Integral realization and the global coordinate}\label{sec:large}
We need the image of the integral lattice in one direction. In particular, the argument requires no equality between two integral versions of the regulator.

\hd{Regulator convention}
We use the rational motivic cohomology and the regulator maps of
\cite[Def.~2.1.1 and \S\S2.2, 4.2]{KLZ1}.
In the $K$-theoretic description the regulator of weight $j$ is the
weight-$j$ higher Chern \emph{character} on the rational Adams summand.
Equivalently one uses the motivic Chern character to pass from that
summand to motivic cohomology and then applies the cycle realization,
with the Tate orientation given by the usual first Chern class.
See \cite[Thm.~15, Rem.~31, Ex.~32 and \S5.6.1, p.~510]{LevMM}
for this convention and the factorization of higher Chern classes.
To check the normalization, pull the universal second Chern class
back to the complete flag bundle at each finite rank. In either
realization the result is $\sum_{i<j}c_1(L_i)c_1(L_j)$ for the
successive line quotients, with the specified Tate orientation.
Pullback is injective by the projective bundle formula. This fixes
the universal class before evaluation on higher $K$-groups via
the universal construction of \cite{Gi}.
We spell out the comparison at the target of the graph and trace
construction of Section~\ref{sec:klz}.

\begin{lemma}\label{lem:cm35chern}
Let $F_0$ be a number field and let $p$ be an odd prime.
For $x\in K_3(F_0)$ let $x_{\rm mot}$ be its weight-two rational
motivic Chern character in $H^1_{\rm mot}(F_0,\mathbf Q(2))$.
Then
\begin{align*}
 r_{\mathrm{et}}(x_{\rm mot})
   &= -c_{2,1}^{\mathrm{S}}(x)\otimes 1
       &&\text{in }H^1(F_0,\mathbf Q_p(2)),\\
 r_{\mathcal D,\sigma}(x_{\rm mot})
   &= \operatorname{reg}_{2}(\sigma_*x)
       &&\text{in }\mathbf C/\mathbf R(2)\simeq\mathbf R(1)
\end{align*}
for every embedding $\sigma:F_0\hookrightarrow\mathbf C$.
Here $c_{2,1}^{\mathrm{S}}$ denotes Soul\'e's integral second
Chern class in cohomological degree one and $\operatorname{reg}_2$
denotes the Beilinson regulator. In particular the first image
comes from $H^1(F_0,\mathbf Z_p(2))$.
\end{lemma}

\begin{proof}
Put $X=\operatorname{Spec} F_0$. Over $\mathbf Q$ the weight-two
Adams summand of $K_3(X)$ maps isomorphically to
$\operatorname{Gr}^2_\gamma K_3(X)_{\mathbf Q}$
by \cite[Thm.~14.7(3),(4)]{LevFilt}, applied over a field.
Identify this group with $H^1_{\rm Le}(X,\mathbf Q(2))$ by
Levine's character $\operatorname{ch}^{3,2}_{\rm Le}$
as in \cite[Props.~8.1 and 8.2]{OgCM}.
Under this identification $x_{\rm mot}$ is
$\operatorname{ch}^{3,2}_{\rm Le}(x)$.
Only weight two occurs here. Indeed the same filtration theorem
leaves weights two and three, and the weight-three summand is
generated rationally by Milnor symbols
\cite[pp.~445--446]{LevMM}. Each triple product factors through
$K_2(F_0)$, which is torsion by localization and finiteness of the
tame kernel.

Write $i$ for the $K$-degree and $j$ for the twist.
For $i>0$ and $j>0$ the higher character has coefficient
$(-1)^{j-1}/(j-1)!$ on the higher Chern class
\cite[Def.~6.9]{OgCM}. For $(i,j)=(3,2)$ this coefficient is $-1$.
The orientation sign $(-1)^j$ in both realization comparisons
of \cite[Cor.~9.13 and Thm.~10.2]{OgCM} is $+1$.
These comparisons apply to the \emph{same}
$\operatorname{ch}^{3,2}_{\rm Le}$. In particular no choice
of a basis of a one-dimensional regulator image is involved.

For the Hodge comparison take the base field $F_0$, rational
coefficients and the component at $\sigma$ in
\cite[Cor.~9.13]{OgCM}. The target at the complex point is
$\mathbf C/\mathbf R(2)$, identified with $\mathbf R(1)$ by
projection to the imaginary axis. This gives the second equality
in the normalization of \cite[\S2.1.1 and Thm.~3.4(iii)]{D}.

For the \'etale comparison $X$ is smooth and affine over $F_0$,
$p$ is invertible there, and $2j-i=1$.
By \cite[Prop.~10.1 and Thm.~10.2]{OgCM} the image of
$\operatorname{ch}^{3,2}_{\rm Le}(x)$, after the natural comparison
from continuous cohomology to the inverse limit, is the negative
of the compatible integral Soul\'e classes of $x$.
This comparison is an isomorphism in the degree at hand. Indeed
the kernel in Jannsen's exact sequence \cite[(0.2)]{JanCont} is
$\varprojlim{}^1_a H^0(F_0,\mu_{p^a}^{\otimes 2})=0$,
since these groups are finite. Thus their degree-one inverse limit
is $H^1(F_0,\mathbf Z_p(2))$. Passing to rational coefficients gives
the first equality and the integral inclusion.
In particular the sign in the comparison with the integral
second Chern class comes from the coefficient of the higher
character. The two orientations are held fixed.
\end{proof}

\begin{proposition}\label{prop:all}
For $m=3,6$ and $B_0\in\Lambda_E^{\epsilon_m}$, the number $n_m(B_0)$ in \eqref{eq:coord} is an integer.
\end{proposition}
\begin{proof}
Fix $p\ge7$. We use the rational classes first and choose the
character in the $p$-adic coefficient field for the local calculation.
Apply \cite[Thms.~3.4 and 3.25]{D} to signed cycles. The boundary in
\cite[(3.2)]{D} is the negative of the image of our boundary because
the tensor factors are reversed and additional relations imposed.
Thus the symbol expression maps to the modified Bloch group.
For independence of representatives, put $u=y/x$ and
$v=(1-x)/(1-y)$. The last two terms of \cite[(3.18)]{D}
are $-[v^{-1}]+[(uv)^{-1}]$. By \cite[(3.19)]{D} these
give $[v]-[uv]$, as required by our five-term relation.
Composing this projection with the integral map of
\cite[Thm.~3.25]{D} gives a natural map into $K_3(F)_{\rm tf}$ for number fields $F$, after one uniform
choice of sign. Indeed $K_2(F)$ is torsion by localization, finiteness
of the tame kernel and finite support in the direct sum of finite
residue groups. Every triple product is therefore torsion.
It follows that passage from $K_3(F)$ to $K_3^{\rm ind}(F)$ induces
an isomorphism on torsion-free quotients. Since the target is
torsion-free, the integral map kills $B(F)_{\rm tors}$ and therefore
descends to $\Lambda_F$. We use no surjectivity of
the relative map.
Write $\phi$ for the composition with the weight-two motivic character
on rational classes. For $B_0$ integral lift its image to $K_3(E)$,
restrict to $N$, realize and project. The preceding lemma, the inertia
argument of Section~\ref{sec:seven} and $p\nmid6$ give
\[
 x_p(B_0)=e_\chi\operatorname{ch}_p\big(\phi(\res B_0)\big)\in V_\chi,
\]
where $\operatorname{ch}_p$ on motivic cohomology denotes its
\'etale realization. The integral projection is taken after extension
of coefficients to $O$. Indeed the denominator of $e_\chi$ divides
six. Two lifts differ by torsion, so the resulting classes coincide
in the torsion-free component $V_\chi$.

We compare the two classes over $\Q$ using all six complex places
before applying a character projector. Write $\phi_N$ for $\phi$
over $N$ and let $R_j(x)$ be the coefficient of $2\pi i$ in the
Deligne regulator of $g^jx$ at the fixed embedding. Thus the
embeddings are $\iota\circ g^j$, where $\iota$ is the chosen
embedding of $N$ and $j$ runs modulo six. Put
\[
 Z_j=\sum_{\substack{(\mathfrak a,2)=1\\
            \operatorname{Art}(\mathfrak a)=g^j}}
              (\Nm\mathfrak a)^{-2},
 \qquad C_*=\frac{35\sqrt{35}}{\pi^3},
\]
where the sum is over nonzero integral ideals of $k$ and we use
arithmetic Artin symbols. Conjugation of ideals gives $Z_{-j}=Z_j$
since the positive odd generator of
$\mathfrak a\overline{\mathfrak a}$ is one modulo two.

We first claim that, for a single sign $\delta$,
\[
 R_j(W_8)=\delta C_*(Z_j-Z_{j+2}).
\]
Indeed $T_0$ corresponds to $1/2$ on $\Cc/\OO_k$ and
$T_2=UT_0$ with $U=g^2$ fixing the Hilbert class field. Thus the
two marked curves at place $j$ have labels $g^j$ and $g^jU$,
in that order. The lifts to level eight disappear in the single-marking
formula of Section~\ref{sec:klz}. Both labels lie over the same
ordinary ideal class. Choose an integral representative $\mathfrak b$
of that class prime to two. By CM reciprocity \cite[Thm.~3]{CM},
an ideal $\mathfrak a=(\lambda)\mathfrak b$ prime to two
gives the pair $(\Cc/\mathfrak a^{-1},1/2)$, which scaling by
$\lambda$ identifies with $(\Cc/\mathfrak b^{-1},\lambda/2)$.
The two choices of generator differ by a sign and determine the same
half-period. With inverse reciprocity the two indices become
$-j$ and $-(j+2)$ simultaneously, leaving both $Z$-values unchanged.

For a nonzero vector $\lambda$ in $\mathfrak b^{-1}$ the squared
covolume divided by $|\lambda|^4$ equals
$35/(4(\Nm\mathfrak a)^2)$. A vector divisible by two contributes
zero to the phase difference. For a nonzero residue modulo two, its
annihilator under the alternating pairing is its span. Thus the
phase difference is $2$ in the first ray class, $-2$ in the second
and zero in the third. Each ideal occurs for two opposite vectors.
These factors cancel the denominator four and prove the claim.
All six embeddings restrict to the same embedding of $k$, so
$\alpha=\sqrt{-35}$ and the orientation of the graph contraction
give the same sign throughout.

Write $\epsilon=\epsilon_m$ and
$\mathbf v_\epsilon=(1,-\epsilon,0,\epsilon,-1,0)$.
Since $\sigma=g^3$ and $Z_{-j}=Z_j$, we obtain
\[
 \begin{aligned}
 \big(R_j((1+\epsilon\sigma)W_8)\big)_{j=0}^5
   &=\delta C_*(Z_0-\epsilon Z_1-Z_2+\epsilon Z_3)\mathbf v_\epsilon\\
   &=-\delta L'_m(-1)\mathbf v_\epsilon .
 \end{aligned}
\]
In fact for a character of order $m$ the paired weights at
$g^{\pm1}$ and $g^{\pm2}$ are $-\epsilon$ and $-1$ respectively,
and the weight at $g^3$ is $\epsilon$. The parenthesis therefore
equals $L_m(2)$, and the functional equation in
Section~\ref{sec:real} gives the second line.
As a check, replacing the marked translate by $U^{-1}$ while
keeping the embedding labels fixed replaces $j$ by $-j$ in this
vector, by $Z_j=Z_{-j}$. Its zero positions would be $1,4$ instead
of $2,5$ (indexed from zero). This cannot be absorbed by an overall
orientation sign.

On the other hand, Lemma~\ref{lem:cm35chern} and
\cite[Thm.~3.4(iii)]{D} give
$R_j(\phi_N(\res A_m))=\delta' D(g^j\res A_m)/(2\pi)$
with a common sign $\delta'$. Indeed the imaginary representative
is $\delta'iD$, and the real coordinate is its coefficient on
$2\pi i$. The six coordinates immediately after Lemma~\ref{lem:arb}
and the value in that lemma give
\[
 \big(R_j(\phi_N(\res A_m))\big)_{j=0}^5
    =\delta'\frac{L'_m(-1)}{2}\mathbf v_\epsilon .
\]
These embeddings represent all complex places, since each conjugate
pair has exactly one member above the chosen embedding of $k$.
Injectivity of the full regulator on $K_3(N)_\Q$ by Borel's theorem
therefore gives
\[
 \phi_N(\res A_m)=\eta\,\frac{1+\epsilon_m\sigma}{2}W_8
 \quad\text{in }H^1_{\rm mot}(N,\Q(2)),\qquad
 \eta=-\delta\delta'\in\{1,-1\}.
\]
As $\chi(\sigma)=\epsilon_m$, the projector $e_\chi$ absorbs
$(1+\epsilon_m\sigma)/2$.

Now extend scalars at $p$ and apply the
\'etale realization. With $\beta_p=\pm4(c^2-c^{-2})$ chosen so that
$J^\circ=\beta_p e_\chi\operatorname{ch}_p(W_8)$, equation
\eqref{eq:coord} gives
\[
 \beta_p x_p(B_0)=-n_m(B_0)\eta J^\circ
      \quad\text{in }V_\chi\otimes_O\operatorname{Frac}(O).
\]
Write $n_m(B_0)=b/d$ in lowest terms with $d>0$.
Here $\beta_p\in O$ since $p\nmid c$, and $\eta$ is a unit.
Thus, after clearing $d$, both sides belong to $V_\chi$.
Its torsion-freeness makes the map to its rationalization injective,
so we have the integral equality
\[
    d\beta_p x_p(B_0)=-b\eta J^\circ .
\]
The element $B_0$ here was arbitrary in $\Lambda_E^{\epsilon_m}$.
Its integrality enters through its lift to $K_3(E)$, before any
division by $d$. No integral lift of $A_m$ is assumed.
If $p\mid d$, the left side vanishes in $V_\chi/pV_\chi$.
The right side remains nonzero since $b$ and $\eta$ are units and
$\overline{J^\circ}\ne0$ by Proposition~\ref{prop:moment}.
This contradiction excludes every such $p\ge7$. Only
$\beta_p\in O$ and residual nonvanishing are needed for this argument.

Equivalently, the same proposition gives a unique $u_p\in O$ with
$x_p(B_0)=u_pJ^\circ$. Comparing coefficients in the rational line yields
\[
 n_m(B_0)=-\beta_p u_p/\eta\in O\cap\Q=\Z_{(p)}.
\]
The intersection uses the embedding of $\Q$ at $p$.
Proposition~\ref{prop:small} treats the remaining primes.
\end{proof}

\begin{remark}[Reduced test for the sextic equality]\label{rem:minimal}
It suffices for $A_6=-X_6$ to apply the preceding argument just to
$X_6$ and a single order-six character at each $p\ge1009$.
Sections~\ref{sec:sevenCGZ} and~\ref{sec:997} then supply all missing
primes, independently of this proposition. In particular the
finite argument in Section~\ref{sec:finite-gras} and
Appendix~\ref{sec:transfer} suffices on the unit side.
For every such $p$ put $c=7$. The required comparison is
\[
  \pm\frac{9600}{49}x_p(X_6)=-n_6(X_6)\eta J^\circ,\quad
  x_p(X_6)\in V_\chi,\quad J^\circ\notin pV_\chi.
\]
Even a further factor in $\Z[1/210]^\times$ would be harmless
in this denominator argument. The rational comparison is still
needed. The finite tests alone say nothing about the possible
prime factors of the denominator above $997$.
The proof of Proposition~\ref{prop:all} compares the two classes
at all six places, so the scalar $\eta$ can be taken to be a sign.
The next section also gives the argument without a prime cut-off.
The calculation of $J^\circ$ at seven there uses the reduced conductor.
\end{remark}

\section{Integral generators and an arithmetic proof of the values}\label{sec:conclude}
\subsection{A second proof of the sextic identity}\label{sec:secondproof}
The calculation below recovers $A_6=-X_6$ without either finite
certificate of Section~\ref{sec:real}. It shares the logarithmic
averaging argument with the first proof. The isogenies, the symbol
comparison and the way the integer is determined are different.
We include the argument to isolate the exact inputs required
for a single class.

\begin{proof}[Arithmetic proof of the sextic identity]
Use Appendix~\ref{sec:altgeo} to form
$T_6=2(\mathcal S-s\mathcal S)$. Its integral closure follows
from the rational boundary calculation and $\mu(M)=\{\pm1\}$.
The logarithmic integral gives $[T_6]_{\Q}=8\res A_6$ by descent
and injectivity on the negative line. In this calculation we may
start with $A_{*,6}$ and use its regulator to identify $A_6$ at
the end. In particular no formula for Sato's precycle is required.

Write $X_6=-(b/d)A_6$ in lowest terms, $d>0$. The integral class
$8d\,\res X_6+bT_6$ is torsion. Here the integral closure of
$X_6$ follows from the signed rows in Lemma~\ref{lem:cycles}.
The geometric class $T_6$ in this argument is distinct in definition
from the three-symbol chain $T_v$ of Proposition~\ref{prop:torsionfive}.
With the four places of
Sections~\ref{sec:finite} and~\ref{sec:altgeo} the individual
images of the displayed representatives are
\[
\begin{array}{c|r|r|r|rr}
 q&a&r&t&X_6&T_6\\\hline
 15551&7443&5716&3135&334&2512\\
 15551&14682&5716&3135&700&2176\\
 359&60&148&102&4&28\\
 359&306&148&102&40&40
\end{array}
\]
The targets have orders $2592,2592,60,60$, in that order.
Take the first difference modulo $32$, the first row modulo $9$
and the second difference modulo $5$. These three operations kill
torsion by Lemma~\ref{lem:tors}. In the middle test a value killed
by nine modulo $81$ vanishes modulo nine. We obtain
\[
 144d+16b\equiv0\pmod{32},\quad
 8d+b\equiv0\pmod9,\quad
 32d+3b\equiv0\pmod5 .
\]
Cancelling $16$ in the first congruence leaves $d+b\equiv0\pmod2$.
The other two give $b\equiv d$ modulo nine and five, respectively.
Thus $b\equiv d\bmod90$, and coprimality excludes $2,3,5$ from $d$.
These three tests alone do not yield modulus $180$, as the pair
$(b,d)=(91,1)$ shows.

For each prime $p\ge7$ choose one character of order six and apply
the rational comparison in the proof of Proposition~\ref{prop:all}
just to $X_6$. Orient the image of $A_6$ and that of $X_6$
simultaneously so that $2A=(1-\sigma)W_8$ in the rational
motivic group, with $A$ the oriented image. Use a common
orientation of the \'etale realization for the graph and the Chern
image. Write $E_p$ for this projected realization, $\iota$ for the
inclusion of $V_\chi$ into its rationalization and $X_p$ for
the oriented integral image of $X_6$. The signs can be absorbed
in this notation because they apply to the entire maps.
Thus $d\iota X_p=-bE_p(W_8)$. For the normalized trace of the
unscaled contracted class $I$ and its raw moment $R$ we have
\[
 I=32E_p(W_8),\qquad c^2R=(c^4-1)I,\qquad
 R=8\iota J^\circ.
\]
The first factor is $8^2/2$ and the last is $2(8/4)^2$ by
Section~\ref{sec:klz}. Cancelling eight in rational cohomology
gives $4(c^4-1)E_p(W_8)=c^2\iota J^\circ$. After clearing $d$,
injectivity of $\iota$ gives the integral identity
\[
 d\,[-4(c^4-1)X_p]=b\,c^2 J^\circ .
\]
In particular the absolute multiplier upon dividing by $c^2$
is $9600/49$ for $c=7$ and $2496/25$ at seven, where $c=5$.

If $p\mid d$, reduce this integral identity in $V_\chi/pV_\chi$.
Its left side is zero. Its right side is nonzero since $p\nmid bc$
and $J^\circ$ generates the free rank-one module $V_\chi$ by
Proposition~\ref{prop:moment}. This excludes every $p\ge7$.
At seven the last nonvanishing can also be read off directly from
the four nonzero projections at $4019$ in Section~\ref{sec:seven}.
The three tests above already excluded $2,3,5$.
Thus $d=1$. Since $|D(X_6)|<3\cdot52$ and $|D(A_6)|>5$,
we have $|b|<156/5$. Every integer other than one in the residue
class of one modulo $90$ has absolute value at least $89$.
It follows that $b=1$ and $A_6=-X_6$. This proves the equality
without using the tower calculation, a cut-off in $p$ or the
stronger assertion for every element of the lattice.

Taking $D$ gives $\pi L_6'(-1)=-D(X_6)$. The Artin factor
in the proof of Theorem~\ref{ma} gives the claimed derivative.
\end{proof}

\subsection{From a coordinate to a generator}
\begin{proof}[Proof of Theorem~\ref{mb}]
Use either proof of $A_6=-X_6$. For every $B_0\in\Lambda_E^-$,
Proposition~\ref{prop:all} gives $B_0=n_6(B_0)X_6$ with $n_6(B_0)\in\Z$.
As $X_6$ is integral, this proves $\Lambda_E^-=\Z X_6$.
Lemma~\ref{lem:smallcycle} identifies $X_6$ with $T_v$ in the free lattice.

Now take $m=3$ in the local statements. The inertia character is still nontrivial, the conjugate character is distinct, and $\sigma$ acts trivially. In particular the test at three uses the lift modulo $81$ without subtracting the $\sigma$-conjugate. By Propositions~\ref{prop:all} and~\ref{prop:small}, $n_3(X_3)$ is integral and congruent to one modulo $180$. The weight is $42$, so Lemma~\ref{recog} gives $X_3=-A_3$. As before this is a generator, now on the positive line. Since $\zeta_\Q(-1)=-1/12$ and $L_3(-1)=0$, we get
\[
 \zeta_C'(-1)=-L'_3(-1)/12=D(X_3)/(12\pi).
\]
This proves Theorem~\ref{mb}. No statement about the index of a cubic regulator has been assumed.
\end{proof}

\section{The integral basis and consequences}\label{sec:basis}
\begin{proof}[Proof of Corollary~\ref{mc}]
Both $Y^{(m)}$ have weight at most $56$. Applying Lemma~\ref{recog} to the two remaining residues yields
\[
 (1+\sigma)Y=X_3,\qquad (1-\sigma)Y=-X_6 .
\]
Thus $2Y=X_3-X_6$ and $2\sigma Y=X_3+X_6$. The equality $2\Gamma=A_3+A_6$ gives $\Gamma=-\sigma Y$ on the free lattice.

The map $1-\sigma$ induces an injection
\[
 \Lambda_E/(\Lambda_E^++\Lambda_E^-)\hookrightarrow
                   \Lambda_E^-/2\Lambda_E^- .
\]
Indeed, if $(1-\sigma)b=2z$ with $z$ anti-invariant, then $b-z$ is invariant. For each $m$, Proposition~\ref{prop:all} gives
$B_0=n_m(B_0)X_m$ with integral coefficient for every
$B_0\in\Lambda_E^{\epsilon_m}$, since $A_m=-X_m$.
Thus $\Lambda_E^+=\Z X_3$ and $\Lambda_E^-=\Z X_6$.
Both subgroups are saturated as kernels of $1\mp\sigma$ on a
free lattice, so their generators are primitive in $\Lambda_E$.
The target of the injection has order two, and $Y$ maps to the
nonzero class of $-X_6$. The index is therefore two. The span of $Y,\sigma Y$ contains both eigenlattices and represents both cosets. This proves the basis assertion. Restriction on free groups from $C$ is injective by transfer and contains $X_3$ in its image. The formula for the trace of $Y$ proves surjectivity of transfer. These maps may be transported from $K_3$ using Suslin's sequence modulo torsion. The two-periodic Tate complex for the resulting regular module is exact.

The product $\zeta_E=\zeta_C L_{E/C}$ has two simple vanishing factors at $-1$. The leading term is
\[
 \frac{D(X_3)}{12\pi}\frac{2D(X_6)}{5\pi}
 =\frac{D(X_3)D(X_6)}{30\pi^2}.
\]
This completes Corollary~\ref{mc}.
\end{proof}

\begin{remark}[Why all integral classes are needed]
In the abstract lattice $\Z e_+\oplus\Z e_-$ with
$\sigma e_\pm=\pm e_\pm$, put $Y=e_+-e_-$,
$X_3=2e_+$, $X_6=2e_-$ and $A_m=-X_m$.
Then $(1+\sigma)Y=X_3$, $(1-\sigma)Y=-X_6$ and
$n_m(X_m)=1$. Yet $n_3(e_+)=n_6(e_-)=1/2$.
Neither $X_m$ is primitive, and the sum of the two eigenlattices
has index one. This illustrates the role of the universal
quantifier in Proposition~\ref{prop:all}.
\end{remark}

The two Bloch coordinates of the basis have absolute determinant $D(X_3)D(X_6)$, since both values are positive by Lemma~\ref{lem:arb}. Consequently the leading term divided by the covolume in coordinates $D/(2\pi)$ equals $2/15$. To interpret this equality in any other integral $K$-theory normalization requires a comparison of integral lattices. The one-sided inclusion used here is sufficient for all the preceding results.

\begin{corollary}[Mahler measure contribution]
The sum of the cubic and sextic contributions in \cite[Thm.~7.3]{M} equals
\[
 \frac{32}{7}\zeta'_C(-1)+\frac{20}{21}L'_{E/C}(-1,\chi_{E/C})
 =\frac{8}{21\pi}(D(X_3)+D(T_v))
 =-\frac{16}{21\pi}D(\Gamma).
\]
\end{corollary}
\begin{proof}
Use Theorems~\ref{ma} and~\ref{mb}, $D(T_v)=D(X_6)$ and
$2\Gamma=-X_3-X_6$. In particular the sextic contribution alone
is $8D(T_v)/(21\pi)=8D(\Xi_E)/(7\pi)$.
\end{proof}

\section{Independent checks and a denominator criterion}\label{sec:independent}

This section gives a way to test the four coordinates without
Proposition~\ref{prop:all}. We first compute the four real ratios
without using a comparison between motivic realizations. We then
record precisely which additional inputs turn an approximation
into an equality. The proof in Section~\ref{sec:conclude} uses only
the coarse estimate of Section~\ref{sec:real}.

\subsection{Four quadratic forms}
For $Ac-b^2=35$ and $A,c>0$ put
\[
 Z_{A,b,c}(s)=\sum_{(h,l)\in\Z^2\setminus\{(0,0)\}}
                 (Ah^2+2bhl+cl^2)^{-s}.
\]
Write $Z_{[A]}$ for the four series corresponding to the triples
$(1,0,35)$, $(3,1,12)$, $(4,1,9)$ and $(5,0,7)$ in that order.
The brackets distinguish the series from the symbol chains in
Section~\ref{sec:geometry}.

\begin{lemma}\label{lem:forms}
For $\Re s>1$ one has
\[
  2L_m(s)= Z_{[1]}(s)-Z_{[4]}(s)
            +\epsilon_m\big(Z_{[5]}(s)-Z_{[3]}(s)\big),
            \qquad m=3,6 .
\]
\end{lemma}
\begin{proof}
Use first the four odd leading coefficients $A=1,3,9,5$
with $b=0,1,1,0$ in that order. Write
$I_A=(A,b+\rho)$ in $\OO_k$ and
$P_A=\Z A+\Z(b+\rho)$. These ideals have norm $A$.
Indeed $I_1=\OO_k$, $I_3=(3,\tau)$,
$I_9=(\tau)=I_3^2$ and $I_5=(5,\rho)$.
The identity $\tau^2-\tau+9=0$ gives the assertion at three.
We have $I_5^2=(5)$. Neither $I_3$ nor $I_5$ is principal,
since $u^2+uv+9v^2$ represents neither 3 nor 5 over $\Z$.
The ray class of $I_9$ has order three, since $\tau$ generates
$(\OO_k/2)^\times$ modulo two and both global units reduce to one.
Thus the classes of $I_1,I_3,I_9,I_5$ have orders $1,6,3,2$.

Now $[I_A:P_A]=2$ by the determinant of the displayed basis.
The image of $P_A$ in $I_A/2I_A=\OO_k/2$ is the line $\{0,1\}$.
For $\lambda=Ah+(b+\rho)l$ the norm divided by $A$ is the
quadratic form in the sum. The terms with $\lambda\notin 2I_A$
therefore count twice the partial zeta function for the inverse ray
class of $I_A$, by sending $\lambda$ to $(\lambda)I_A^{-1}$.
Conversely a ray generator of the principal product with $I_A$
has residue one, hence belongs to $P_A$. The terms with
$\lambda\in 2I_A$ give $2\cdot4^{-s}$ times the ordinary partial zeta
function for the inverse ideal class. These latter terms cancel
for the pairs $(1,9)$ and $(5,3)$, since the ordinary class number
is two. The inverse ray classes have equal partial zeta functions
by conjugation. The sums of the two character weights on the classes of
order three and six are $-1$ and $-\epsilon_m$, respectively.
The order-two class has weight $\epsilon_m$. Apply the Artin
identification of Lemma~\ref{lem:arb} and interchange the two
variables in the form with leading coefficient nine.
\end{proof}

\subsection{An interval calculation}
Set $y=\sqrt{35}/A$, $h_0=2\pi y$, $q=\exp(-h_0)$,
$\sigma_{-3}(n)=\sum_{d\mid n}d^{-3}$. Then
\begin{align*}
 A^2 Z_{A,b,c}(2)&=2\zeta(4)+\pi y^{-3}\big(\zeta(3)+2S\big),\\
 S&=\sum_{n\ge1}\sigma_{-3}(n)(1+h_0n)
              \cos(2\pi nb/A)q^n .
\end{align*}
Indeed the terms with $l=0$ give $2\zeta(4)$. For the others,
differentiate the Fourier transform of $(x^2+w^2)^{-1}$
with respect to $w>0$ and divide by $-2w$. The transform of
$(x^2+w^2)^{-2}$ at an integer $j$ is
$\pi(1+2\pi w|j|)e^{-2\pi w|j|}/(2w^3)$.
Poisson summation with $w=y|l|$ and shift $bl/A$ gives the formula
on collecting $|jl|=n$. All sums converge absolutely.

For all four reduced forms $q<2^{-10}$ and $h_0<40$.
Since $\sigma_{-3}(n)<2$, the absolute tail of $2S$ after term $N_0$
is at most
\[
 4\sum_{n>N_0}(1+40n)2^{-10n}
       \le 8(41+40N_0)\,2^{-10(N_0+1)}.
\]
Let $H_m=35\sqrt{35}\,L_m(2)/\pi^2$.
The following are decimal approximations for orientation.
\begin{center}
\begin{tabular}{ccc}
\toprule
$m$ & $L_m(2)$ & $H_m$\\
\midrule
3 & $0.92897355782148375646$ & $19.48972330997702202521$\\
6 & $1.04566907965575881845$ & $21.93797752874829124156$\\
\bottomrule
\end{tabular}
\end{center}
\begin{proposition}[Finite interval certificate]\label{prop:epstein}
For $(B_0,m,\delta)$ in the list
\[
 (X_3,3,1),\quad (X_6,6,1),\quad
 (Y^{(3)},3,1),\quad (Y^{(6)},6,-1)
\]
we have $\left|D(B_0)/H_m-\delta\right|<10^{-5000}$.
\end{proposition}
\begin{proof}
The accompanying program \texttt{epstein.py} uses real and complex
ball arithmetic with $N_0=1750$ and precision 18200 bits. It adds
the preceding rigorous tail to $2S$. The input $a$ is obtained
by isolating the real root $v$ of $v^3+2v-2=0$ between consecutive
dyadic numbers and taking $(-v+i\sqrt{3v^2+8})/2$. The computation
uses the short expressions of Section~\ref{sec:intro} and the eighteen
rows of Lemma~\ref{lem:cycles} for $Y$ and its conjugate. For a real
argument it assigns zero to $D$. Otherwise it checks that the
imaginary interval excludes zero before evaluating the principal
dilogarithm. It tests each strict inequality on the full ball. The
auxiliary ratio $-3H_6/D(X_6)$ differs from $-3$ by less than
$10^{-5000}$ as well. For a separate arithmetic check, the first $100\,000$
coefficients of each of the two series in Lemma~\ref{lem:forms}
agree with the coefficients obtained from the Euler polynomials.
The interval computation is independent of this finite comparison.
\end{proof}

\hd{A separate check of the sextic value}
The program \texttt{checks/interval.py} with argument $6000$
uses the four forms above and the three-term representative
$T_v$ of Lemma~\ref{lem:smallcycle}. With 20,092 bits of working
precision and 2,014 terms for each form it gives
\[
 \left|D(T_v)/H_6-1\right|<10^{-6000}.
\]
This tests the sign and scale of the direct proof independently
of the 3,506-row certificate. No numerical bound is needed in
the proof of Theorem~\ref{ma}.

\subsection{Additional local tests}\label{sec:morelocal}
We use the comparison of Section~\ref{sec:geometry}, the torsion
and parity results of Section~\ref{sec:finite}, and the same model
of $M$. No assertion about a primitive moment is used here.
Put $U_m^*=Z+\epsilon_m sZ$, so $Y_m=2U_m^*$.
The certificate \texttt{angleZ.json} permits the use of $U_m^*$
itself in the integral Bloch group. Here are the details.

For the 136 distinct terms of $Z$ collect the 256 distinct factors
$f_i$ occurring as $z$ or $1-z$. The certificate gives
212 verified identities $\prod_j f_j^{A_{ij}}=(-1)^{w_i}$,
with 181 positive signs. Present an auxiliary abelian group by these
relations on formal generators $e_j$ and a generator $\varepsilon$
of order two representing $-1$. There is a homomorphism to $M^\times$.
The verified identity $U A^t=(I_{212},0)^t$ with $U$ unimodular gives
the coordinate matrix
\[
 P=U^t\begin{pmatrix} w&0_{212\times44}\\0_{44\times1}&I_{44}\end{pmatrix}.
\]
Here the first column is read modulo two. For $B_{ij}$ the total
coefficient of $[z]$ with $(z,1-z)=(f_i,f_j)$, put $C=P^tBP$,
with indices starting at zero. The verifiers check that $C_{ij}=C_{ji}$
for positive distinct indices, that every $C_{ii}$ is even and that
$C_{0j}-C_{j0}$ is even. These conditions kill all components of the
signed tensor, including the diagonals. Thus $\delta Z=0$ integrally.
No claim of completeness of the multiplicative relations is needed.

For $n_m(B_0)=b/d$ the comparison now gives
$2d\,\res B_0=-bU_m^*$ modulo torsion. Direct evaluation by the
three maps of Lemma~\ref{lem:tors} gives the following table.
\begin{center}
\begin{tabular}{r|rrr|rrr}
\toprule
Modulus & $U_3^*$ & $X_3$ & $Y^{(3)}$ & $U_6^*$ & $X_6$ & $Y^{(6)}$\\
\midrule
32 & 28 & 2 & 2 & 28 & 18 & 14\\
9 & 4 & 7 & 7 & 7 & 1 & 8\\
5 & 1 & 2 & 2 & 2 & 4 & 1\\
\bottomrule
\end{tabular}
\end{center}
The denominator is prime to $30$ by Proposition~\ref{prop:small}.
In the first row twice the image of $B_0$ is $4\delta$ modulo $32$,
so $\delta\equiv-7n_m(B_0)\pmod8$. The other two rows give the same
sign modulo $9$ and $5$. The combined modulus is $360$.

For each prime $11\le p\le97$ choose the prime $q$ in the next table.
In each case $p\parallel q+1$. For $x\in\FF_q\setminus\{0,1\}$ let
$w\in\FF_q$ satisfy $w^p=x$, and let $\zeta$ have order $p$ in
$\FF_{q^2}^\times$. Evaluate the multiplicative version of
\cite[\S5.2, Prop.~5.5]{CGZlocal},
\[
 \Phi(x)=\left(\prod_{j=1}^{p-1}(1-w\zeta^j)^j\right)^{(q^2-1)/p}.
\]
Indeed $p\nmid q-1$, so $w$ is unique and the roots are $w\zeta^j$.
The last power identifies the target modulo $p$th powers with
$\mu_p$ up to an automorphism. The five-term identity follows from
the cited formula. Send exceptional residues to the identity and
use the reduction argument of Section~\ref{sec:finite}. At $p\ge11$
the real cyclotomic subfield of conductor $p$ cannot lie in $M$,
which is unramified at $p$ by Section~\ref{sec:geofield}.
The odd torsion description used in that section therefore excludes
$p$-torsion. Thus this test descends through torsion.

\begin{center}\small
\begin{tabular}{rr@{\qquad}rr@{\qquad}rr}
\toprule
$p$ & $q$ & $p$ & $q$ & $p$ & $q$\\\midrule
11&2969&31&63611&61&148229\\
13&10061&37&159839&67&48239\\
17&15299&41&173429&71&70289\\
19&63611&43&10061&73&654371\\
23&125441&47&4229&79&136511\\
29&133109&53&31481&83&560249\\
59&157411&89&297971&97&151901\\
\bottomrule
\end{tabular}
\end{center}
For every pair there are twelve choices of $(a,r,t)$ and nine
extensions for the two auxiliary cubic roots. The program
\texttt{four\_places.py} checks that the resulting chains agree
over the nine extensions. It checks $\Phi(Y_m)\Phi(X_m)^4=1$
for both $m$, $\Phi(Y^{(3)})=\Phi(X_3)$ and
$\Phi(Y^{(6)})=\Phi(X_6)^{-1}$. The image of each $Y_m$ is
nontrivial for at least eight choices of $(a,r,t)$. Only $Y_6$
at $31,47$ and $Y_3$ at $37$ have fewer than twelve.
Choosing a nontrivial image for each pair, the equality
$4d\,\res B_0=-bY_m$ excludes $p\mid d$, and comparison gives
$b/d\equiv\delta\pmod p$.

\subsection{A seventh-power test at split residue places}\label{sec:sevenCGZ}

Here we give a separate test for the denominator at seven. It
requires the geometric identification \eqref{eq:geoY}, but neither
the elliptic-unit calculation nor either realization of $W_8$.
The test for $p\mid q+1$ used above is unsuitable: a split place
of $M$ of prime residue size $q\ne7$ contains $\sqrt{-7}$ in its residue
field, so $q\equiv-1\bmod7$ is impossible. Instead we use a place
with $7\parallel q-1$ and compare two cyclotomic conjugates.

Write $K=M(\zeta)$ for a primitive seventh root $\zeta$.
We have $\mu(M)=\{\pm1\}$, and $M$ contains $\sqrt{-7}$ but
does not contain $\zeta$, by Section~\ref{sec:geofield}.
Hence $\Gal(K/M)$ has order three, acting by $j=1,2,4$ on $\zeta$.
The same ramification argument excludes $\Q(\zeta)^+$ from $M$,
so the odd torsion description used in Section~\ref{sec:finite}
gives $B(M)[7]=0$. Consider a chain $C=\sum_i c_i[z_i]$
at a place with residue field $\FF_q$ where all $z_i,1-z_i$ are
units. A bar denotes reduction at a fixed extension of the place.
Choose $x_i^7=z_i,\ y_i^7=1-z_i$. Put
\[
 D_\xi(X)=\prod_{k=1}^6(1-\xi^k X)^k,\qquad
 h_\xi(a;x,y)=\frac{\prod_{k=0}^{a-1}(1-\xi^kx)}{y^a}.
\]
The second expression is periodic in $a$ modulo seven.
All its factors are units at the chosen place.

\begin{lemma}[Comparison of two residue values]\label{lem:CGZseven}
Suppose all $z_i,1-z_i$ are represented in a finitely generated
abelian group of the form $\{\pm1\}\times\Z^r$ mapping to $M^\times$,
and that $\sum_i c_i z_i\wedge(1-z_i)=0$ on its free part.
In the following computation choose seventh roots multiplicatively
on this presentation after reduction, taking $-1$ to $-1$.
For $j=1,2,4$ write $\xi=\bar\zeta^j$ and define $a_{ij},b_{ij}$
modulo seven by
\[
 \bar x_i^{q-1}=\xi^{a_{ij}},\qquad \bar y_i^{q-1}=\xi^{b_{ij}}.
\]
Set
\[
 E_j(C)=\prod_i\left(
  D_\xi(\bar x_i)^{(q-1)/7}
  h_\xi(a_{ij};\bar x_i,\bar y_i)^{-1}
  \xi^{a_{ij}b_{ij}/2}
 \right)^{c_i}.
\]
Here $1/2=4$ in the exponent modulo seven.
Each value belongs to $\mu_7$. If $C$ is an integral cycle representing zero in
$\Lambda_M/7\Lambda_M$, then $E_1(C)=E_2(C)=E_4(C)$.
\end{lemma}

\begin{proof}
Put $\mathcal H=K(\sqrt[7]{M^\times})$. The cyclic dilogarithm
construction of \cite[Lemma~2.4, Prop.~2.5 and Thm.~2.11]{CGZlocal}
implies that if the chain is zero modulo seven and torsion, then
\[
   \prod_i D_\zeta(x_i)^{c_i}=S^7,\qquad S\in\mathcal H^\times .
\]
Indeed the signed convention maps to the exterior-square
convention, the five-term relations map to seventh powers,
$D_\zeta(1)$ is a seventh power, and the torsion of $B(M)$ has
order prime to seven. This implication also applies to a sum of
chains given by separate presentations, using their direct sum
on the free parts. No injectivity theorem for a Chern class or a
cyclotomic regulator is needed.

Work in a finite Galois extension of $M$ containing $S$ and
the seventh roots of all the generators of the multiplicative
presentation in use, including those for the complements.
Over $K$ take their Kummer compositum. We may restrict the
presentation to the subgroup generated by the arguments and
their complements, which are units at the chosen place. Choose $g$ lifting $\zeta\mapsto\zeta^j$. On each set of
seventh roots of an element of $M^\times$, $g$ acts by an affine
permutation of slope $j$ on $\FF_7$. For $j=2,4$ there is exactly
one fixed root. Taking these on the presentation gives compatible
multiplicative roots. The groups over $K$ have exponent dividing
seven and $g\sigma g^{-1}=\sigma^j$ on them, by evaluation on
radicals. Choose $\sigma$ in the decomposition group over $K$
lifting arithmetic Frobenius. The residue field of $K$ here is
$\FF_q$. Even if the larger extension is ramified, $\sigma$ acts
on integral residues by the $q$-power map.

For $\sigma x_i=\zeta^{a_i}x_i$ and
$\sigma y_i=\zeta^{b_i}y_i$ put
\[
 H_i(\sigma)=h_\zeta(a_i;x_i,y_i)\,\zeta^{-a_i b_i/2}.
\]
The elementary identity
$D_\zeta(\zeta^a x)/D_\zeta(x)=h_\zeta(a;x,y)^7$
shows both that the displayed residue factors have seventh power
one and that
\[
 \epsilon(\sigma)=
 \frac{\sigma S/S}{\prod_i H_i(\sigma)^{c_i}}\in\mu_7 .
\]
For every positive integer $l$,
$H_i(\sigma^l)=\prod_{h=0}^{l-1}\sigma^h H_i(\sigma)$.
Indeed concatenating the products in the numerators contributes
the interval of length $la_i$, and the $y_i$ denominators give
$\zeta^{-\binom l2a_i b_i}$. Together with the $l$ half terms
this is $\zeta^{-l^2a_ib_i/2}$. Consequently
$\epsilon(\sigma^l)=\epsilon(\sigma)^l$.
Take $l=j^{-1}\bmod7$. Apply $g$ to this last comparison for
$\sigma^l$ and use $g\sigma^l=\sigma g$ and the fixed roots.
Its reduction is precisely $E_j(C)$, since $gS$ is a local unit.
It equals the reduction of $\epsilon(\sigma)^{jl}=\epsilon(\sigma)$,
which is $E_1(C)$.

Finally changing the chosen roots by $\xi^{u_i},\xi^{v_i}$ changes
the $i$-th factor before raising to $c_i$ by
$\xi^{a_{ij}v_i-b_{ij}u_i}$. This follows by shifting the two
products in $D_\xi$ and $h_\xi$. Both pairs of exponents come
from linear functions on the prescribed free part. The weighted
exponent sum is zero by the exterior-square hypothesis. Thus the
local computation gives the same values as the fixed-root choice.
\end{proof}

Define $\ell(C)\in\FF_7$ by $E_4(C)/E_1(C)=\bar\zeta^{\ell(C)}$.
This notation is used only on the indicated good chains.
The formula is multiplicative before taking the exponent.
For $Z$ use the 44 free coordinates above, and transport them by
$s$ for $sZ$. For the short cycles use the exponent tables of
Section~\ref{sec:short}. For $X_3$ use
$1+a^5=(1-a)(1+a)^3$. The exterior-square test is performed on
each presentation. In the following table the last six entries in
each row are the values of $\ell$.
\begin{center}\small
\begin{tabular}{rr|rrr|rrr}
\toprule
$q$ & $\bar\zeta$ & $Y_6$ & $X_6$ & $Y^{(6)}$ &
$Y_3$ & $X_3$ & $Y^{(3)}$\\\midrule
2969 & 2946 &4&6&1&0&0&0\\
4229 & 3476 &3&1&6&2&3&3\\
6679 & 2422 &5&4&3&2&3&3\\
\bottomrule
\end{tabular}
\end{center}
For reproducibility the images of $(a,r,t,A,B)$ in these rows are
$(47,109,446,224,165)$, $(553,1227,578,148,413)$ and
$(766,2199,3204,3252,4070)$, respectively. Here $A,B$ denote the
shifted cubic pole coordinates of the supplement. For example, in
the first row the exponents for $(E_1,E_2,E_4)$ are $(1,4,2)$ on
$Z$ and $(6,3,5)$ on $sZ$. They give $(4,2,1)$ on $Y_6$ and
$1-4=4\bmod7$. The first row does not test the cubic denominator.

\begin{proposition}\label{prop:independent-seven}
The coordinates on both lattices are integral at seven, using
\eqref{eq:geoY} and the preceding finite computations. The four
coordinates in Proposition~\ref{prop:epstein} are congruent to
their prescribed signs modulo seven.
\end{proposition}
\begin{proof}
Write $n_m(B_0)=b/d$ in lowest terms. If $7\mid d$, the equality
$4d\,\res B_0=-bY_m$ in $\Lambda_M$ implies $Y_m\in7\Lambda_M$.
This contradicts Lemma~\ref{lem:CGZseven}, using the second row
for either order. This step does not specialize an arbitrary $B_0$.
For the four good cycles apply the lemma to
$4d\,\res B_0+bY_m$. The nonzero entries and the signs in the
table give $b\equiv\delta d\bmod7$.
\end{proof}

\subsection{Extension of the finite range}\label{sec:997}
For each of the 164 primes $11\le p\le997$ the supplement
\texttt{check997.py} repeats the multiplicative calculation of
Section~\ref{sec:morelocal} with one prime $q$ satisfying
$p\parallel q+1$. The table of pairs is in the script and in
\texttt{p997.json}. We use $q=654371$ for $p=73$.
There are 1968 base places and 17712 extensions. The four
comparisons hold at all base places and the two images of $Y_m$
are each nontrivial at eight or more base places for each $p$.
The same denominator argument now proves integrality through
997 on both lattices, independently of Sections~\ref{sec:character}--\ref{sec:large}.
For the four displayed cycles it gives the congruence with
$\delta$ modulo
\[
 M_* = 7\cdot360\!\!\prod_{\substack{11\le p\le997\\p\ {\rm prime}}}\!\!p.
\]
The table of auxiliary primes was suggested by an independent
computational check using Claude. We verified all four coordinates
by the cyclic formula and checked the exceptional cubic choice separately.

\hd{Direct check of the sextic specializations}
One can check the nonvanishing independently of the translated
chains of degree $108$. For each $(p,q)$ in the table of auxiliary
primes, the program \texttt{checks/direct\_f.py} finds
$q=A^2+35B^2$ with $A+B$ odd and $A\pm B$ each a sign modulo nine.
Thus both primes over $q$ split in $M$. On the two marked models
it factors the fibre polynomials above $P$ and $Q$ for
$T_\tau,T_{\bar\tau}$ and checks the multiplicities $1,2,2,2,2$.
Using just the resulting three divisor lists it finds a place
for which
\[
 y=\Phi(\mathcal S-s\mathcal S)\ne1,\qquad
 y\Phi(X_6)^4=1.
\]
Here $\Phi$ is applied to the integral symbol expressions with
multiplicative notation in the target. Since
$8d\,\res X_6=-2b(\mathcal S-s\mathcal S)$ modulo torsion,
we get $y^{2(b-d)}=1$. The order of $y$ is the odd prime $p$,
hence $p\mid b-d$ and $p\nmid d$. This check uses one place per
prime and the analytic identification above.

\subsection{How much denominator control suffices?}
Let
\[
 M_0=360\!\!\prod_{\substack{11\le p\le97\\p\ {\rm prime}}}\!\!p
     =3952402223906603013862460823997296120.
\]
The new modulus $M_*$ is a multiple of this earlier $M_0$.
Under the preceding local inputs, and with $D(A_m)=-H_m$ as in
Lemma~\ref{lem:arb}, the four rational coordinates above satisfy
\[
 n_m(B_0)=\delta\qquad\text{or}\qquad d>M_*\,10^{5000}>2.35\cdot10^{5416}.
\]
Indeed $M_*\mid b-\delta d$, and a nonzero such integer has absolute
value at least $M_*$. Apply Proposition~\ref{prop:epstein}.
This is a lower bound for a hypothetical exceptional denominator.

For clarity, the following weaker substitute for primitivity would
also suffice for these four identities. For each prime outside the
divisors of $M_*$, take a discrete valuation ring above $p$, with
valuation $v(p)=e_p$, and a free rank-one module generated by $v_0$.
Suppose the comparison has the form
$\beta_p x_p=-n_m(B_0)\eta_p J_p$ on its rationalization, where
$x_p$ is integral, $J_p=j_p v_0$ and $\beta_p,\eta_p,j_p$ are nonzero.
Then
\[
 v_p(d)\le b_p^*=\max\left(0,\left\lfloor
 \frac{v(\eta_p)+v(j_p)-v(\beta_p)}{e_p}\right\rfloor\right).
\]
This follows by taking valuations in the displayed comparison.
If the $b_p^*$ have finite support and $\prod p^{b_p^*}\le
M_*\,10^{5000}$, the exceptional alternative is impossible.
The comparison and this upper bound are hypotheses of the
criterion. The argument for the entire lattice uses the stronger
conclusion of Proposition~\ref{prop:all}.

To see why these finite bounds alone cannot prove the identity,
let $t$ be a positive integer and put $d=M_*t+1$ and $b=d+M_*$.
Then $\gcd(b,d)=1$ and $b\equiv d\pmod{M_*}$, but
$0<b/d-1<1/t$. With $t=10^{6000}$ even a bound of that
precision cannot rule out this nonintegral rational number.
This example concerns the sufficiency of the tests alone.

\section{Code and reproducibility}\label{sec:code}
\hd{Verification files}
The verification package for this paper is distributed separately
on Zenodo at \url{https://doi.org/10.5281/zenodo.25683263}. It includes a copy of \texttt{main.tex} at the top level
as input for the checks. All paths below are relative to its
\texttt{anc/} directory unless a different working directory is
specified. Keep this layout when running the programs, since several
checks read the signed coefficient arrays from \texttt{main.tex}.
The file \texttt{README.txt} lists dependencies and commands.
For the direct argument and the torsion correction run
\texttt{python3 -B verify\_direct.py} from \texttt{anc/}.

\hd{Direct proof of Conjecture F}
The directory \texttt{five} contains all data needed for the
finite part of Section~\ref{sec:real}. Use Python 3.10 or later
with assertions enabled. From that directory run \texttt{sh run.sh}.
The four stages check the two divisor lists, the analytic coordinates,
\eqref{eq:640} and \eqref{eq:1158}. The programs require only the
standard library. The optional command \texttt{python3 mutations.py}
tests five deliberate corruptions, including a swap between two
distinct roots of the same polynomial. Detection of a corrupted
input is a diagnostic and plays no role in the proof.

\hd{Integral and auxiliary checks}
For Proposition~\ref{prop:torsionfive} run
\texttt{python3 src/verify\_E.py} in \texttt{section13}.
To check the witnesses of Appendix~\ref{sec:tame}
run \texttt{python3 verify.py witnesses.json} followed by
\texttt{python3 extra.py} and \texttt{python3 crosschecks.py}
in \texttt{auditI}. The next group of checks uses \texttt{section13}.
The additional interval check in Section~\ref{sec:independent}
is reproduced by \texttt{python3 epstein.py 1750 18200 5000}
using \texttt{python-flint} 0.9.0. The comparison program
\texttt{coefficients.py} checks the first $100\,000$ coefficients
of each quadratic-form series against the Euler recursion.
For the supplementary local tests use \texttt{src/verify\_Z.py},
\texttt{src/second\_Z.py}, \texttt{src/half360.py} and
\texttt{src/four\_places.py} with the coefficient tables
read directly from Section~\ref{sec:short} of this version. The finite computations do not check the general
comparison of the two realization maps.
From \texttt{section13} run \texttt{python3 src/check997.py},
\texttt{python3 src/seven\_cgz.py} and
\texttt{python3 seven\_plain.py} in that order.
The second verifier reconstructs the formal presentation, its
reductions and the residue expressions. The third uses the exported
data, a different defining polynomial for the residue extension
and ordinary integer operations. It checks the arithmetic on those
data independently of the finite-field library.

The following paths are relative to \texttt{supplement57}, the
original arithmetic supplement. Its driver is \texttt{replay.py}. It runs the exact tests in temporary copies with assertions enabled. The option \texttt{--full} adds redundant tests, interval enclosures and separate graph and Coleman calculations. None of the additional numerical comparisons is needed to recognize an integer in Lemma~\ref{recog}. For the proof the following computations are relevant.

\begin{itemize}
\item \texttt{checks/joint.py} checks the field model, the signed boundaries, both divisor evaluations, the two tables and the four character projections at $4019$. Each table can be replaced by any table producing the listed results and passing the tests.
\item The program \texttt{checks/altcheck.py} uses the three divisor
lists of Appendix~\ref{sec:altgeo}. To check the level and character
conventions separately, run the scripts \texttt{tests/check\_klz.py}
and \texttt{checks/ray\_sums.py}.
\item \texttt{tame/coverage20.py} verifies the arithmetic in Appendix~\ref{sec:tame}. The cubic inputs are checked in \texttt{tests/ordinary.py}. The alternate longer computation uses \texttt{coverage.py}, \texttt{signed94.py} and \texttt{pari94.py}.
\end{itemize}
The exhaustive five-term checks on a CPU over $(x,y)$ and on a GPU over $(u,v)$ agreed on all $241\,882\,944$ pairs. For the latter one recovers $x=(1-v)/(1-uv)$ and $y=ux$, excluding $0,1$ for each input and $uv=1$. These conditions are precisely the image of $x,y\ne0,1$ with $x\ne y$. Changing the six entries of the orbit of $3$ by signed increments of two preserves the symmetries and parity and produces $10\,260$ failures at $359$ and $466\,020$ at $15551$. The CPU verification suffices to reproduce the certificates. Calculations in finite fields test the explicit inputs, and the cohomological comparisons are proved separately.

In \texttt{section13/src}, the program \texttt{ram7\_miller.py}
evaluates the Miller functions at $4019$ independently.
The script \texttt{check\_primitive.py} checks the derivatives exactly. Additional GPU tests of the determinant
weight use both CM lattices and every lift modulo $p^2$ for the twelve
primes from $7$ through $47$, with six powers of two for the auxiliary
level. All $182\,021\,904$ tuples passed. Substituting two for four
gave $181\,812\,480$ failures. These checks concern finite weights only.

\hd{Formal checks of the arithmetic implication}
The Lean development concerns Section~\ref{sec:secondproof}.
It has no role in the five-term proof.
This separate calculation used the Lean standard library.
The Zenodo package contains the numerical and algebraic certificates.
The optional Lean development is outside this distribution.
The theorem \texttt{CM35.v63\_from\_realizations} has conclusion
$d=b=1$ for a positive reduced denominator and the indicated
realization, unit, specialization and size data. The construction
\texttt{CM35.FirstLevel.build} supplies the residual record used
by the arithmetic argument. Its proof uses the two unscaled
identities for the raw moment and the graph, the Kummer trace at the
reduced conductor and the injectivity of the full regulator.
The input records describe abstract maps with the properties
proved in the mathematical argument. They are not Lean definitions
of the motivic or \'etale cohomology of these fields. In particular
the external comparison theorems, the geometric origin of the
finite lists and the analytic estimates remain outside the formal
proof. The kernel checks the sums of the lists and the consequences
of the stated input identities. It does not certify the whole of
Theorem~\ref{ma}.

For a separate weight check the code \texttt{checks/residual\_gpu.py}
runs over all $50\,363\,422$ pairs of parameters for the $166$
primes from seven through $1009$. The half-determinant agrees
with four times the norm and the raw weight equals eight times
the half-determinant. Replacing four by two fails on all
$50\,285\,606$ unit parameters. These are finite tests of scalar
identities. They do not imply primitivity of a Kummer class.

\section*{Contributions and computational assistance}
The first author proposed Conjecture F in \cite{M} and contributed
the geometric construction, the determinant approach and the
five-term proof via the two triples of isogenies. The second author
contributed the signed lattice calculations, the comparison on the
graph and the finite checks. The direct proof incorporates the first
author's unpublished note \emph{A five-term proof of the regulator
identity at discriminant $-35$} (25 December 2026) and its certificates.
The three-symbol data trace back to the first author's CM35
calculations (v19) and were included in the earlier computational
supplement. The coordinate verification here uses an independent
implementation with dyadic intervals. We include the arguments and data needed
for verification here.

The first author used ChatGPT in developing and checking the
arguments. The second author used ChatGPT and Codex for mathematical
review, writing, programming and verification. ChatGPT with Codex
also assisted in the final source review, editing and packaging of
the computational checks. The authors are responsible for the manuscript. The full proofs have not been
formalized.

\appendix

\section{The full tame kernel in the sextic field}\label{sec:tame}

We compute the group required in the character argument independently of
any special value formula. For a finite set $S$ of finite primes of $E$,
write $U_S=\OO_{E,S}^{\times}$ and let $J_S\subset K_2(E)$ be generated by
symbols on pairs of elements of $U_S$. For $P$ finite write
$q_P=\#k_P$. Put $S_m=\{P:q_P\le m\}$, $J_m=J_{S_m}$ and
$\Nc x=|N_{E/\Q}(x)|$. The letters $u,v,w,\theta$ below are local to this
calculation.

\begin{proposition}\label{prop:tame}
For every integer $m\ge1$ the real sign symbols and finite tame symbols
induce an isomorphism
\[
 J_m \xrightarrow{\ \sim\ } (\Z/2)^2\oplus
              \bigoplus_{P\in S_m} k_P^\times .
\]
In particular $K_2(\OO_E)=J_1\simeq(\Z/2)^2$ inside $K_2(E)$.
\end{proposition}

\subsection{Field and elimination criterion}
Set $\theta=a+r$, where $a^3+2a=2$ and $r^2=5$. The polynomial of
$\theta$ is
\[
 (X^3+17X-2)^2-5(3X^2+7)^2=X^6-11X^4-4X^3+79X^2-68X-241 .
\]
Use the integral generator
\[
 u=\frac{11\theta^5-340\theta^4-602\theta^3+2668\theta^2+1357\theta-11522}{13660}.
\]
Its polynomial $f=X^6-X^5-2X^4+5X^3-2X^2-X+1$ is irreducible modulo
three. Conversely $a=-2+7u^2-5u^3-u^4+2u^5$ and
$r=1+4u-4u^2+2u^4$. The field has two real and two complex places.
The discriminants of $f$ and of the field are both $\Delta=98000$,
hence $\OO_E=\Z[u]$. The real places exclude roots of unity other
than $\pm1$. PARI's \texttt{bnfcertify} certifies the class and unit
groups. The class number is one. The units are generated by
\[
 g_0=-1,\quad g_1=u,\quad
 g_2=v=1+2u-2u^2+u^4=(1+r)/2,\quad g_3=w=u+3u^2-2u^3+u^5 .
\]
The coordinate matrix of $u,v,w$ in the certified free unit basis has
determinant $\pm1$. All these tests are in \texttt{coverage20.py}.
An alternative check of the free unit index uses the centered
logarithmic parallelepiped of $g_1,g_2,g_3$. Their log matrix on
the first three places (the real places first) is invertible.
For a unit reduced into that parallelepiped one has at each place
$|z|_j\le\prod_{i=1}^3\max(|g_i|_j,|g_i|_j^{-1})^{1/2}$,
using ordinary complex absolute values. In the unimodular basis
\[
 1,\ u,\ v-1,\ w,\ -a,\ -3+5u^2-3u^3-u^4+u^5
\]
the inverse real embedding matrix then gives strict coefficient
bounds $(4,3,3,3,3,3)$. Testing norm and centered log coordinates
leaves only $\pm1$ (supplementary check \texttt{extra.py}).

Localization identifies $K_2(\OO_E)$ with the common kernel of the
finite tame symbols in $K_2(E)$, since $K_2(k_P)=0$ at each finite
place. By Matsumoto's theorem $K_2(E)$ is the union of the $J_m$.
Order the primes by increasing norm and use the order in the PARI
decomposition to break ties. Fix $P=(\pi_P)$ of norm $q$ and take $S$
to be the primes preceding $P$. Write $\mathcal V=U_S$ and
\[
 \mathcal V_1=\langle h\in\mathcal V:1-h\in\pi_P\mathcal V\rangle
                 \subseteq\ker(\mathcal V\to k_P^\times).
\]

\textbf{Tate's test.} We use \cite[Prop.~3.4 and Lemma~3.6]{BG}.
Choose $C(z)\in\mathcal V$ lifting each $z\in k_P^\times$, with $C(1)=1$.
For a generating set $\mathcal W$ of $\mathcal V$ and a subset
$\mathcal G\subset\mathcal V$ whose residues generate $k_P^\times$, it
suffices to verify, modulo $\mathcal V_1$,
\[
 \begin{array}{rll}
  \mathrm{(T1)}& b\equiv C(\bar b)&(b\in\mathcal W),\\
  \mathrm{(T2)}& g C(z)\equiv C(\bar g z)&
                  (g\in\mathcal G,\ z\in k_P^\times).
 \end{array}
\]
Indeed each multiplier permutes the $q-1$ distinct classes of lifts.
They include $1$, so the subgroup generated by the multipliers is
contained in these classes. It has at least $q-1$ elements by reduction.
Thus the lifts form a subgroup, and (T1) makes it the whole quotient.
Consequently $\mathcal V/\mathcal V_1\simeq k_P^\times$.

Whenever this last isomorphism holds, the tame symbol induces
\[
 J_{S\cup\{P\}}/J_S\ \xrightarrow{\sim}\ k_P^\times .
\]
In fact $U_{S\cup\{P\}}=\pi_P^\Z\mathcal V$, so the quotient is
generated by $\{h,\pi_P\}$ with $h\in\mathcal V$, using
$\{\pi_P,\pi_P\}=\{-1,\pi_P\}$. For $1-h=\pi_P t$ with
$t\in\mathcal V$, the Steinberg relation gives
$\{h,\pi_P\}=-\{h,t\}$. Hence there is a surjection from
$\mathcal V/\mathcal V_1$ to the quotient, and its composition with
the tame symbol is reduction (with $\{h,\pi_P\}\mapsto\bar h$).

For two lifts $c/d,c'/d'$ of the same residue with integral entries
in $\mathcal V$, equality modulo $\mathcal V_1$ follows if $cd'-dc'$
vanishes or belongs to $\pi_P\mathcal V$. Indeed the denominator
in the difference of their ratio from one is in $\mathcal V$. The
strict inequality $\Nc(cd'-dc')<q^2$ suffices, since the nonzero
integral quotient by $\pi_P$ then has all prime divisors of norm
strictly below $q$.

\subsection{Short pairs and the generator test}
At one embedding from each complex pair, use multiplicities
$m_j=1,1,2,2$ and put
\[
 T(c)^2=\sum_jm_j|c_j|^2,\qquad
 Q(c,d)=\prod_j(|c_j|^2+|d_j|^2)^{m_j/2}.
\]
The arithmetic--geometric mean inequality gives
$Q(c,d)\le((T(c)^2+T(d)^2)/6)^3$.
The lattice of $(c,d)\in\OO_E^2$ with $c\equiv zd\bmod P$ has
covolume $\Delta q$ in dimension twelve, scaling both coordinates of
each complex embedding by $\sqrt2$.

If $\ell$ is its shortest length, Blichfeldt's estimate gives
$\ell^2\le(2/\pi)(7!)^{1/6}(\Delta q)^{1/6}$. For completeness, rescale
the minimum distance to $2$. The sum over lattice translates of
$\max(1-\|x\|^2/2,0)$ is at most one. For $k$ contributing centres the
sum of squared distances from $x$ is at least $1/k$ times the sum of
squared pairwise distances, hence at least $2(k-1)$. Integrating on a
fundamental domain gives rescaled covolume at least
$64\pi^6/5040$. Rescaling back gives the stated estimate. Thus a
nonzero pair exists with
\[
 Q(c,d)\le C_0\sqrt q,\qquad
 C_0^2=\left(\frac{2}{6\cdot3.14159265}\right)^6 7!\Delta<705 .
\]
For $q>C_0^2$ each entry has norm below $q$. If one lies in $P$,
both do, forcing the zero pair. Thus the entries are integral
$S$-units. Take these ratios for $C(z)$, with $(1,1)$ for residue one.
Cauchy--Schwarz in each embedding gives
\[
 \Nc(cd'-dc')\le Q(c,d)Q(c',d')\le C_0^2 q<q^2 .
\]
Hence all these choices agree modulo $\mathcal V_1$.

For (T1) use the global units and a generator $b$ for each preceding
prime of norm $n\le q$, including ties. They generate by taking out
the prescribed valuations. Multiplication of $b$ by a unit allows
$|b_j|=n^{1/6}\exp(l_j)$ with $l$ in the centred fundamental
parallelepiped of the logarithms of $u,v,w$. Then
\[
 \Nc(bd-c)^2\le C_0^2 q\prod_j (1+|b_j|^2)^{m_j}
       \le C_0^2 q\prod_j(q^{1/3}+e^{-2l_j})^{m_j}.
\]
The last bound uses $\sum_jm_j l_j=0$. The logarithm of the last
product is convex, so its maximum occurs at a vertex. Dividing the
product by $q^3$ gives a decreasing function of $q$, since the sum
of the six exponents of growth is at most two. At a vertex,
$e^{-2l_j}=\prod_{i=1}^3 |g_{i,j}|^{-\delta_i}$ for
$\delta_i=\pm1$. At $q=1586$, the upper bounds for
$C_0^2\prod_j(q^{1/3}+e^{-2l_j})^{m_j}/q^3$ in lexicographic order
of the signs, rounded up in units of $10^{-5}$, are
\[
 80439,\ 99929,\ 83270,\ 87491,\ 92020,\ 81567,\ 83290,\ 85194 .
\]
For each global unit generator $b$ the product
$\prod_j(1+|b_j|^2)^{m_j}$ is below $151$. These inequalities prove
(T1) for every $q\ge1586$.

\subsection{A uniform multiplier test above \texorpdfstring{$20\,000$}{20000}}
We adapt the common denominator argument of Groenewegen
\cite[Lemma~12 and Prop.~13]{G}. The useful feature is that each of the
three ratios from one triple can be compared separately with a short
pair. For $q>20\,000$ take $z,g\in k_P^\times$ and consider
\[
 \{(x,y,d)\in\OO_E^3:x\equiv zd,\ y\equiv gzd\bmod P\}.
\]
The two independent residue conditions give covolume $\Delta^{3/2}q^2$.
Put $t=18q^{2/3}$. The six-ball $T(x)^2\le6t^{1/3}$ has volume
$(6\pi)^3t/6$, and
\[
 \frac{2^6\cdot6\sqrt{\Delta}}{(6\pi)^3}<18 .
\]
Thus the product of three such balls has volume greater than
$2^{18}\Delta^{3/2}q^2$. Minkowski's convex body theorem gives a
nonzero triple. Each coordinate has norm at most $t<q$. Membership
of any one coordinate in $P$ would force all three into $P$, hence
all three to be zero. They are therefore integral $S$-units.

For any two entries of the triple, the bound on $Q$ is $8t$.
The cross determinant with a short pair for the same residue has norm
at most
\[
 8t C_0\sqrt q=144 C_0q^{7/6}<q^2,\qquad
 (144^2\cdot705)^3<20\,000^5 .
\]
It follows that $C(z),C(gz),C(g)$ agree modulo $\mathcal V_1$
with $x/d,y/d,y/x$, respectively. Since $(y/x)(x/d)=y/d$, (T2)
holds for all the multipliers $C(g)$. This finishes the infinite
part of the elimination.

\subsection{Finite tests and the last prime}
For $1586\le q\le20\,000$ try integral multipliers $g$ with
$0<\Nc g<q$. Put $H(g)=\prod_j\max(1,|g_j|)^{m_j}$. A short pair
$(c,d)$ at $z$ satisfies $Q(gc,d)\le H(g)Q(c,d)$, so
$H(g)C_0^2<q$ proves (T2) for that multiplier. For every prime
$\ell\mid q-1$ it suffices that some retained multiplier have
$(q-1)/\ell$ power different from one in the residue field.
The search uses the nonzero coefficient vectors in $[-2,2]^6$
up to sign in PARI's integral basis and the three free units
and their inverses. The test uses only the retained residues.
In particular passing to this list of candidates requires no
assumption on the residue of $-1$.

For the remaining primes above norm four, choose a primitive
residue, verify its $q-1$ distinct powers, and label every nonzero
residue by its exponent. Choose representatives $a/d$ from small
integral elements with norms below $q$, checking all residue labels
and fixing $1/1$ for the identity. For (T1) check $bd-a$ for every
earlier prime generator and every global unit generator. For a
candidate multiplier $h/k$ check
$hae-kdc$ for every pair of lifts $a/d,c/e$ with
$\overline{ha/(kd)}=\overline{c/e}$. Each difference must vanish,
pass the strict norm bound above, or factor as $P$ to exponent one
times primes in $S$. Ideal Hermite normal forms distinguish ties.
The greatest common divisor of $q-1$ and the exponents of the
successful multipliers must be one.

For reproducibility \texttt{coverage20.py} enumerates every prime
ideal in the range by factoring rational primes up to $20\,000$.
The intervals for the embeddings are obtained by enclosing the
real root $a_0$ of the cubic by bisection, using
$-a_0/2\pm i\sqrt{2+3a_0^2/4}$ for its other roots, and adjoining
both signs of $\sqrt5$. Interval evaluation in $\theta$ uses directed
rounding with denominator $10^{14}$. Floating point only orders
candidates. Of the $2277$ places, $1881$ pass the multiplier
bound, and $395$ pass the direct tests. The latter require $534\,312$ lift
checks, $84\,109$ generator checks and $1\,447\,520$ checks for the
accepted multipliers. The largest direct norm is
$11\,689$. The single remaining prime is handled as follows.

Modulo two, $f=(X^2+X+1)^3$, and $f$ is irreducible modulo three.
Thus the first prime $P$ is the unique one of norm four.
The reduction of $u$ generates $k_P^\times$. In order, the four units
\[
 h=uv,\quad -uv,\quad u/w,\quad uw/v
\]
have signed norms $N_{E/\Q}(1-h)=4,-4,4,4$, by reduction modulo $f$
and taking determinants of multiplication. Hence all belong to
$\mathcal V_1$. Their exponent rows on $-1,u,v,w$ form the matrix
\[
 \begin{pmatrix}
 0&1&1&0\\1&1&1&0\\0&1&0&-1\\0&1&-1&1
 \end{pmatrix}
\]
of absolute determinant three. The quotient of $\mathcal V$ by
these units thus has order at most three, even before imposing the
order of $-1$. Its reduction surjects onto the group of order three.
This proves $\mathcal V/\mathcal V_1\simeq k_P^\times$ also at $P$.

\subsection{Five unit equations and the real signs}
\begin{proof}[Completion of Proposition~\ref{prop:tame}]
Eliminating primes in reverse order on any finite support reduces
every everywhere-tame element to $J_1$. Conversely all symbols on
global units are everywhere tame. It remains to determine $J_1$.

Use columns $00,01,02,03,12,13,23$ for $b_{ij}=\{g_i,g_j\}$.
They generate by skew symmetry and $\{g_j,g_j\}=\{-1,g_j\}$.
Write $g^x=\prod_{i=0}^3g_i^{x_i}$. The following five rows
$(x,y)$ satisfy $g^x+g^y=1$, as one verifies by clearing negative
powers and reducing modulo $f$.
\[
 \begin{array}{rrrr|rrrr}
 x_0&x_1&x_2&x_3&y_0&y_1&y_2&y_3\\\hline
 0&1&0&0 &0&0&0&-1\\
 0&-1&1&0 &0&2&1&1\\
 1&1&1&1 &0&-1&-1&2\\
 1&-1&0&2 &0&0&2&1\\
 1&3&1&2 &1&0&-1&1
 \end{array}
\]
For example the first identity follows from $w(1-u)=1$.
The coefficients of the Steinberg row in columns $00,0j,ij$
with $0<i<j$ are $x_0y_0$, $x_0y_j-x_jy_0+x_jy_j$ and
$x_i y_j-x_j y_i$, respectively. In particular the diagonal
contribution cannot be dropped. Prepending $2b_{00}=2b_{02}=0$ gives
\[
 \begin{pmatrix}
 2&0&0&0&0&0&0\\
 0&0&2&0&0&0&0\\
 0&0&0&0&0&-1&0\\
 0&-2&1&0&-3&-1&1\\
 0&-2&-2&4&0&3&3\\
 0&0&2&3&-2&-1&-4\\
 1&-3&-3&1&-3&3&3
 \end{pmatrix}.
\]
Its determinant is $-4$ and its rank modulo two is five.
As a check on the convention, omitting the three diagonal products
$x_jy_j$ for $j>0$ in each Steinberg row changes the determinant to
$476$, introducing the spurious odd factor $119$. The correct determinant gives
$|J_1|\le4$. At each real embedding the indicator that both entries
are negative is bilinear modulo two and kills $\{x,1-x\}$. The sign
vectors of $b_{00}$ and $b_{02}$ are independent since
$v=(1+r)/2$ has opposite signs at the two real embeddings. This
identifies $J_1$ with $(\Z/2)^2$. Inductively, at each new prime
lift the last tame coordinate by the quotient isomorphism and
correct the earlier coordinates and real signs in the previous
subgroup. Injectivity follows by removing the last prime in reverse
order. This proves the asserted isomorphisms.
\end{proof}

\textbf{Independent finite check.}
The files \texttt{signed94.py}, \texttt{signed94.json} and
\texttt{pari94.py} use the eleven primes of norm at most $49$.
They append the columns $\{g_i,g_j\}$ for $0\le i<j$ for each
successive prime generator $g_j$, $4\le j\le14$, in order of norms
$4,5,19,19,25,31,31,41,41,49,49$. A total of $94$ Steinberg rows
and $12$ sign-order rows give a block triangular matrix of size
$106$. Its diagonal blocks have absolute determinants $4$ and
$q_j-1$, giving full determinant of absolute value
$1\,238\,347\,284\,480\,000$. In each residue field the four global
units have orders with least common multiple $q_j-1$.
The resulting tame image has order $309\,586\,821\,120\,000$.
This recovers the bound four on the kernel in $J_{49}$.
The separate \texttt{coverage.py} run uses the larger starting
bound of \cite[(**) and Thm.~15]{G} and eliminates $53\,410$ places
of norms strictly above $49$ and at most $660\,000$.

\section{The first moment and the transfer of the elliptic unit}\label{sec:transfer}

Use the notation of Section~\ref{sec:character} for every $p\ge7$,
with $L=L_1$ and $A=\Gal(L/k)$. Let $\Ec$ denote the principal
CM model over $H$ with lattice $\mathcal A$ and $t_0=1/2$.
Write the Weil pairing additively and use the ordered basis
$1,w$ to fix $\zeta=e_p(1/p,w/p)$. Set
\[
 a=\partial_p z_1,\qquad
 \mathcal U=e_{\bar\chi}\operatorname{cor}_{L/N}(a\cup\zeta).
\]
Here $\partial_p$ is Kummer modulo $p$, and the cup uses the
degree-zero section $\zeta$ over $L$. We view the following
identities in field cohomology, with the character basis suppressed
after restriction to $N$. Define $M_{t_0}$ by the trace from
$[p]^{-1}t_0$ of
\[
 \partial_p({}_c\vartheta(Q))\cup
       \tfrac12 e_p([4]Q,\alpha[4]Q).
\]
This is the first contracted moment, with the indicated orientation.
We prove
\begin{equation}\label{eq:transfer56}
 \operatorname{res}_{N/k}\bar x=6\mathcal U,\qquad
 e_{\bar\chi} M_{t_0}=8\mathcal U,\qquad
 e_{\bar\chi}(M_{t_0}-M_{U t_0})
 =\tfrac43(1-\bar\chi(U))\operatorname{res}_{N/k}\bar x\ne0 .
\end{equation}
Here $\bar x$ is the image of the direct theta system, before
division by $a_c$. These formulas compare residual classes only.

\subsection{Identifying the theta system}

Let $Q_n=1/(2p^n)$ on the principal lattice. The pair
$(\Cc/\mathcal A,Q_n)$ is homothetic to
$(\Cc/(2p^n\mathcal A),1)$, the canonical CM pair of \cite[(15.3.1)]{Ka}.
For $\mathfrak a=(c)$, \cite[(15.4.1)]{Ka} identifies the ideal theta
function with the integer theta function. Explicitly \cite[\S15.4]{Ka}
and \cite[Thm.~3.3.1]{K} prescribe the divisor $c^2[0]-\Ec[c]$ and
norm invariance under multiplication by every integer prime to $c$.
The quotient of two such functions is a constant $b$. The norms
under $[2]$ and $[3]$ give $b^3=b^8=1$, whence $b=1$.
In particular $z_n={}_c\vartheta(Q_n)$ is the inverse of the
standard unit of \cite[\S15.5]{Ka}. In a short Weierstrass model the
function itself is a constant times the reciprocal of the odd
division polynomial, whose divisor is $\Ec[c]-c^2[0]$.
A freely chosen constant in that expression cannot be used to
define the unit system.

The Weber coordinate of $Q_n$ generates $L_n$ over $H$. Indeed
\cite[Thm.~2.8]{BC} gives this for the set of all coordinates at
modulus $(2p^n)$, and each is a rational function of the chosen
one because every CM endomorphism is defined over $H$ and descends
through the quotient by negation. The theta function is even by
the norm identity for $[-1]$. Hence its values are well defined
on sign classes independently of a quadratic twist. The ray degree
$[L_{n+1}:L_n]=p^2$ and the $p^2$ lifts of $Q_n$ under $[p]$
identify a single orbit on the sign quotient. Indeed every lift
is primitive and no two of these lifts are negatives since
$2Q_n\ne0$. Their norm is consequently
\[
 \operatorname{Norm}_{L_{n+1}/L_n} z_{n+1}=z_n
\]
by \cite[Thm.~3.3.1]{K}. Thus the sequence in \cite[\S3.2]{BF} starting
with modulus $p\mathfrak f=(2p^2)$ projects down to the inverse
of $z_1$ with no extra multiplicity. The extra norm in
\cite[Def.~3.2]{JLK} gives the same result. Kummer commutes with these
norms via corestriction, as can also be seen by taking the product
of the conjugates of a $p$-th root.

\subsection{The residual coefficient map}

For clarity, label the regular module by $[b]$, $b\in A$,
so $g\in G_k$ sends $[b]\otimes v$ to
$[b\bar g^{-1}]\otimes gv$ for $v\in\mu_p$, with $\bar g$ its
image in $A$. On restriction to $G_L$, the Shapiro class attached
to $a$ has $[1]$-coordinate $a$ and $[b]$-coordinate $b^{-1}a$.
In fact the restricted class is invariant under the quotient
action and this relates all coordinates to the first. Thus
multiplication by $[d]$ on the group ring has $[1]$-coordinate
$da$ on this class. This explains the Artin convention of
Section~\ref{sec:character}. At a higher level the quotient of
regular modules induces corestriction under Shapiro. In explicit
terms the identity coordinate sums over the kernel cosets, as in
the transfer formula. This is also the norm transition in
\cite[proof of Lemma~6]{BF}.

Let $e_-$ span the coefficient line with action $\bar\chi^{-1}$.
Identify the reduction of its auxiliary cyclotomic factor by
the basis $\zeta$. At the closed point the coefficient map is
\[
 [b]\otimes v\ \longmapsto\
       \bar\theta(b)\,v\otimes\zeta\otimes e_- .
\]
Equivariance follows from
$\bar\theta^{-1}\bar\epsilon=\bar\chi^{-1}\bar\epsilon^2$.
The projection factors through $A$ and the preceding norm
calculation identifies its input with $a$. Under Shapiro this
map gives the class $\bar x$ of Section~\ref{sec:finite-gras}
already over $k$. Indeed, let $W=\overline D_\chi$. The coefficient
map is the trace on the induced module with values in $W|_{G_L}$,
using the identification $v\mapsto v\otimes\zeta\otimes e_-$
over $L$. Explicitly, in the regular basis tensored with $W$ with
diagonal Galois action, the map prior to trace sends
\[
 [b]\otimes v\longmapsto
   [b]\otimes\big(\bar\theta(b) v\otimes\zeta\otimes e_-\big).
\]
It is equivariant and is the indicated identification on the
identity coordinate. Summation over the labels is corestriction
under Shapiro. Restricting that corestriction to $N$ gives the sum
over $\Gal(N/k)$ of the conjugates of the inner corestriction
from $L$ to $N$. Suppressing the basis $e_-$, we obtain
\[
 \res_{N/k}\bar x
   =\sum_{d\in\Gal(N/k)}\bar\chi(d)^{-1}
             d\,\cor_{L/N}(a\cup\zeta)
   =6\mathcal U.
\]
Only the degree-six sum is converted to a projector. In particular,
no division by $[L:N]$ occurs at seven.

\subsection{Matching the contracted moment}

Represent points of $[p]^{-1}t_0$ by $Q=v/(2p)$ with
$v\equiv1\bmod2$, indexed by $v=x+yw$ modulo $p$. Then
$[4]Q=2v/p$. In the basis $1,w$ multiplication by
$\alpha=2w-1$ has columns $(-1,2)$ and $(-18,1)$.
The inverse shuffle contributes the factor $1/2$, so the weight is
\[
 \tfrac12\det(2v,2\alpha v)\zeta
      =4(x^2+xy+9y^2)\zeta.
\]
The quadratic form is the norm in $\mathcal A/p\mathcal A$. At seven this algebra is $\FF_7[\alpha]/(\alpha^2)$ and the norm is the square of the residue. Exactly $42$ of the $49$ points have unit parameter, giving $21$ primitive pairs.
It vanishes at every nonunit, including the two axes in the split
case. The corresponding coefficient section vanishes on each such
component of the finite \'etale fibre, so these components
contribute zero before any cohomological transfer.

The primitive pairs modulo sign form $\operatorname{Spec}L$ over
$N$. Indeed the pair of $Q_1$ generates $L$ by its Weber coordinate,
and $[L:N]=|(\mathcal A/p\mathcal A)^\times|/2$ counts all such pairs.
Both the theta input and the divided square descend through the sign
quotient. At $Q_1$ the weight is $4\zeta$. The sign cover has degree
two, so transfer of this pulled-back class gives
\[
 M_{t_0}=2\operatorname{cor}_{L/N}(a\cup4\zeta).
\]
Equivalently one may use the marked CM model with full level four
over $k_{(4)}$ as in Section~\ref{sec:fibre}, and take half the
transfer to $N$. The original model can differ by a quadratic twist.
The contracted integrand is invariant under the simultaneous sign,
so it descends, and finite trace commutes with base change. Here
$[k_{(4)}:N]=2$. This normalization leaves the earlier factor from
the sign cover unchanged.

The automorphism $U$ fixes the Hilbert class field, hence the curve
and the CM action. Equivariance including the Tate coefficients
gives $e_{\bar\chi}M_{U t_0}=\bar\chi(U)e_{\bar\chi}M_{t_0}$.
Together with the first equality this proves \eqref{eq:transfer56}
since $\bar\chi(U)$ is a nontrivial cube root and
$\operatorname{res}_{N/k}\bar x\ne0$ by Section~\ref{sec:character}.

\section{A direct calculation with the two degree-nine maps}\label{sec:altgeo}

We give a second proof of the geometric and real identifications in
\eqref{eq:geoomega} and \eqref{eq:geoY}. The computation uses the
marked curve of \S\ref{sec:marked}, the elementary divisor expansion
\eqref{eq:geopull}, and a single triple with its two-torsion translates.
In particular the evaluation of both Artin derivatives by the resulting
cycles is independent of the level-four precycle formula in \cite{S}.

\subsection{Reduction to one triple}
Let $\mathcal R$ be the trilinear symbol on rational functions of $X$
given by \eqref{eq:georoot}, ignoring constants, omitting repeated
roots and extending over the three divisor lists with their orders.
In the rational pre-Bloch group it is alternating and invariant under
simultaneous fractional linear change of variable. Here is a direct
check of the invariance. For three linear factors let $a,b,c$ now
denote their preimage roots and $d$ their common preimage pole.
If all four are finite and distinct, put
$x=(c-a)/(b-a)$, $y=(d-a)/(b-a)$. Expansion after pullback gives
\[
 [x]-[(x-y)/(1-y)]-[x/y]-[y]
 =\left[\frac{y(1-x)}{x(1-y)}\right]
 =\left[\frac{x(1-y)}{x-y}\right].
\]
The first equality uses the five-term relation and the second uses
the even permutation $z\mapsto 1/(1-z)$. The last argument is the
original ratio. Here we use the rational consequences
$[1-z]=[1/z]=-[z]$ of the five-term relations. Indeed for
$E(x)=[x]+[1/x]$ adding the relations for $(x,y)$ and $(1/x,1/y)$
gives $E(x)-E(y)+E(y/x)=0$. Interchanging $x,y$ shows
$2E(y/x)=0$. Next adding the relations for $(x,y)$ and
$(1-x,1-y)$ shows that $[x]+[1-x]$ is constant. At $-1$ and $1/2$
the two values are $[2]$ and $-2[2]$, so both vanish rationally.
If $d=\infty$
the assertion is affine invariance. If $c=\infty$ the expanded result
is $-[(d-a)/(b-a)]=[(b-d)/(b-a)]$, and the other cases follow by
alternation. This also proves that $\mathcal R$ can replace $\hp$
in the translation expansion.

Write $P=D_0$, $Q=D_2$, $R=P+Q$, and set
\[
 f(z)=\frac{X(z)-X(P)}{X(z)-X(Q)},\quad
 (\lambda_1,\lambda_2,\lambda_3)=(1,\tau,\bt),\quad
 \mathcal S=\mathcal R(f,f\circ\tau,f\circ\bt).
\]
The even functions in the last expression are viewed on the
quotient line. In additive notation modulo constants,
$2f=F_0-F_2$. Under translation by $H\in T=\Ec[2]$ the factor
$F_i\circ\lambda_j$ is multiplied by the character
$\chi_i(\lambda_j H)$. For one fixed $i$ the three characters are
distinct and their product is trivial. Switching exactly one index
from $0$ to $2$, or conversely, changes the product to a nontrivial
character. Averaging over $H$ therefore removes all six mixed terms.
The translation is fractional linear on the quotient, so
\begin{equation}\label{eq:alttriple}
 8\mathcal S=\mathcal R(\omega_0)-\mathcal R(\omega_2)=16 Z,\qquad
 \Gamma_*:=\tfrac14\mathcal S=\tfrac12 Z .
\end{equation}
The second equality uses the expansion of \eqref{eq:geopull} through
the definition of $Z_0-Z_2$, before any identification with $\Gamma$.
All equalities so far lie in $\PB(M)_\Q$.

\subsection{Closure and descent}
Work over $\ca$ and replace $f$ by $f/\sqrt{f(R)}$. This leaves
$\mathcal S$ unchanged and gives $f(z+R)=1/f(z)$ since the divisor
is $2[P]-2[Q]$ and the original value at $O$ was one.
The total tame residue of
$\bigwedge_{i=1}^3 f(\lambda_i z)$ on $\Ec$ is $2\delta\mathcal S$
in the rational exterior square. Indeed pullback from the quotient
multiplies the total by two, a constant slot contributes zero by
Weil reciprocity, and the three finite roots of distinct linear
factors contribute
\[
 (a-b)\wedge(a-c)-(b-a)\wedge(b-c)+(c-a)\wedge(c-b)
 = x\wedge(1-x),\quad x=\frac{c-a}{b-a}.
\]
At infinity the leading coefficients are one.

Off $T$, at most one of the three factors has a zero or pole.
Indeed if two do, the corresponding coprime endomorphisms kill $2z$.
Suppose $\lambda_i z=P$. Take $H\in T$ with $\lambda_i H=R$.
The two remaining shifts $\lambda_jH,\lambda_lH$ are $P,Q$ in
some order. Up to signs of arguments, which disappear by evenness,
the two remaining arguments differ by $P$, since $\lambda_1=\lambda_2+\lambda_3$.
Thus the translation $z\mapsto z+H$ exchanges the remaining two
values and inverts exactly one of them. For example, if the original
arguments are $w,w+P$ and the shifts are $P,Q$, the new values
are $f(w+P),1/f(w)$. Their wedge is unchanged and the order
in slot $i$ switches from $2$ to $-2$. This pairs all residues
off $T$.

The origin contributes zero. At each nonzero point of $T$ the three
arguments are a permutation of $P,Q,R$, cyclically permuted as
the point varies. Use an additive local coordinate on the complex
torus. The leading coefficients of $f$ at $P,Q$ are reciprocal,
by translation by $R$. If slots $i,j$ take the values $P,Q$,
the residue is therefore, up to the same orientation sign,
\[
 2(\lambda_i^2/\lambda_j^2)\wedge f(R).
\]
The three ratios multiply to one. The calculation can be made in
$\Cc^\times$ since the rational exterior square over $M$ injects
there. This proves $\delta\mathcal S=0$ rationally.

The divisor lists are permuted over $N$, so $\Gamma_*$ descends
rationally to $N$ by restriction and transfer.
Explicitly, on rational Bloch groups the composite of restriction
after transfer is the sum of the conjugates. Thus an invariant class
over $M$ descends by applying $[M:N]^{-1}\operatorname{cor}_{M/N}$.
For the action of $\kappa$ one can take any extension to $M$,
as conjugation interchanges the two auxiliary ray fields. The
result is independent of the extension by this invariance. The reflection
$\kappa$ interchanges $P,Q$ and interchanges $\tau,\bt$. The first
operation negates all three slots and the second interchanges the
last two. The signs cancel, giving rational descent to $E$.
Consequently $A_{*,m}=(1+\epsilon_m\sigma)\Gamma_*$ lies on the
required eigenline.

\subsection{The logarithmic integral and its frequencies}
Apply the argument of Lemma~\ref{lem:two-averages} up to the
translation average with $A'=A=\Ec$, $\eta=\tau$ and
$1-\eta=\bt$. The degrees are now $1,9,9$. They are all odd,
and the sum relation again makes the three images of any
nonzero half-period pairwise distinct. Thus the same cancellation
of divisor terms and the same continuity argument apply.
In the chosen embedding and its $\sigma$-conjugate use the
normalization of $f$ above. The quotient integral gives
\begin{equation}\label{eq:altintegral}
 J(f,f\circ\tau,f\circ\bt)=-2\pi D(\mathcal S).
\end{equation}
Take the target lattice $\Lambda$ to have area $V=\sqrt{35}/2$
and put $d_k=e_k(P)-e_k(Q)$ for the frequencies of
Lemma~\ref{lem:two-averages}. Here the source area is $V$ and
the determinant of the differentiated covectors is
\[
 \det(-\bt k,-\tau k)=\Im(\tau^2)|k|^2=V|k|^2.
\]
Their product is again $V^2|k|^2$. The same Fourier calculation,
including heat smoothing after translation averaging, gives
\[
 J(f,f\circ\tau,f\circ\bt)
 =-4\pi^2V^2\sum_{k\ne0}|k|^2\widehat L(k)^3
 =\frac{16}{\pi V}\sum_{k\ne0}\frac{d_k}{|k|^4}.
\]
By \eqref{eq:alttriple} and \eqref{eq:altintegral},
\[
 D(\Gamma_*)=-\frac2{\pi^2V}
        \sum_{k\ne0}d_k|k|^{-4}.
\]

Since $\Lambda^*=i\Lambda/V$, the alternating area pairing shows
that $d_{i\lambda/V}$ equals $2$ on the nonzero parity class
$2P$ in $\Lambda/2\Lambda$, $-2$ on $2Q$, and zero elsewhere.
Here the labels refer to twice lifts of the half-periods.
Up to rotation write $\Lambda=\mathfrak a/\sqrt{\Nm\mathfrak a}$
for an integral ideal prime to two. For a nonzero class of
$x\in\mathfrak a/2\mathfrak a$, summing over its lifts gives
\[
 \sum_x |x/\sqrt{\Nm\mathfrak a}|^{-4}
       =2\,\zeta_{(2)}(2,c),
 \qquad c=[(x)\mathfrak a^{-1}].
\]
Indeed the class $c$ is independent of the lift. All integral ideals
in it arise in this way and the two generators differ by sign.
The three parity classes give the three rays above the ordinary
class of $\mathfrak a^{-1}$. The class for $P$ is fixed by
inversion. To see this, in the ideal coordinate complex conjugation
on the real model acts as $x\mapsto b\bar x$, with
$b\bar{\mathfrak a}=\mathfrak a$ and $b$ a unit at two. A real
half-period fixes the unique nonzero class stable under this
involution. For the principal lattice $b=\pm1$. For the other
lattice one must also account for $b$ in the ray label, as follows.

For the principal model take $\mathfrak a=\OO_k$, and for the
$\sigma$-conjugate take the ramified prime above five. This prime
is nonprincipal since $x^2+xy+9y^2=5$ has no integral solution.
Both ideals are invariant under conjugation, hence $b=\pm1$
in either case. The other two labels are interchanged because
the conjugate roots of the marked cubic are nonreal in both models.
In fact $\sigma$ fixes $a,a',a_0$ since it fixes $a$ and $rt$.
The polynomial $q_0^\sigma$ has real coefficients and takes
distinct values on these three roots. Thus $\sigma P$ is still
the unique nonzero real half-period, while $\sigma Q$ and
$\sigma(P+Q)$ are exchanged by complex conjugation. On either
conjugation-stable ideal, conjugation of the ray of
$(x)\mathfrak a^{-1}$ gives its inverse, since the product of
an odd ideal with its conjugate is generated by an odd rational
integer. There is exactly one self-inverse ray in each of the
two fibres of the map from the cyclic group of order six to the
ordinary class group of order two.

Thus the $P$ rays are respectively $1,\sigma$ and the $Q$ rays are
one of $U,U^2$ and one of $\sigma U,\sigma U^2$. The two inverse
rays have equal partial zeta values. Consequently
\[
 D(A_{*,m})=-\frac{8V^3}{\pi^2}
  \sum_{b\in\{1,\sigma\}}\chi(b)
    \big(\zeta_{(2)}(2,b)-\zeta_{(2)}(2,bU)\big)
 =-\frac{35^{3/2}}{\pi^2} L_m(2)
 =\pi L'_m(-1).
\]
Here $\chi$ has order $m$, so $\chi(U)+\chi(U^2)=-1$ and
$\chi(\sigma)=\epsilon_m$. The two rank-one eigenspaces and
the injectivity of the full regulator identify $A_{*,m}=A_m$
and $\Gamma_*=\Gamma$. Alternatively the calculation defines the
two rational classes directly by their real coordinates, with
\cite[Thm.~1.1]{S} needed only for naming them. This proves the
coefficient in \eqref{eq:geoomega} independently of the level-four
reduction and gives the same two integral multiples \eqref{eq:geoY}.

\subsection{A second finite test}
One can bypass the translation expansion even at the finite places.
Use the integral chain for $\mathcal S$ given by the three divisor
lists, and put $T_m=2(\mathcal S+\epsilon_m s\mathcal S)$. The
rational boundary calculation above and $\mu(M)=\{\pm1\}$ imply
$T_m\in B(M)$, with rational class $8\res A_m$. Evaluating this
chain directly by \texttt{altcheck.py} gives the pairs $(16,16)$,
$(7,1)$ and $(4,3)$ for $(T_3,T_6)$ in the three tests of
Lemma~\ref{lem:tors}, respectively. Thus $8d\res B_0=-bT_m$
for $n_m(B_0)=b/d$ in lowest terms, modulo torsion. If $d$ is even,
parity gives zero on the left modulo $32$, whereas the right side
is $16$. The other two rows are units in both columns. The same
specializations of $X_m,Y^{(m)}$ as before therefore give
$(1,1,1,-1)$ modulo $2\cdot9\cdot5=90$. This weaker congruence
also suffices since $3\cdot56<89\cdot5$. This variant uses
the closure and regulator calculation of this appendix, the
marked model and the field and specialization lemmas, without
needing the coefficient in the original geometric lift.

\section{A comparison on the universal elliptic square}\label{sec:cusps}
The following construction works simultaneously for the two orders
\(m=3,6\) and all \(p\ge7\). The character projector will enter only
after specialization. We compare a rational motivic symbol with an
integral family of Kummer classes. We need the same motivic input on
the complex and the \'etale sides, with compatible tensor and Tate
conventions. Throughout these two sections write \(\mathcal Y\) for the
full level-four modular curve, \(f\colon\Ec\to\mathcal Y\) for its
universal elliptic curve and \(\mathcal X=\Ec\times_{\mathcal Y}\Ec\).
Work first on one geometric component.

Let \(e\) select odd parity on both elliptic factors and the sign under their interchange. Explicitly,
\[
 e=\tfrac18(1-[-1]_1^*)(1-[-1]_2^*)(1-\mathrm{swap}^*).
\]
The product of the first two factors commutes with the interchange.
By relative K\"unneth the odd projections retain only relative degree \(1+1\).
The Koszul sign on interchanging degree-one factors gives the symmetric
tensor subspace, naturally identified over \(\Q\) with
\(V=\operatorname{Sym}^2 R^1f_*\Q\). In the Betti calculation we suppress
the twist except in period normalizations.

The level-four component is a six-punctured sphere. Indeed the index
in the projective modular group is \(24\), all cusp widths are four and
the principal group is torsion-free. The Euler characteristic is
\(-24/6=-4\). The free group of rank five gives dimension \(12\) for
\(H^1(\mathcal Y,V)\) since \(V\) has no invariants, as checked below.
Six scalar cusp tests cannot detect this whole space.

The two markings used below are nonzero points of order two. This yields a smaller space of comparison. Let
\[
 K=\ker(\mathrm{SL}_2(\mathbf Z/4)\to\mathrm{SL}_2(\mathbf F_2)),
 \qquad P=\tfrac18\sum_{k\in K} k^*.
\]
Write an element of \(K\) as \(1+2A_0\) with \(A_0\) a trace-zero
matrix modulo two. There are eight such matrices. The central sign
acts trivially on the base and on \(V\), so the effective covering group
has order four. The average \(P\) commutes with \(e\) and the two
idempotents are defined on the full, possibly disconnected, space.
Conjugation by any change of basis preserves \(K\).

\subsection{Uniqueness after projection}
\textbf{Lemma.} On \(Pe H^3_{\mathcal D}(\mathcal X,\mathbf R(3))\), the real Betti class is determined by the local restrictions at the cusps, and the Betti class determines the Deligne class.

\textbf{Proof.} Work componentwise over the complex numbers, then take real structures. By Leray,
\[
 eH^2(\mathcal X,\mathbf C)=H^0(\mathcal Y,V_{\mathbf C})=0,
 \qquad eH^3(\mathcal X,\mathbf C)=H^1(\mathcal Y,V_{\mathbf C}).
\]
For the vanishing, the two unipotents with off-diagonal entries 4 and $-$4 have disjoint fixed lines on the symmetric square. In the Deligne--Beilinson exact sequence \cite[(2.10)]{EV} the kernel of the map to Betti cohomology is a quotient of degree-two complex cohomology. It is therefore zero after $e$. This step is essential for an open variety.

On the base, $P$-invariants identify with cohomology of the thrice-punctured level-two curve with coefficients $V$. This is descent of a local system by the effective cover, using the trivial action of the centre on the symmetric square. It does not require a fine moduli scheme at level two. In the projective modular group the level-two subgroup is free on
\[
 A=\begin{pmatrix}1&2\\0&1\end{pmatrix},\qquad
 B=\begin{pmatrix}1&0\\-2&1\end{pmatrix}.
\]
The three peripheral loops may be taken to be $A$, $B$ and \((AB)^{-1}\). We identify the standard representation and its dual by the alternating form. Write $P_1$ and $P_2$ for the symmetric-square matrices of $A$ and $B$ in the basis \(e_1^2,e_1e_2,e_2^2\).

A cocycle is specified by two columns $x$ and $y$. Its restriction to the third loop vanishes in coinvariants precisely when \(x+P_1y\) vanishes in the coinvariants of \(P_1P_2\). Inversion of the loop gives the same test. The three scalar tests and the coboundary map are
\[
 T=\begin{pmatrix}
 0&0&1&0&0&0\\
 0&0&0&1&0&0\\
 1&-1&1&1&1&1
 \end{pmatrix},\qquad
 D=\begin{pmatrix}
 0&2&4\\0&0&4\\0&0&0\\0&0&0\\-4&0&0\\4&-2&0
 \end{pmatrix}.
\]
Indeed the left invariant rows for the three matrices are \((0,0,1),(1,0,0),(1,-1,1)\). Each coinvariant space has dimension one. Directly \(TD=0\) and both matrices have rank three. Thus \(\ker T=\operatorname{im}D\) over the rationals. A loop upstairs is the square of a peripheral loop downstairs. Restriction acts by \(1+M\) on a cocycle value, hence by 2 on coinvariants, since \(M+1\) is invertible for this unipotent $M$. Zero upstairs implies zero downstairs.

For clarity, the local coordinate being tested is the actual torus residue. In the punctured Tate family, take the base circle and the two invariant fibre circles \(|u_1|=|u_2|=1\) in the multiplicative coordinates. The product is the tube of the two-torus in the identity component. Its pairing with the class is evaluation on the base loop followed by evaluation on the tensor square of the invariant cycle. The latter is a nonzero invariant functional on $V$ and hence detects the one-dimensional coinvariant space. The same period, divided by \((2\pi i)^3\) with the chosen orientation, is the iterated Betti residue by integration over the three circles. The identification can also be expressed using localization as in \cite[\S1.1]{HK}. Only the tube evaluation is needed here. Thus the local restrictions used above are precisely the residues in the comparison. \hfill$\square$

\textbf{Necessity of the third cusp.} The first two rows alone have rank two, giving a residual dimension one modulo coboundaries. The third cusp is indispensable in this argument. The greatest common divisors of the maximal minors of $D$ and $T$ are 32 and 1. The proof uses real or rational coefficients and makes no integral assertion at two.

\subsection{The cusp computation}
Take \(t,t'\) to be distinct nonzero half-periods in the universal
level structure. For \(\psi=[t]-[t']\) set
\[
 J=Pe\,\mathrm{Eis}_{\mathrm{Br}}^2(\psi),\qquad
 b_t=B_4(\{(gt)_2/4\}),\qquad \Delta b=b_t-b_{t'} .
\]
Here \(J\) is a rational motivic class on the full square over \(\Q\).
The letter \(g\) in the Bernoulli formula is a level matrix
representing a cusp, local to this calculation.
In \cite[Def.~5.1]{Br} the label \(t\) is its column in \((\Z/4)^2\).
The actual point on the lattice is
\((-(gt)_1+(gt)_2\tau)/4\) by \cite[(2.1)]{BCr}.
Exactly one nonzero half-period is on the toric line. Its Bernoulli
value differs from that of the other two by
\(B_4(0)-B_4(1/2)=-1/16\).
The transpose of each element of \(K\) fixes every label, so
\cite[Lemma~5.2]{Br} gives invariance under \(P\). We keep \(P\) to
specify the subspace on which the cusp tests are injective.

For a single marking let \(x=\{(gt)_2/4\}\). The constant
coefficient of the holomorphic term in \cite[Prop.~5.4]{Br} is
\[
 -\frac{24}{(2\pi i)^2\,4}
 \sum_{d\ne0}\frac{\exp(2\pi i d x)}{d^4}
 =\frac{(2\pi i)^2}{4}B_4(x).
\]
At infinity, \(q=e^{2\pi i\tau}\) winds four times as \(q^{1/4}\)
winds once. The fibre periods of \(dz\) on the two real circles
are one. Nonconstant terms integrate to zero along the base loop.
Indeed the period is independent of height by closedness, and
the contribution from nonzero first lattice coordinates is
\(O((\Im\tau)^{-3})\) by integral comparison in the second lattice
coordinate. Thus the tube period, divided by \((2\pi i)^3\), is
\(B_4(x)\). Each inversion and the interchange reverse the
orientation of the fibre torus, so \(e\) preserves the pairing.
The tube of \(2J\) has value \(2\Delta b\), up to the common orientation.
In the model of \cite[Prop.~5.3]{Br}, \(d\phi=\pi_2(\omega)\)
makes the real part of the filtered form exact. Hence the period of
\(\omega\) equals the period of \((\omega-\overline\omega)/2\),
with no extra doubling.

\hd{Comparison on the open variety}
Fix the complex embedding and use $2\pi i\mapsto
(\exp(2\pi i/p^n))_n$ on the Tate generator. For the smooth
complex variety $\mathcal X$ the comparison in \cite[XI, Thm.~4.4(iii)]{SGA}
applies with $\mu_{p^n}^{\otimes3}$, without a properness requirement.
Pass to the inverse limit and invert $p$. The finite cohomology
groups satisfy Mittag--Leffler. We obtain the comparison of
geometric \'etale and Betti $H^3$ with the indicated twists.

We explain why this compares the geometric realizations of the
same higher class. Use \(H^3_{\rm mot}(\mathcal X,\Q(3))
=K_3(\mathcal X)_{\Q}^{(3)}\) and the universal character
construction of \cite{Gi} and \cite[\S3.4, Rem.~3.10]{Ta}. The relevant
polynomial on the universal bundle is
\[
  \operatorname{ch}_3=(c_1^3-3c_1c_2+3c_3)/6 .
\]
Under comparison $c_1$ agrees by the Kummer boundary and the
winding number of a transition function (the boundary of a
$p^n$-th root on a positive loop is $\exp(2\pi i/p^n)$).
For the simplicial class use the natural derived comparison on the
smooth terms of the classifying simplicial scheme before totalization.
The resulting total comparison is an isomorphism by the first
quadrant spectral sequence. The first Chern calculation applies to
a simplicial line bundle as well, since the transition functions on
the intersections and the face identifications form one multiplicative
cocycle. The Kummer boundary and analytic winding construction commute
with its pullbacks. On a simplicial flag bundle the usual projective
bundle formula is still valid. The powers of the tautological classes
give a map of filtered total complexes which is an isomorphism on
the first page by the termwise projective bundle formula. Pullback
to the flag bundle is thus injective and the splitting principle
compares all the Chern classes of the universal bundle. Merely
identifying groups on individual simplices would not determine a
class on the total space.

To apply the affine description of \cite[\S3.4]{Ta} to $\mathcal X$, first
pull back to an affine Jouanolou torsor $W_0\to\mathcal X$ as in
\cite[\S3.5]{Ta}. Betti pullback is an isomorphism by contractibility
of the fibres and local triviality, and the same follows on the
geometric \'etale side by \cite{SGA}. Hence checking after pullback
suffices. On $W_0$ the Hurewicz image of the pulled-back $K_3$
element is represented by a finite bar cycle of invertible matrices
over its coordinate ring. Pairing the pulled-back universal class
with that cycle commutes with comparison term by term.
The universal character therefore has the same image on the two
sides. Evaluation on higher $K$-theory commutes with this comparison,
since it is induced by this universal class, pullback and simplicial
suspension. In degree three suspension lowers degree six to three
without changing the twist. The Betti component of the Deligne
character is obtained by forgetting the filtration in the same
construction. This argument uses rational coefficients throughout.

Consequently comparison carries the geometric realization of $2J$
to its rational Betti realization extended to $\Q_p$. The projectors
commute with comparison by naturality. On a punctured Tate chart
the positive base loop acts on the $p^n$-th roots of the parameter
by the same Kummer generator, and likewise on the two toric circles.
Thus the tube coordinate computed above is the coordinate used in
Section~\ref{sec:fibre}, up to orientation. No comparison of arbitrary motivic
sections of a residue map or embedding of $\R$ into $\Q_p$ is used.
The passage to arithmetic cohomology is separate.

\hd{Local test after global comparison}
Every local test here may be defined on the analytic side of
global comparison. At level $p^n$ the coefficient system comes from
the torsion of the universal elliptic curve, a finite \'etale cover.
By \cite[XI, Thm.~4.4]{SGA} it gives the analytic local system of torsion
points with the same pairing. The relative degree-one identification
also follows from the Kummer sequence on each fibre and polarization.
The edge on the square is compatible with comparison by naturality
of Leray. Indeed, the comparison maps on higher direct images are isomorphisms
on stalks by smooth proper base change and comparison on the fibres.
The odd projections leave just the single row. We can therefore
compare on the entire open curve first and then restrict both
analytic local systems to a small positive circle. For monodromy
$M$ the circle complex has differential $M-1$. Its integral cokernel
in Section~\ref{sec:fibre} is free at our primes. Its reduction gives the
finite-level cokernel, so the circle test passes to the limit.
This avoids applying algebraic comparison to a formal punctured
disc or identifying two separately normalized residue maps.

\section{The two realizations on the CM fibre}\label{sec:fibre}
Let \(p\ge7\), let \(\chi\) have order \(3\) or \(6\), and use
\(O\) and \(F=O/pO\) as in Section~\ref{sec:char}.
Write \(\mathcal A=\OO_k\), \(\alpha=\sqrt{-35}\),
\(w=(1+\alpha)/2\) and \(B=k_{(4)}\).
The units \(1,-1\) have distinct images modulo four. Thus
\([B:k]=2\cdot12/2=12\), \([B:N]=2\) and \cite[\S3.2]{JLK}
gives the marked pair \((\Cc/\mathcal A,1/4)\) over \(B\).
The point together with its \(w\)-multiple supplies the full level.
A model defined by the CM pair and the principal model over the
Hilbert class field are isomorphic over an extension of degree at most
two over \(B\), since their geometric automorphism group is
\(\{\pm1\}\). The two-torsion markings, symmetric tensors and contracted
moments are insensitive to this simultaneous sign.

Set \(u=U=g^2\), \(t_0=1/2\), \(\psi=[t_0]-[ut_0]\).
Use the actual marked points to choose the label columns defining \(J\).
Let \(\pi\) denote the structure map of the CM curve \(\Ec/B\)
and \(\gamma=(1,\alpha)\) its graph in the square. Define
\[
 z=\gamma^*\big((2J)|_{\Ec^2}\big)\in K_3(\Ec)_\Q,
 \qquad W=\tfrac12\operatorname{cor}_{B/N}\pi_*z\in K_3(N)_\Q .
\]
We justify the weight-two realization of this formula below.
A basis change congruent to the identity modulo two may exchange
the two components. It normalizes \(K\) and its transpose fixes
the half-periods, so \cite[Lemma~5.2]{Br} identifies the pullbacks
of \(2J\). Both constructions use the same underlying elliptic
curve, level and sections. In particular the orientation cannot be
chosen independently on the two components.

\subsection{The graph contraction}
Let $f$ denote the universal curve and let $T=R^1 f_*\Q_p(1)$,
identified with the rational Tate module by the polarization. In the
relative square the two odd projections kill all relative degrees except
$1+1$. The signed interchange selects symmetric tensors because the
two degree-one factors contribute a Koszul sign. Hence the projected
degree-three cohomology with twist three is canonically
$H^1(\mathcal Y,\operatorname{Sym}^2 T(1))$. This identification follows from a
single row of Leray and commutes with pullback to a labelled point by
smooth proper base change. The argument below compares classes on that universal base before pulling back. It needs no identification between two versions of the small elliptic polylogarithm.

\hd{Graph and change of field}
In this edge description graph pullback followed by pushforward is cup
product with $\alpha^*$ on the second factor followed by the trace
$H^2(\Ec_{\bar B},\Q_p(1))\to\Q_p$. The two twists used to form $T$
and the remaining twist give target $\Q_p(2)$. In the Tate module
description pullback uses the adjoint $\bar\alpha=-\alpha$. This changes
only the common sign. It does not divide by $\deg(\alpha)=35$.
The identification of the two curves over a common extension differs
by a sign character on $T$, trivial on its square. In particular the
contracted moment is defined over $N$ on the principal model.
Normalization of the trace from $B$ returns this class by
$\tfrac12\operatorname{cor}_{B/N}\operatorname{res}_{B/N}=1$.
The identification with cup product can also be seen from the
morphism of Leray spectral sequences for \(\gamma\) followed by
the fibre trace. Only the source row of relative degree two survives
\(e\), and the trace acts on the target row of that degree.
This precludes an extra term from a lower row of the graph.

\hd{An elementary trace calculation}
We give a direct proof that the two realizations of \(W\)
are computed by this operation, avoiding a comparison of
normalizations in higher Riemann--Roch. Inversion on each factor acts
on \(2J\) by \(-1\). Consequently \([-1]^*z=z\), and
\(i^*z=0\) for \(i\colon\Ec[2]\hookrightarrow\Ec\), since the
restriction of \(\gamma\) there is fixed by inversion of the first
factor. This uses rational coefficients.

Let \(d\colon\Ec\to\mathbb P^1_B\) be the quotient by negation.
This finite flat map has degree two. For \(v\in K_3(\Ec)\) we claim
\[
 d^*d_*v=v+[-1]^*v-i_*i^*v.
\]
Indeed \(\Ec\times_{\mathbb P^1}\Ec\) is the union of the diagonal
and the graph of negation, meeting in \(\Ec[2]\).
Away from the branch locus the two graphs are disjoint. At each
branch point the completed local equation after geometric extension is
\((x-y)(x+y)=0\), using a parameter anti-invariant under negation
and its square on the quotient. This proves the union and intersection
statements scheme-theoretically. The structure sheaf of the union
injects into the sum of the graph sheaves with quotient the structure
sheaf of the intersection. Tensor this sequence by the pullback of
a variable vector bundle on the second curve and push forward by
the finite first projection. This gives a short exact sequence of
exact functors from vector bundles to coherent sheaves. Flat base
change for the finite map identifies the first functor with
\(d^*d_*\). Additivity and the agreement of \(K\)- and \(G\)-theory
on the smooth curve give the formula \cite[V.1.2 and V.3.4]{We}.

In particular \(z=d^*(d_*z/2)\). Put
\(h=1-[\OO_{\mathbb P^1}(-1)]\).
By the projective bundle formula \cite[V.1.5]{We}, \(K_3(\mathbb P^1_B)_\Q\)
is the direct sum of the two copies of \(K_3(B)_\Q\) indexed by \(1,h\). Restriction of \(z\) to the
origin kills the constant component, so for some \(b\in K_3(B)_\Q\)
\[
 z=\pi^*b\cdot d^*h,\qquad
 \pi_*z=2b,\qquad W=\operatorname{cor}_{B/N} b .
\]
Indeed the projection formula \cite[V.3.7.3]{We} reduces the middle
equality to the Euler characteristic of \(d^*h\), which is two
by the degree of \(d^*\OO(1)\).

For either rational character, write
\(H=c_1(d^*\OO(1))\). Then \(H^2=0\), by the projective bundle
relation on \(\mathbb P^1_B\). Multiplication by a line bundle of
first Chern class \(c\) acts on the total Chern character by
\(\exp(c)\). This follows on the same universal character by
translating its Chern roots by \(c\) before evaluating on the
higher cycle. Thus
\[
 \operatorname{ch}_3(z)=\pi^*\operatorname{ch}_2(b)\cup H,\qquad
 \pi_*\operatorname{ch}_3(z)=2\operatorname{ch}_2(b).
\]
The latter identity uses the cohomological trace of the divisor
class \(H\), equal to its degree in both realizations. For the
field transfer, pull back from \(N\) to \(B\), where both
pullback-transfer composites are sums over the two conjugates.
This pullback is injective rationally by ordinary transfer in
\'etale cohomology and by evaluation at the embeddings in the real
realization. Naturality now gives the advertised character of \(W\).
In particular the factor \(1/2\) in its definition only normalizes
the field trace.

\subsection{The integral moment and the same rational symbol}

\hd{Tensor and symmetric conventions}
Let $T_p$ denote the Tate module of the marked curve here. Let $C_t$ be the integral Soul\'e class of \cite[Def.~3.3.4]{K} in symmetric tensors $\mathrm{TSym}^2 T_p(1)$ and write
\[
 \iota:\operatorname{Sym}^2 T_p\to\mathrm{TSym}^2 T_p,\quad
 xy\mapsto x\otimes y+y\otimes x.
\]
Thus $\iota^{-1}(x^{[2]})=x^2/2$ by the formula following \cite[(2.2.3)]{K}. We do not use the additional division in \cite[Def.~2.2.7]{K}. The level of the moment map is four throughout, on the universal curve and on the CM fibre, even though the marking has order two. The ordinary quotient $q$ of invariant tensors into coinvariants satisfies $q=2\iota^{-1}$. These are distinct identifications, both invertible at our primes. Here $c=5$ for $p=7$ and $c=7$ otherwise, so $(c,6p\cdot4)=1$.
Our graph functional sends $x^2$ to the oriented cup pairing of
$x$ and $\alpha x$. We retain the integral moment without a smoothing
denominator. The finite and determinant arguments of Section~\ref{sec:char} use the auxiliary multiplier there as a unit.

At a finite level \(n\), write \(T_{p,n}=\Ec[p^n]\), let
\(D_n(t)=[p^n]^{-1}t\) with projection \(\pi_n\), and denote
its tautological point by \(Q\). The compatible moments are
\[
 C_{t,n}=(\pi_n)_*\big(
     \partial_{p^n}({}_c\vartheta(Q))
       \cup ([4]Q)^{[2]}\big)
 \in H^1(\mathcal Y,\mathrm{TSym}^2 T_{p,n}(1)).
\]
Here \(\partial\) is the Kummer boundary and
\({}_c\vartheta\) is the theta unit of \cite[Thm.~3.3.1]{K}.
The point \(Q\) has order dividing \(4p^n\) and is nonzero,
so the unit is defined. The map from level \(n+1\) to \(n\)
multiplies the point by \(p\). It takes the section to the
lower section under the transition on Tate modules. The norm
identity for the unit and the projection formula for the trace
give compatibility. These classes therefore define \(C_t\)
in continuous cohomology. The possible inverse-limit kernel
in degree one vanishes, since the degree-zero groups are finite.

\hd{Direct comparison with the moment}
Compare residues before pullback to the CM point. On a connected component over $\Q(i)$ put
$\mathcal V=\operatorname{Sym}^2 T(1)$ and denote by $\mathcal H$
the image under $q$ of the invariant-tensor edge realization of $2J$ and by $\mathcal J$ the difference of the
two universal inverse-shuffle Soul\'e classes. Both are $P$-invariant.
For $\mathcal J$ this follows directly from the finite fibre construction,
which uses only the elliptic curve, the sections and the integer four.

Restriction to the geometric curve is injective on $H^1(\mathcal Y,\mathcal V)$
by Hochschild--Serre since its kernel comes from geometric invariants, which
vanish by the two unipotents in Section~\ref{sec:cusps}. Geometric cusp restrictions
are jointly injective on the projected space by Betti--\'etale comparison
and the three-loop calculation of that section. This is a rational
$p$-adic argument. No integral assertion about a cuspidal splitting
is being made.

Here is the local coordinate check. Orient a Tate neighbourhood by the
parameter $q^{1/4}$. Take a symplectic basis $a,b$ of the Tate lattice
with $a$ the invariant toric cycle. Monodromy sends $b$ to $b+4a$
up to orientation. On the symmetric square its differences on $ab,b^2$
are $4a^2,8ab+16a^2$. The determinant in the first two coordinates
is $32$, a unit at every prime in question. The quotient is therefore
freely generated by the image of $b^2$. We use this quotient as the local line for both inputs. Under polarization the torus test of Section~\ref{sec:cusps}
evaluates the two factors on $a$, hence takes $b^2$ to
$\langle b,a\rangle^2=1$ and kills $a^2,ab$. The base residue in both
descriptions evaluates on a loop around the same local parameter.
Thus the two local tests identify the same integral line
up to a unit. Reversing the orientation of the base loop or changing
from half-sum to shuffle does not change that line.

\hd{One-sided comparison lemma}
Write $\mathcal H(\psi)$ and $\mathcal J(\psi)$ for the two constructions
as functions of a formal degree-zero sum of the three nonzero half-periods.
There is one $b_p\in O$ such that
\[
 \mathcal J(\psi)=b_p\,\mathcal H(\psi)
 \quad\text{in }H^1(\mathcal Y,\mathcal V)\otimes_{\Q_p}\operatorname{Frac}(O)
\]
for every such $\psi$ on both components. We only use integrality
in this direction.

\textbf{Proof.} Work at the standard cusp, keeping the labels
variable. Exactly one marking $t_*$ lies on the toric line. The other
two have component fraction $1/2$. This identifies the labels
intrinsically, although \cite{K} and \cite{Br} order the coordinates differently.
For $\psi=\sum n_t[t]$ with $\sum n_t=0$, the Bernoulli functional is
\[
 \Delta b(\psi)=\sum n_t B_4(x_t)=-n_{t_*}/16 .
\]
By Section~\ref{sec:cusps} the tube of $\mathcal H$ is $2\Delta b$ up to orientation.

\hd{The stabilizer argument}
We do not need an explicit residue formula for the moment.
At the geometric standard cusp let $T_1$ be the level transformation
induced by $\tau\mapsto\tau+1$. It fixes the cusp. In the analytic
family the fourfold iterate is the peripheral loop. In a basis with
toric cycle $a$ the map fixes $a$ and takes $b$ to $b\pm a$,
up to the simultaneous central sign. On the half-periods it therefore
fixes $t_*$ and interchanges the other two labels $t_1,t_2$.
On the punctured base the map multiplies $q^{1/4}$ by a fourth
root of unity, so it has degree one on the oriented loop.
On the local coefficient quotient it fixes the class of $b^2$.
The central sign disappears on the square. In particular the
stabilizer acts trivially on the entire local cohomology line.

The moment is integral already on the universal curve.
Indeed \cite[Defs.~3.3.3--3.3.4]{K} uses the finite trace of the Kummer
class cupped with the divided square of the section $[4]Q$ at each
level. Inverse shuffle is integral since $2\in O^\times$.
Restriction to the puncture preserves this lattice. Explicitly, on
a topological generator of geometric inertia the cocycle takes
values in the integral module, and a coboundary changes that value
by a monodromy difference. The above determinant $32$ identifies
its quotient with the free integral local line. Equivalently take
the compatible values at all finite levels in this quotient.

By functoriality under $T_1$ the moment has equal local values on
$t_1$ and $t_2$. Thus the local functional kills $[t_1]-[t_2]$.
On $[t_*]-[t_1]$ its value is integral, while the value for
$\mathcal H$ is $\pm1/8$, a unit. Dividing the former by the latter
defines $b_p\in O$. These two differences form a basis of the
degree-zero label module. This proves the claimed proportionality
at the standard cusp on every input. It allows $b_p=0$ at this stage.
No division by the residue of the moment has occurred.

Both constructions commute with change of level basis. On the
Brunault side this is \cite[Lemma 5.2]{Br} and normality of $K$. On the
moment side it follows by pulling back the finite division fibre,
its theta function and the section $[4]Q$ together. We index both
by actual marked points, so the induced permutation is the same.
Indeed a label \(v\) maps to the point represented in the lattice by
\((-(gv)_1+(gv)_2\tau)/4\) and replacing \(g\) by
\(g\,{}^t h\) replaces \(v\) by \({}^t h v\) on both sides.
Every cusp of a component is a translate of the standard cusp by
a determinant-one basis change, by transitivity on primitive
columns modulo four up to sign. Pulling back the difference
$\mathcal J-b_p\mathcal H$ therefore tests at the standard cusp
with permuted labels, where it is already zero. The same argument
with $\mathrm{diag}(1,3)$ transports the identity between components.
Thus no separate local choices of scalars are glued. Joint injectivity
and Hochschild--Serre as above prove the assertion. \hfill$\square$
\begin{remark}[An independent check of the multiplier]
One can compute the scalar at the standard cusp directly.
In \cite[Thm.~5.2.2]{K} take full level $N=4$, weight $k=2$
and $\ell=p$. The sections are nonzero and killed by four.
The residue is taken on the loop with parameter $q^{1/4}$, using
the square of the component coordinate of the Tate lattice.
This is the coordinate $b^2$ above.
By \cite[(2.2.3), Def.~3.3.4 and Lemma~5.1.6]{K} this formula
on the raw Soul\'e element read in the ordinary symmetric power
already includes $1/2!$ from inverse shuffle. It has no additional
division by $4^2$. The component fractions are $0,1/2$, so
$\{cx_t\}=x_t$ for either choice of $c$. Thus in compatible
orientations
\[
 \operatorname{res}_\infty\mathcal J(\psi)
    =\frac{4^3}{2!\cdot4}(c^2-c^{-2})\Delta b(\psi)
    =8(c^2-c^{-2})\Delta b(\psi).
\]
Compare this with $\pm2\Delta b(\psi)$ for $\mathcal H(\psi)$
on $[t_*]-[t_1]$, where $\Delta b=-1/16$. This gives
$b_p=\pm4(c^2-c^{-2})$, in agreement with
Section~\ref{sec:klz}. It is a check on the two normalizations.
The preceding proof of proportionality does not use this formula.
\end{remark}

\hd{Integral comparison before reduction}
Write $L_\chi=e_\chi H^1(N,O(2))$ with continuous field cohomology.
Its rationalization is the corresponding rational cohomology group,
since continuous maps from the profinite group to the coefficient
space have bounded image.
In fact inflation gives $V_\chi=L_\chi$. For a finite place away from
$p$ the restriction of any integral cocycle to inertia is a homomorphism
since inertia acts trivially. It factors through the $p$-part of tame
inertia $\Z_p(1)$. Frobenius equivariance puts it in
\[
  \operatorname{Hom}(\Z_p(1),O(2))^{\mathrm{Fr}=1}
     \simeq O(1)^{\mathrm{Fr}=1}=0 .
\]
Indeed multiplication by the residue cardinality minus one is injective
on $O$. The cocycle therefore vanishes on the closed normal subgroup
generated by inertias outside $S$. This proves the integral assertion.
With coefficients in $F$ the Frobenius fixed space can instead be nonzero
when the cardinality is one modulo $p$. We need only the injection
\[
 L_\chi/pL_\chi\hookrightarrow e_\chi H^1(N,F(2))
\]
from the coefficient sequence. An isomorphism with all residual field
classes is unnecessary.

To separate the operations, define $J_t$ to be the integral contraction
of $\iota^{-1} C_t$ over $N$ in the orientation of Section~\ref{sec:transfer}.
Use the unscaled projected class
\[
  J^\circ=e_\chi(J_{t_0}-J_{ut_0})\in L_\chi,\qquad
  w_p=e_\chi\operatorname{ch}_p(W)\in L_\chi\otimes_O\operatorname{Frac}(O).
\]
Here is a check that both operations use the same moment.
On the principal curve over $N$ put $D_n(t)=[p^n]^{-1}t$ with its
finite \'etale projection $\pi_n$. Without choosing any full basis,
the class defining $J_t$ at level $n$ is
\[
 (\pi_n)_*\left(\partial_{p^n}({}_c\vartheta(Q))\cup
       \tfrac12 e_{p^n}([4]Q,\alpha[4]Q)\right).
\]
The pairing is written additively. Indeed the graph acts by the
bilinear form $(x,y)\mapsto\langle x,\alpha y\rangle$, symmetric since
$\alpha^\dagger=-\alpha$. The inverse shuffle sends $v^{[2]}$
to $v^2/2$. The projection formula moves this contraction inside
the trace. This expression is compatible under reduction because the map
$Q\mapsto pQ$ carries the weight to the lower weight by compatibility
of Weil pairings, and the norm identity carries the theta function
to the lower one. Hence the reduction is exactly the first
contracted moment \(M_t\) used in Sections~\ref{sec:transfer}
and~\ref{sec:seven}, with their respective choices of \(c\).

Base change to $B$ gives the universal moment at the marked fibre.
For a sign twist, the isomorphism over a common extension is unique
up to negation. Negation acts trivially on the half-periods and on the
contracted integrand, so the identification descends already on
the coefficient systems and finite traces. Alternatively restriction
to a quadratic splitting extension is injective at these primes.
Consequently half the transfer to $N$ returns the displayed class,
also modulo $p$. This quadratic trace is distinct from the transfer
from $L$ in Section~\ref{sec:transfer}.

Apply the same CM pullback, graph contraction, normalized trace and
projector to the rational comparison. Write $H_0$ for the
invariant-tensor edge of $2J$ and $C$ for the difference of the
two invariant-tensor moments. With the above definitions we have
\[
 \iota^{-1} C=b_p q H_0,\qquad
 q^{-1}(xy)=\tfrac12(x\otimes y+y\otimes x).
\]
If $G_0$ is graph contraction on invariant tensors, the contraction
on ordinary symmetric powers is $G_0 q^{-1}$. Thus the left hand
side contracts to $G_0 C/2$, exactly the convention defining
$J^\circ$ after projection. The right hand side contracts to
$b_p G_0H_0$, with no further half. Had we used $\iota^{-1}H_0$
to define $\mathcal H$, its tube coordinate would also be halved
and the comparison scalar would double. With our convention,
\[
 J^\circ=\beta_p w_p,\qquad \beta_p=\pm b_p\in O .
\]
The sign allows for the adjoint in the graph orientation. Only
the independently integral left side is reduced. For \(p\ge7\)
Section~\ref{sec:transfer} gives, with \(\mathcal U\) denoting the
projected inner transfer there,
\[
 \overline{J^\circ}=8(1-\bar\chi(u))\mathcal U
 =\tfrac43(1-\bar\chi(u))\operatorname{res}_{N/k}\bar x\ne0 .
\]
Here \(\bar x\) uses the direct theta convention.
The nonzero input comes from Section~\ref{sec:char}, followed
by injective restriction of degree six. For \(p=7\) we also have
the direct finite evaluation of Section~\ref{sec:seven}. Both
arguments apply to every character of either order, since \(\chi(u)\)
is a primitive cube root. The nonzero reduction proves
\(J^\circ\notin pL_\chi\). Torsion-freeness matters for using this
fact in the rational equality above. It follows also at seven
from the coefficient sequence, since
\[
 e_\chi H^0(N,F(2))=H^0(k,F(\bar\chi^{-1})(2))=0
\]
by the nontrivial inertia character at two. No integral representative
of \(w_p\) is required.

\subsection{Archimedean coordinate}
\textbf{Real side.} \cite[Lemma 5.2]{Br} gives equivariance on level labels, so $K$ fixes $J$ before averaging as far as the formula is concerned. Each vertical term in \cite[Prop. 5.4]{Br} is odd in both elliptic variables and alternating under their interchange. Hence the $e$-projection preserves the restricted form. Terms with a base differential vanish on the fibre. The equality of Deligne classes commutes with restriction, graph pullback and the trace to the point.
We compute the character projection of the comparison symbol $J$ using \cite[Prop. 5.4]{Br}. First consider one marking. For a fixed fibre \(\mathbf C/(\mathbf Z\tau+\mathbf Z)\) let \(y=\Im\tau\). Only the mixed (1,1) term survives the graph pullback. The prefactor of that term at $n=2$ and level 4 is \(-y/\pi\). The antisymmetrized mixed form restricts up to orientation to
\[
 (\alpha-\bar\alpha)\,dz\wedge d\bar z/2 .
\]
More explicitly use $z=s+t\tau$ on a unit square.
Then $dz\wedge d\bar z=-2iy\,ds\wedge dt$ and
$(\alpha-\bar\alpha)/2=i\sqrt{35}$. The integral of the mixed
form in this orientation is $2\sqrt{35}\,y$. The degree-$35$ map
would contribute its norm to a pullback of a volume form on the
second factor alone. Here only one differential comes from that
factor. The projection of the graph onto the first curve has degree
one. The prefactor $-y/\pi$ follows from
$-2!\cdot4(\tau-\bar\tau)/(2\pi i\cdot4\cdot2)$.
The graph orientation is fixed simultaneously at all embeddings
over $k$ because the differential of the CM action there is the
same chosen $\alpha$. Dividing once by \(2\pi i\) for trace and once for the integral Tate coordinate gives the following expression up to a common sign, with the \textbf{signed} sum retained:
\[
 \frac{\sqrt{35}}{2\pi^3}y^2
 \sum_{(c,d)\ne(0,0)}
 \frac{\epsilon_t(c\tau+d)}{|c\tau+d|^4}.
\]
At order two the phase is the unique nontrivial sign character with kernel the line of the marking modulo 2. Indeed the alternating pairing on the level lattice identifies a nonzero two-torsion vector with its annihilator line. In Brunault's coordinates the sign is \((-1)^{c u_1+d u_2}\) for a half-period with level vector \(2(u_1,u_2)\), whose lattice vector is represented by \(u_1-u_2\tau\) modulo 2. A simultaneous basis change preserves the pairing. The expression involving \(y^2\) is unchanged by homothety if $y$ is replaced by lattice area.

\textbf{Ray sum.} We use the main theorem of complex multiplication
for a marked lattice \cite[Thm.~3]{CM}. An ideal prime to two transports
the principal lattice to the inverse ideal and the marking via the
corresponding isogeny, with inverse Artin convention reversing the
index. The sign ambiguity fixes a half-period. For each ordinary ideal class choose an integral representative $\mathfrak b$ prime to two. The three markings over that class are represented on \(\mathfrak b^{-1}\) by \(s/2\), for \(s\in(\mathcal A/2)^\times\). Indeed multiplying the ray representative by a principal ideal (s) and rescaling gives this marking. Its area is \(\sqrt{35}/(2N\mathfrak b)\). For \(0\ne\lambda\in\mathfrak b^{-1}\) put \(\mathfrak a=(\lambda)\mathfrak b\). Then
\[
 \frac{\mathrm{area}^2}{|\lambda|^4}=\frac{35}{4(N\mathfrak a)^2}.
\]
If $\lambda$ is zero modulo 2 the sum over markings vanishes by character orthogonality. Otherwise one sign is positive, at \(s=\lambda\bmod2\), and the other two are negative. The weighted sum is twice the character value at the ideal \(\mathfrak a\). Each ideal occurs twice, from the two units. Inverting the Artin convention replaces $\chi$ by its inverse, with identical L-series by conjugation. Thus the unaveraged character transform of the area-weighted sums is
\[
 (35/4)\cdot2\cdot2\, L(\chi,2)=35 L(\chi,2).
\]
This is an absolutely convergent regrouping. It also proves the coefficient identity tested by the certificate for all positive integers.

To keep track of the target, take the weight-two Deligne coordinate in $\Cc/\R(2)$, represented by an imaginary number, and divide by $2\pi i$. The pushforward of the vertical weight-three representative has already divided the fibre integral by $2\pi i$. These are distinct operations. On the Bloch side \cite[Thm.~3.4(iii)]{D} starts directly with $iD$, so only the second division occurs. Here \cite[\S2.1, before Thm.~2.1]{D} explicitly uses the Beilinson
regulator. With $\R(1)=2\pi i\R$ the fibre trace in these coordinates
is $(2\pi i)^{-1}\int$: it takes the class of a degree-one divisor
with period $2\pi i$ to one. Before the character projector the absolute scalar on the Brunault side is $35\sqrt{35}/(2\pi^3)$ multiplying $L_m(2)$. Consequently, after division by six for the projector, a \emph{single} Brunault marking contributes $\pm L'_m(-1)/12$. Subtracting the translated marking introduces $1-\chi(u)$ exactly once. In particular, before the marking difference the cancellation is
\[
 \frac{1}{6}\frac{\sqrt{35}}{2\pi^3}
 \frac{35}{4}\cdot2\cdot2\,L_m(2)
 =-\frac{L'_m(-1)}{12}.
\]
This displays both occurrences of $35$ in the comparison with the
functional equation. The multiplier in the chosen input $2J$ cancels the denominator two in the unaveraged scalar.

By Lemma~\ref{lem:arb}, $L'_m(-1)=-35\sqrt{35}L_m(2)/\pi^3$. Include the character projector $1/6$, the marking difference and the multiplier two in $2J$. The first integral Tate coordinate of the regulator of $e_\chi W$ is
\[
 \pm\frac{1-\chi(u)}6 L'_m(-1).
\]
Choosing the inverse reciprocity convention conjugates the character calculation and leaves the unit conclusion unchanged.

To compare all places fix $u=U$ and the embedding of $k$ used
in Section~\ref{sec:large}. At $\iota\circ g^j$ the ordered pair
of markings has ray labels $g^j,g^{j+2}$. The single-marking
calculation above, multiplied by two for $2J$, therefore gives
\[
 R_j(W)=\delta_4\,\frac{35\sqrt{35}}{\pi^3}(Z_j-Z_{j+2}),
 \qquad 0\le j<6 ,
\]
where the sign $\delta_4$ is common because the graph has the
same CM differential at all six embeddings. Both lifts in the
normalized trace preserve the half-periods. Comparison with
$R_j(W_8)$ in Section~\ref{sec:large} gives $W=\pm W_8$ in
$H^1_{\rm mot}(N,\Q(2))$ by injectivity of the full rational
regulator. This conclusion uses all six places and one common sign.
The two comparisons use the same residual class and determinant input.

\end{document}